\documentclass[11pt,a4paper]{amsart}
\pdftrailerid{}
\usepackage[T1]{fontenc}
\usepackage[utf8]{inputenc}
\usepackage{lmodern}
\usepackage[a4paper,textwidth=15.6cm,textheight=23.4cm,centering,headsep=0.8cm]{geometry}
\usepackage{amsmath,amssymb,amsthm,mathtools}
\usepackage{booktabs,array}
\usepackage[final]{microtype}
\usepackage{enumitem}
\usepackage{xcolor}
\usepackage{hyperref}
\usepackage{tikz}
\usetikzlibrary{arrows.meta,calc}
\usepackage{pgfplots}
\pgfplotsset{compat=1.18}
\usepgfplotslibrary{groupplots}
\definecolor{hpink}{HTML}{23364A}
\definecolor{hpblue}{HTML}{126795}
\definecolor{hporange}{HTML}{A24822}
\definecolor{hpteal}{HTML}{226E59}
\definecolor{hpgray}{HTML}{4C5C6C}
\tikzset{
  hpheading/.style={font=\small,text=black},
  hpnotestyle/.style={font=\scriptsize,text=hpgray},
  hpaxis/.style={draw=hpgray,line width=0.48pt},
  hpedge/.style={draw=hpgray,line width=0.7pt},
  hpgrid/.style={draw=hpgray!20,line width=0.38pt},
  hpseparator/.style={draw=hpgray!24,line width=0.45pt},
  hpcurve/.style={line width=1.05pt,line cap=round,line join=round},
  hpsolid/.style={hpcurve,hpblue},
  hpdashed/.style={hpcurve,hporange,dashed},
  hpdotted/.style={hpcurve,hpteal,densely dotted},
  hpbar/.style={line width=1.25pt,line cap=round},
  hpnode/.style={circle,draw=hpgray,text=hpink,fill=white,minimum size=6.1mm,inner sep=0pt},
  hpactive/.style={draw=hpblue,fill=hpblue!9}
}

\hypersetup{
  pdfauthor={Santiago Pineda Montoya, Edisson Gallego Gonz\'alez, Jaiberth Porras Barrera, Johan Heriberto R\'ua Mu\~noz},
  pdftitle={Corner Hot Spots and a Logarithmic Monotonicity Threshold for Fiedler Vectors on Weighted Freudenthal Grids},
  pdfsubject={Spectral graph theory, hot spots, discrete elliptic operators},
  pdfkeywords={Fiedler vector; hot spots; Freudenthal triangulation; Perron-Frobenius; discrete Morse theory; random conductances},
  colorlinks=true,linkcolor=red!75!black,citecolor=blue!80!black,urlcolor=blue!80!black}
\allowdisplaybreaks[2]
\numberwithin{equation}{section}
\setlist[enumerate,1]{label=\textup{(\roman*)},leftmargin=*,widest=iii,itemsep=2pt,topsep=4pt}

\newtheorem{theorem}{Theorem}[section]
\newtheorem{lemma}[theorem]{Lemma}
\newtheorem{proposition}[theorem]{Proposition}
\newtheorem{corollary}[theorem]{Corollary}
\newtheorem{mainthm}{Theorem}

\theoremstyle{definition}
\newtheorem{definition}[theorem]{Definition}
\newtheorem{problem}[theorem]{Problem}

\theoremstyle{remark}
\newtheorem{remark}[theorem]{Remark}
\newtheorem{example}[theorem]{Example}

\newcommand{\R}{\mathbb R}
\newcommand{\Z}{\mathbb Z}

\newcommand{\one}{\mathbf 1}
\newcommand{\cW}{\mathcal W}
\newcommand{\cC}{\mathcal C}
\newcommand{\Wedge}{\mathsf W}

\newcommand{\tP}{\textup{[P]}}
\newcommand{\tE}{\textup{[E]}}
\newcommand{\tN}{\textup{[N]}}
\newcommand{\cmon}{c_{\mathrm{mon}}}
\newcommand{\cpbs}{c_{\mathrm{pbs}}}
\newcommand{\av}{\mathrm{av}}
\DeclareMathOperator{\lk}{lk}

\makeatletter
\renewcommand{\subsection}{\@startsection{subsection}{2}%
  {\z@}{.5\linespacing\@plus.7\linespacing}{.20\linespacing}{\normalfont\bfseries}}
\renewcommand{\subsubsection}{\@startsection{subsubsection}{3}%
  {\z@}{.5\linespacing\@plus.7\linespacing}{.15\linespacing}{\normalfont\itshape}}
\makeatother

\begin{document}

\title[Hot spots and monotonicity on Freudenthal grids]{Corner Hot Spots and a Logarithmic Monotonicity Threshold for Fiedler Vectors on Weighted Freudenthal Grids}
\author[S. Pineda Montoya]{Santiago Pineda Montoya}
\address{Universidad Nacional de Colombia, Medell\'in, Colombia}
\email{sapinedamo@unal.edu.co}
\thanks{Corresponding author: Santiago Pineda Montoya (\texttt{sapinedamo@unal.edu.co}).}

\author[E. Gallego Gonz\'alez]{Edisson Gallego Gonz\'alez}
\address{Universidad EAFIT, Medell\'in, Colombia}
\email{egalleg8@eafit.edu.co}

\author[J. Porras Barrera]{Jaiberth Porras Barrera}
\address{Universidad Nacional de Colombia, Leticia, Amazonas, Colombia}
\email{jporras@unal.edu.co}

\author[J. H. R\'ua Mu\~noz]{Johan Heriberto R\'ua Mu\~noz}
\address{Universidad de Antioquia, Medell\'in, Colombia}
\email{heriberto.rua@udea.edu.co}
\date{30 November 2026}

\begin{abstract}
On a rectangular Freudenthal grid with uniform edge conductances, the first nonconstant heat mode is strictly monotone along both oriented axes and has its extrema at the acute corners. There exists $c_*>1$, independent of grid size, such that whenever all conductances lie in $[1/c_*,c_*]$, the first positive eigenvalue is simple and its eigenvector has its unique minimum and maximum at those corners. For each sign, ordinary lower-star persistence consists of one essential degree-zero interval, even at tied vertex values. For almost every such weighting, each sign has just one critical vertex.
Coordinate monotonicity has a smaller margin. On an $N\times N$ grid, the threshold for failure of monotonicity, defined as an infimum $\cmon(N,N)$, satisfies $\cmon(N,N)-1\asymp 1/\log N$ as $N\to\infty$. We characterize exactly the conductances for which heat flow preserves coordinate order. For a fixed finite conductance defect at an acute corner of a growing square, the normalized eigenvector converges locally to a Poisson profile on the infinite $60^\circ$ wedge. Near uniform weights this profile increases along both boundary rays. A rotating conductivity produces reversals in the interior. An exact witness on the $256\times256$ grid rules out any universal margin $c_*\ge9793/6819$ for two-sided perfection.
\end{abstract}

\maketitle

\section{Introduction}\label{sec:intro}
Can spatial variation in heat conduction reverse a slope inside a grid while its hottest and coldest vertices stay in place? On a Freudenthal grid the answer is yes. A fixed neighbourhood of uniform conductances protects both acute corners in every rectangular size. On large squares the conductance variation needed to reverse a coordinate increment is already of order $1/\log N$, where $N$ is the side length in vertices.

\subsection{The question}
Insulate a planar body, heat it, and wait. For generic initial data the first nonconstant Neumann eigenfunction gives the leading temperature variation. Rauch's hot spots problem asks whether that mode attains its extrema on the boundary~\cite{Rauch,Kawohl}. On a grid we can also test every edge increment, which lets us ask whether extrema and monotonicity survive the same changes in conductance.

We allow independent positive weights on the edges of a finite grid. Fix integers $m,k\ge2$ and let $K_{m,k}$ be the Freudenthal triangulation of the $m\times k$ grid: vertices $(i,j)$ with $0\le i<m$, $0\le j<k$, edges in the three directions $(0,1)$, $(1,0)$ and $(1,1)$, and all the resulting triangles. Write $E$ for the edge set. Put a positive conductance $w_e$ on every edge and let $L_w$ be the weighted graph Laplacian. Its first positive eigenvalue $\lambda_1(w)$ and an associated eigenvector $\varphi$, the \emph{Fiedler vector}~\cite{Fiedler73,Fiedler75}, describe the slowest decaying mode of the heat semigroup $e^{-tL_w}$. Embedded with equilateral triangles, $K_{m,k}$ fills a parallelogram with two acute corners $a=(m-1,0)$, $b=(0,k-1)$ of $60^\circ$ and two obtuse corners of $120^\circ$; the uniform Laplacian is then a discretization of the Neumann Laplacian of that parallelogram. We ask:
\begin{enumerate}
\item\label{q:loc} Where does $\varphi$ attain its extrema? Are they exactly at the acute corners, as for the continuous parallelogram?
\item\label{q:mon} Is $\varphi$ monotone along the two lattice directions, as the continuous eigenfunction is?
\item\label{q:perf} Does $\varphi$ have critical vertices other than its two extrema?
\item\label{q:robust} Which of these properties survive a \emph{fixed} heterogeneity $w\in[1/c,c]^E$, uniformly in the size of the grid?
\end{enumerate}

Question~\ref{q:perf} uses the piecewise-linear Morse theory of lower stars~\cite{EH}. A cell enters the lower-star filtration at the maximum of its vertex heights. The link of $p$ consists of the faces opposite $p$ in the simplices that contain it. Homology is taken over a field, with the empty link contributing in degree $-1$. A vertex $p$ is \emph{critical} for an injective function $x$ on the vertices if its lower link, the subcomplex of the link of $p$ spanned by the neighbours with smaller values, has nonzero reduced augmented homology; on a triangulated disk this means that the lower link is empty, disconnected, or the whole circle. We call $x$ \emph{two-sided perfect} if $x$ and $-x$ each have exactly one critical vertex. For an injective function on a disk this is the discrete form of having no critical points other than one minimum and one maximum, both on the boundary (Lemma~\ref{lem:disk}). This is the property needed in the companion paper~\cite{PaperIII}: for generic weights, the lower-star persistence diagrams of a heat trajectory determine its initial signal unless some nonconstant eigenvector is two-sided perfect, and a two-sided perfect Fiedler vector produces open cones of signals with exact persistence twins. An earlier version of the companion paper asked two questions: double monotonicity of $\varphi$ for uniform weights on all grids (C1), and a size-independent contrast below which it persists (C2).

\subsection{Background}
The continuous hot spots problem suggests where to look for extrema. On the grid, spectral graph theory identifies the mode, stochastic monotonicity controls its increments, and persistence records which critical vertices remain. These comparisons motivate the two thresholds below.

\subsubsection*{The continuous hot spots problem}
The reference shape for the uniform grid is a Neumann parallelogram. Results that locate its extrema by proving directional monotonicity motivate our question about the stability of that argument under independent edge perturbations.

The conjecture was proposed by Rauch at a conference in 1974 and first stated in print by Kawohl~\cite{Rauch,Kawohl}. Ba\~nuelos and Burdzy introduced synchronous couplings of reflected Brownian motions and proved it for obtuse triangles and for certain long or symmetric domains~\cite{BanuelosBurdzy}. Jerison and Nadirashvili proved it for convex domains with two axes of symmetry~\cite{JerisonNadirashvili}, and Pascu for convex domains with one axis of symmetry under an antisymmetry assumption~\cite{Pascu}. Atar proved that the Neumann heat semigroup preserves cones of functions monotone along a wedge of directions~\cite{Atar}, and Atar and Burdzy proved the conjecture for \emph{lip domains}, domains bounded by two graphs of Lipschitz constant at most one, showing that the eigenfunction is monotone along the two diagonal directions with extrema at the leftmost and rightmost points~\cite{AtarBurdzy}. Rohleder found an analytic variational proof for lip domains~\cite{Rohleder}. Miyamoto settled convex domains close to the disk~\cite{Miyamoto}, Siudeja a class of acute triangles~\cite{Siudeja}, and Judge and Mondal all Euclidean triangles~\cite{JudgeMondal,JudgeMondalErratum}; Chen, Gui and Yao proved uniqueness of the non-vertex critical point and monotonicity properties on triangles~\cite{ChenGuiYao}. Krej\v{c}i\v{r}\'ik and Tu\v{s}ek treated thin curved strips~\cite{KrejcirikTusek}, and Steinerberger located the extrema of convex domains within a universal multiple of the inradius of the points at maximal distance~\cite{Steinerberger}; Mariano, Panzo and Wang bounded the hot spots constant of Lipschitz domains~\cite{MarianoPanzoWang}. A separate preprint of the authors treats piecewise smooth Jordan domains with convex corners, among them all convex polygons~\cite{PinedaHotSpots}. On the negative side, Burdzy and Werner constructed a planar domain with two holes violating the conjecture~\cite{BurdzyWerner}, Burdzy one with a single hole~\cite{Burdzy05}, Bass and Burdzy related the problem to fiber Brownian motion~\cite{BassBurdzy}, Kleefeld gave numerical counterexamples with one hole~\cite{Kleefeld}, and de Dios Pont proved that convex domains in high dimension can have interior hot spots~\cite{DeDiosPont}. Corner singularities of elliptic problems, which govern the local behaviour of eigenfunctions near polygon vertices, are classical~\cite{Grisvard,KozlovMazyaRossmann}.

The continuum results just cited concern the constant-coefficient Laplacian. They provide no size-independent margin for independent conductances on a triangular grid. Theorem~\ref{thm:C} shows that arbitrarily small heterogeneity destroys coordinate monotonicity on sufficiently large square grids, even though the extrema stay at the acute corners in the fixed-contrast regime of Theorem~\ref{thm:B}.

\subsubsection*{Extrema of Fiedler vectors}
Graphs supply a different point of comparison. Even on a tree, locating the extrema of a Fiedler vector requires more than its nodal information. For the triangulated rectangle we seek the two extremal vertices and the behaviour between them.

Fiedler introduced algebraic connectivity and proved that the Fiedler vector of a connected graph induces connected nodal sets~\cite{Fiedler73,Fiedler75}. On trees the extrema of the Fiedler vector lie at leaves, but not necessarily at the ends of a longest path, as shown by Evans' ``Fiedler rose''~\cite{EvansRose} and analysed by Gernandt and Pade~\cite{GernandtPade} and Lederman and Steinerberger~\cite{LedermanSteinerberger}. A lattice version of the hot spots problem for triangles was proposed, with numerical experiments, in the Polymath7 project~\cite{Polymath7}. For triangulated two-dimensional grids with heterogeneous weights we found no theorem on the location of the extrema or on the critical vertices of the Fiedler vector.

\subsubsection*{Monotone Markov processes}
A Markov heat semigroup that preserves the cone of increasing functions is called \emph{stochastically monotone}. This gives a route from conductances to the signs of the Fiedler increments. The local characterization in Section~\ref{sec:generator} determines exactly when that route applies on our grid.

For totally ordered state spaces, Keilson and Kester showed that monotone matrices have a second eigenvalue of Perron--Frobenius type~\cite{KeilsonKester}; Massey developed stochastic orderings on partially ordered spaces~\cite{Massey}; Levin and Peres treat monotone chains and their eigenfunctions~\cite[Chapter~22]{LevinPeres}; Salez proved that the absolute spectral gap of a monotone chain equals its optimal Ollivier--Ricci curvature and pointed out that a strictly increasing eigenfunction need not exist~\cite{Salez}. The cone-invariance criterion for matrix exponentials is the theory of cross-positive matrices of Schneider and Vidyasagar~\cite{SchneiderVidyasagar}. The general principle behind our monotone regime is therefore classical; what is new is the exact description of the weights for which it applies on $K_{m,k}$, the irreducibility of the generator on differences, and the link with Morse theory.

\subsubsection*{Persistence of diffusing signals}
The inverse problem for heat signals explains why both signs of an eigenvector matter. For generic conductances a nonconstant mode with just one critical vertex for each sign gives distinct initial signals with identical lower-star diagrams at every time~\cite{EH,PaperIII}. The generic separation of eigenvector coordinates was conjectured in~\cite{PPP} for the Fiedler vector and proved in~\cite{PinedaFiedler}.

The Freudenthal grid is the triangulated image model of~\cite{PaperIII}, and motivated the two questions C1 and C2 above.

\subsection{Main results}
The four theorems compare the variation in conductance needed to reverse an edge with that needed to create an additional critical vertex. We first fix the orientation, the unit of contrast and the convention for an infimum at which a failure need not be attained.

The reciprocal contrast parameter of $w$ is the least $c\ge1$ with $w_e\in[1/c,c]$ for every $e$. We write $\one$ for the all-ones vector, indexed by edges or vertices as appropriate. For a weight vector $w\in(0,\infty)^E$ we write $L=L_w$, $\lambda_1=\lambda_1(w)$ and $\varphi$ for a Fiedler vector. We call $f$ \emph{doubly monotone} if it is nonincreasing in $i$ and nondecreasing in $j$, and \emph{strictly} doubly monotone if all these horizontal and vertical differences are strictly signed. The two \emph{contrast thresholds} are
\begin{align*}
\cmon(m,k)&=\inf\bigl\{c\ge1:\ \text{some }w\in[1/c,c]^E\text{ has }\lambda_1(w)\text{ simple and}\\
&\hphantom{{}=\inf\bigl\{c\ge1:\ }\text{neither sign of }\varphi\text{ is doubly monotone}\bigr\},\\
\cpbs(m,k)&=\inf\bigl\{c\ge1:\ \text{some }w\in[1/c,c]^E\text{ has }\lambda_1(w)\text{ simple and}\\
&\hphantom{{}=\inf\bigl\{c\ge1:\ }\varphi\text{ injective but not two-sided perfect}\bigr\}.
\end{align*}
Statements are tagged \tP\ (proved), \tE\ (certified by exact integer or rational computation, with the program named in Appendix~\ref{app:programs}) or \tN\ (observed in double precision only).

\subsubsection*{1. The monotone regime}
If the heat flow preserves the signs of all oriented axis increments, positivity of the induced flow on differences selects the first nonconstant mode. This gives the uniform reference eigenvector used in the perturbation arguments.

\begin{mainthm}[Monotone Fiedler vectors \tP]\label{thm:A}
There is an explicit polyhedral cone $\cW=\cW_{m,k}$ of nonnegative weights, cut out by four families of linear inequalities per square, with the following properties.
\begin{enumerate}
\item For nonnegative weights, $e^{-tL_w}$ preserves the cone of doubly monotone functions for all $t\ge0$ if and only if $w\in\cW$.
\item If $w\in\cW$ has positive entries, then $\lambda_1(w)$ is simple and the Fiedler vector, suitably signed, is strictly doubly monotone. Its minimum is attained only at $a=(m-1,0)$ and its maximum only at $b=(0,k-1)$. It is two-sided perfect whenever it is injective, which holds for almost every $w$ in every open subset of $\cW$.
\item $\cW$ contains the uniform weights, all weights depending only on the edge direction, and explicit open sets: every neighbourhood $\{\|w-\one\|_\infty<\varepsilon\}$, $0<\varepsilon\le1/4$, contains an open box of radius $\varepsilon/((m-1)^2+(k-1)^2+1)$ in which all conclusions of~(ii) hold.
\end{enumerate}
\end{mainthm}
This is Theorems~\ref{thm:cone}, \ref{thm:monotone} and~\ref{thm:box} with Corollary~\ref{cor:families}. Part~(ii) answers C1 for uniform weights. It is the lattice counterpart, on every rectangular Freudenthal grid and for conductances in $\cW$, of the monotonicity of the second Neumann eigenfunction of a lip domain~\cite{AtarBurdzy,Rohleder}; it neither uses nor implies the continuous theorem. Compared with the general theory of monotone chains~\cite{KeilsonKester,Massey,Salez}, the point is that $\cW$ is described exactly and that the generator on differences is irreducible for its strictly positive conductances, which yields simplicity and strict monotonicity at once.

\subsubsection*{2. Hot spots survive fixed contrast}
We now free the conductances from the order-preservation conditions of Theorem~\ref{thm:A}. The question is whether the extrema stay at the acute corners and whether persistence detects any further critical value, even when some vertex heights coincide.

\begin{mainthm}[Fixed-contrast hot spots \tP]\label{thm:B}
There is $c_*>1$ such that for all $m,k\ge2$ and all $w\in[1/c_*,c_*]^E$, the eigenvalue $\lambda_1(w)$ is simple and the two acute corners are the unique extrema. For either sign the ordinary lower-star diagram consists of a single essential degree-zero interval, including when values coincide. For almost every such $w$ the vector is injective and two-sided perfect. In particular $\inf_{m,k}\cpbs(m,k)\ge c_*>1$. The exact witness gives \tE\ $\cpbs(256,256)<9793/6819=1.43613\ldots$, so no constant $c_*\ge9793/6819$ has this property.
\end{mainthm}
This is Theorem~\ref{thm:fixedcontrast}. It answers the fixed-contrast perfection question and supplies the uniform contrast in the companion theorem on persistence twins~\cite{PaperIII}. The proof gives existence of the margin. On squares the explicit monotonicity box in Theorem~\ref{thm:A}(iii) has radius $O(N^{-2})$. Here the same reciprocal contrast box works in every rectangular size. The certified reversal forces additional criticality along the boundary, which suffices for the upper bound on the perfection margin.

\subsubsection*{3. Monotonicity does not survive}
The margin in Theorem~\ref{thm:B} protects the two corner extrema. What happens to the sign of a single edge inside the grid? The next theorem gives its threshold on squares up to multiplicative constants.

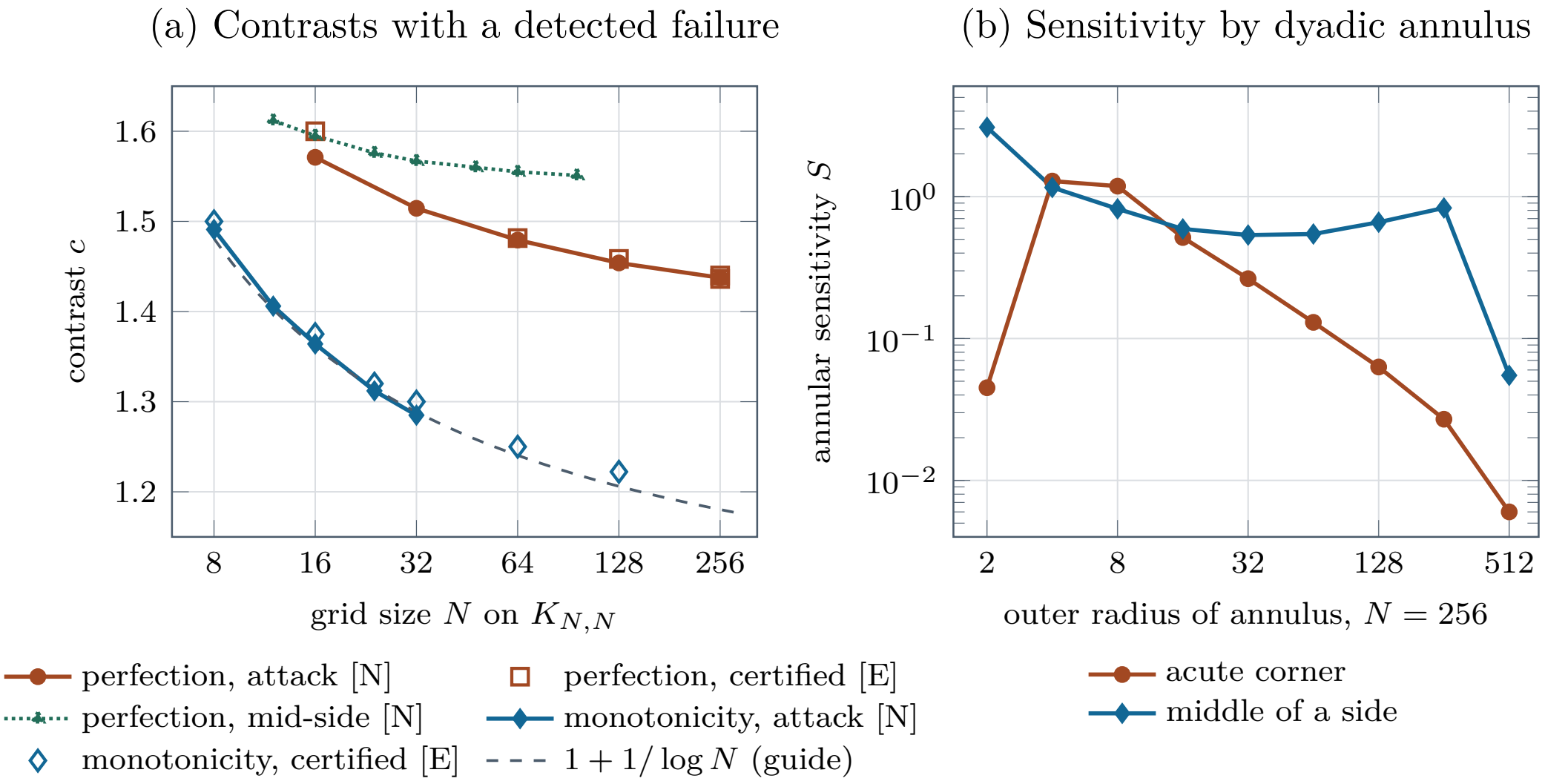
\begin{figure}[tbp]
\centering
\begin{tikzpicture}[font=\small]
\begin{groupplot}[group style={group size=2 by 1,horizontal sep=1.75cm},
  width=6.8cm,height=5.6cm,
  axis line style={hpgray,line width=0.48pt},
  tick style={hpgray},
  tick label style={font=\scriptsize},
  label style={font=\scriptsize},
  title style={font=\small},
  grid=major, grid style={hpgray!20,line width=0.38pt}]
\nextgroupplot[title={(a) Contrasts with a detected failure},
  xmode=log, log basis x=2, xmin=6, xmax=330,
  xtick={8,16,32,64,128,256}, xticklabels={8,16,32,64,128,256},
  ymin=1.15, ymax=1.65, ytick={1.2,1.3,1.4,1.5,1.6},
  xlabel={grid size $N$ on $K_{N,N}$}, ylabel={contrast $c$},
  legend style={font=\scriptsize,draw=none,at={(0.5,-0.24)},anchor=north,row sep=-1pt,/tikz/every even column/.append style={column sep=4pt}},
  legend columns=2, legend cell align=left]
\addplot[hporange,line width=1.05pt,mark=*,mark size=1.6pt] coordinates {(16,1.5711) (32,1.5145) (64,1.4793) (128,1.4539) (256,1.4375)};
\addlegendentry{perfection, attack [N]}
\addplot[hporange,only marks,mark=square,mark size=2.1pt,line width=0.8pt] coordinates {(16,1.6) (64,1.48148) (128,1.45833) (256,1.44) (256,1.43613)};
\addlegendentry{perfection, certified [E]}
\addplot[hpteal,line width=0.9pt,densely dotted,mark=triangle*,mark size=1.6pt] coordinates {(12,1.612) (16,1.595) (24,1.576) (32,1.567) (48,1.560) (64,1.555) (96,1.551)};
\addlegendentry{perfection, mid-side [N]}
\addplot[hpblue,line width=1.05pt,mark=diamond*,mark size=1.9pt] coordinates {(8,1.491) (12,1.406) (16,1.364) (24,1.312) (32,1.285)};
\addlegendentry{monotonicity, attack [N]}
\addplot[hpblue,only marks,mark=diamond,mark size=2.6pt,line width=0.8pt] coordinates {(8,1.5) (16,1.375) (24,1.32) (32,1.3) (64,1.25) (128,1.22222)};
\addlegendentry{monotonicity, certified [E]}
\addplot[hpgray,line width=0.7pt,dashed,domain=8:300,samples=60] {1+1/ln(x)};
\addlegendentry{$1+1/\log N$ (guide)}
\nextgroupplot[title={(b) Sensitivity by dyadic annulus},
  xmode=log, log basis x=2, ymode=log,
  xmin=1.4, xmax=700, ymin=0.004, ymax=6,
  xtick={2,8,32,128,512}, xticklabels={2,8,32,128,512},
  xlabel={outer radius of annulus, $N=256$},
  ylabel={annular sensitivity $S$},
  legend style={font=\scriptsize,draw=none,at={(0.5,-0.24)},anchor=north,row sep=-1pt},
  legend cell align=left]
\addplot[hporange,line width=1.05pt,mark=*,mark size=1.6pt] coordinates {(2,0.045) (4,1.287) (8,1.185) (16,0.515) (32,0.264) (64,0.130) (128,0.063) (256,0.027) (512,0.006)};
\addlegendentry{acute corner}
\addplot[hpblue,line width=1.05pt,mark=diamond*,mark size=1.9pt] coordinates {(2,3.079) (4,1.160) (8,0.820) (16,0.592) (32,0.536) (64,0.545) (128,0.660) (256,0.832) (512,0.055)};
\addlegendentry{middle of a side}
\end{groupplot}
\end{tikzpicture}
\caption{(a) Each observation is a conductance contrast for which an attack found a failure on $K_{N,N}$. Filled points show numerical trials \tN. Hollow points show exact witnesses \tE\ from Table~\ref{tab:witnesses}. Lines connecting trials guide the eye. The dashed curve has coefficient one for comparison. Theorem~\ref{thm:C} gives the logarithmic order. (b) At uniform weights and $N=256$, the ordinate is $S=\sum_{e\ {\rm in\ annulus}}|\partial\log T/\partial\log w_e|$. The target $T$ is the oriented vertical increment four steps from the acute corner divided by $\lambda_1|\varphi(a)|$, or the unscaled horizontal increment near the midpoint of a side (Table~\ref{tab:annuli}). The plotted contributions are numerical \tN.}
\label{fig:thresholds}
\end{figure}

\begin{mainthm}[Logarithmic fragility of monotonicity \tP]\label{thm:C}
\leavevmode
\begin{enumerate}
\item For every $c>1$ there are $N$ and $w\in[1/c,c]^E$ on $K_{N,N}$ such that $\lambda_1(w)$ is simple and no Fiedler vector is doubly monotone. For every fixed spiral strength $b\in(0,1/2)$, both signs of the horizontal differences occur for every Fiedler vector on sufficiently large grids. For $b$ small enough the Fiedler eigenvalue is also simple.
\item There are constants $0<\kappa_1\le\kappa_2<\infty$ such that, for all $N\ge3$,
\[
\frac{\kappa_1}{\log N}\le \cmon(N,N)-1\le\frac{\kappa_2}{\log N}.
\]
\item $\cmon(2,2)=\cpbs(2,2)=\sqrt3$.
\end{enumerate}
\end{mainthm}
These are Theorems~\ref{thm:spiral}, \ref{thm:logupper}, \ref{thm:loglower} and~\ref{thm:K22}. The lower bound in (ii) extends to all rectangles with $\log(2+\min(m,k))$ in the denominator, and Corollary~\ref{cor:twistconstant} gives $\limsup_{N\to\infty}(\cmon(N,N)-1)\log N\le 2\pi/3$. Part~(i) answers the monotonicity question C2 negatively; part~(ii) determines the order of the threshold, which numerical experiments had suggested in the form $\cmon(N,N)-1\approx1/\log N$. Together with Theorem~\ref{thm:B} it separates two properties that coincide for constant coefficients: the location of the extrema and the absence of other critical vertices are robust, monotonicity is not. Theorem~\ref{thm:C} is in this sense a negative answer, for heterogeneous media, to the question of whether the monotonicity mechanism of the lip-domain proofs~\cite{Atar,AtarBurdzy,Rohleder} is stable. Figure~\ref{fig:thresholds} shows both phenomena in the data.

\subsubsection*{4. The corner law}
Viewed from an acute corner, the finite grid approaches the infinite $60^\circ$ lattice wedge $\Wedge$. Theorem~\ref{thm:B} needs control of both boundary rays there. The corner law provides that control by comparing the first mode with an explicit Poisson profile.

Write $o=(0,0)$ for the wedge apex. Let $\psi^*(p,q)=(p^2+pq+q^2+2p+2q)/6$ in wedge coordinates $p=m-1-i$, $q=j$; it solves $L_\one\psi^*=-1$ exactly, including on both boundary rays and at the apex (Lemma~\ref{lem:quadratic}).
\begin{mainthm}[Corner law \tP]\label{thm:D}
\leavevmode
\begin{enumerate}
\item For every weight vector $w$ on $\Wedge$ that equals $1$ off a finite set of edges, there is a unique $\psi_w$ with $L_w\psi_w=-1$, $\psi_w(o)=0$ and $\psi_w-\psi^*$ bounded.
\item If the same finite defect is implanted at the acute corner of $K_{N,N}$ and the other weights equal one, then $(\varphi(v)-\varphi(a))/(-\lambda_1\varphi(a))\to\psi_w(v)$ for every fixed vertex as $N\to\infty$.
\item There is $\delta_*>0$, independent of the size and position of the defect, such that $\|w-\one\|_\infty<\delta_*$ implies that $\psi_w$ is strictly increasing along both boundary rays.
\end{enumerate}
\end{mainthm}
These are Theorems~\ref{thm:wedge}, \ref{thm:profiles} and~\ref{thm:raymonotone}. Corollary~\ref{cor:globalwedge} extends the small-contrast result to perturbations of infinite support: pinning the apex and requiring quadratic root-mean-square growth gives uniqueness. Normalized finite profiles then depend in the limit only on the local limit of the edge weights. Part~(iii) is the mechanism behind Theorem~\ref{thm:B}: a failure of perfection next to an acute corner would require a strict local maximum of the corner profile along the boundary, and that is excluded uniformly in the size of the defect.

\subsubsection*{5. Explicit and exact information}
The size-independent margin in Theorem~\ref{thm:B} is existential. Explicit radii, exactly solvable grids and certified failures provide quantitative information on both sides of the two thresholds.

For all sufficiently large unweighted squares, the four axis edges incident with the acute corners are exactly the minimizers of the oriented unit Fiedler increment; its value is $-\lambda_1\varphi(a)/2$ (Corollary~\ref{cor:sharpaxis}). We also prove an explicit monotonicity radius around the uniform weights in terms of spectral data, certified in exact arithmetic up to $N=256$ (Theorem~\ref{thm:radius}); a size-independent contrast for spectral simplicity (Proposition~\ref{prop:gap}); and the exact thresholds on $K_{2,2}$ (Theorem~\ref{thm:K22}). Exact certificates give $\cpbs(3,3)<1.73753$, failures of monotonicity at contrast $11/9$ on $K_{128,128}$ and failures of perfection at contrast $9793/6819$ on $K_{256,256}$ (Section~\ref{sec:certificates}).

\subsection{Method of proof}
There are two routes from edge differences to the main theorems. An invariant cone makes all axis increments positive. For unrestricted weights near one, we instead prove local ascent and descent at the required vertices. An interior spiral shows how these two routes can lead to different conclusions.

\emph{Morse reduction.} On $K_{m,k}$ the link is a hexagon at an interior vertex and a subpath of that hexagon at the boundary, and the four strict signs of a doubly monotone function force every lower link other than that of $a$ to be a nonempty arc (Theorem~\ref{thm:reduction}). For injective vertex data, strict double monotonicity therefore implies perfection. An isolated reversed boundary increment away from the extrema can create a second boundary minimum (Corollary~\ref{cor:reversal}).

\emph{Perron--Frobenius on differences.} The operator $D$ collects the increments in increasing $j$ and decreasing $i$. It intertwines $-L$ with an explicit matrix $M$ acting on edge differences, $D(-L)=MD$ (Proposition~\ref{prop:intertwining}). The off-diagonal entries of $M$ are weights and four families of \emph{cross coefficients}; $\cW$ is where these are nonnegative. On $\cW$ the matrix $M$ is Metzler (its off-diagonal entries are nonnegative). At strictly positive conductances it is also irreducible, and its Perron vector gives the differences of the Fiedler vector.

\emph{Spirals and twists.} For Theorem~\ref{thm:C}(i) we discretize a coefficient field $I+b(e_r\otimes e_\theta+e_\theta\otimes e_r)$, where $I$ is the planar identity and $e_r,e_\theta$ are the radial and angular unit vectors about the spiral centre. Fourier--Bessel analysis rules out a derivative of one sign in any fixed direction. The first angular mode, when present, produces an oscillating projected mean gradient; the argument also treats its absence. A monotone lattice sequence cannot converge to such an eigenfunction. For the logarithmic upper bound we pull back the uniform eigenfunction by an area-preserving twist whose angle changes by $\pi$ over $\log(1/h)$ dyadic scales; the conductivity has contrast $1+O(1/\log N)$ and the eigenfunction is known exactly.

\emph{Multiscale fits.} For Theorem~\ref{thm:B} we prove a Campanato-type excess decay on lattice disks, half-disks and sectors: after subtracting the best harmonic model of the correct homogeneity, the root-mean-square excess improves by a fixed factor from one dyadic scale to the next, with errors controlled by the contrast and the source. The models are affine functions in the interior, tangential affine functions at flat boundary points, an exact lattice function $H\approx r^{3/2}\cos(3\vartheta/2)$ at the obtuse corners, and the exact quadratic $\psi^*$ at the acute corners. At interior points any nonzero affine slope gives regular links; on a flat boundary the relevant slope is tangential; slope rotation is harmless for perfection, although it is fatal for monotonicity. At an acute corner the eigenvector is the Poisson response to the constant source $-\lambda_1\varphi(a)$, the next harmonic exponent is three, and perturbations decay geometrically from scale to scale. Compactness then reduces fixed contrast to three shape regimes: bounded aspect ratio, bounded width, and width tending to infinity with aspect tending to zero. Both thin regimes use the exact longitudinal flux. At fixed width the transverse Schur complement has an exponentially decaying inverse. At diverging width an exponentially weighted energy estimate gives localization on the width scale.

\subsection{Organization}
Section~\ref{sec:setting} sets up the complex, the links and two lemmas on triangulated disks. Sections~\ref{sec:reduction}--\ref{sec:explicit} treat the monotone regime. Sections~\ref{sec:spiral} and~\ref{sec:twist} prove the negative results. Sections~\ref{sec:local}--\ref{sec:thin} prove Theorems~\ref{thm:D} and~\ref{thm:B}, and Section~\ref{sec:loglower} the logarithmic lower bound. Section~\ref{sec:certificates} collects the small grids and the exact certificates, Section~\ref{sec:numerics} numerical observations, and Section~\ref{sec:discussion} the continuous picture and open problems.

\section{Setting: Freudenthal grids, links and perfection}\label{sec:setting}
The edge graph determines heat diffusion, and the filled triangles determine when a vertex changes the topology of a sublevel set. The local tests below let us turn estimates on the heat mode into the critical-vertex statements of Theorems~\ref{thm:A} and~\ref{thm:B}.

\subsection{The complex and the Laplacian}
We orient the two axes towards the same extremal corner. With this convention the monotonicity question becomes positivity of a vector of edge increments, whose evolution we compute in Section~\ref{sec:generator}.

Fix $m,k\ge2$ and $P=\{0,\dots,m-1\}\times\{0,\dots,k-1\}$. The complex $K_{m,k}$ has vertex set $P$, \emph{horizontal} edges $(i,j)(i,j+1)$, \emph{vertical} edges $(i,j)(i+1,j)$, \emph{diagonal} edges $(i,j)(i+1,j+1)$, and the triangles $\{(i,j),(i+1,j),(i+1,j+1)\}$ and $\{(i,j),(i,j+1),(i+1,j+1)\}$ for $0\le i\le m-2$, $0\le j\le k-2$. We write $h_{i,j}$, $v_{i,j}$, $d_{i,j}$ for the weights of the horizontal, vertical and diagonal edge whose first endpoint is $(i,j)$, and extend the three arrays by zero to indices for which the edge does not exist. The weighted Laplacian is
\[
L=L_w=\sum_{e=\{u,v\}}w_e(e_u-e_v)(e_u-e_v)^\top,\qquad (Lf)(v)=\sum_{u\sim v}w_{uv}\bigl(f(v)-f(u)\bigr),
\]
with eigenvalues (listed with multiplicity) $0=\lambda_0<\lambda_1\le\lambda_2\le\cdots$ when all weights are positive. Here $e_u$ is the coordinate vector at $u$ and $u\sim v$ denotes adjacent vertices. Let $E_h$ and $E_v$ be the horizontal and vertical edge sets. For $f\colon P\to\R$ put
\[
H_f(i,j)=f(i,j+1)-f(i,j)\ (0\le j\le k-2),\qquad V_f(i,j)=f(i,j)-f(i+1,j)\ (0\le i\le m-2),
\]
and $Df=(H_f,V_f)\in\R^{E_h\sqcup E_v}$. Thus $f$ is doubly monotone if $Df\ge0$ and strictly doubly monotone if $Df>0$ entrywise. Equivalently $f$ is increasing for the product order
\[
(i,j)\preceq(i',j')\iff i\ge i'\ \text{and}\ j\le j',
\]
whose least element is $a=(m-1,0)$ and whose greatest element is $b=(0,k-1)$. We write $\cC=\{f:Df\ge0\}$. The sign of a difference along a diagonal edge is not prescribed.

\begin{figure}[tbp]
\centering
\begin{tikzpicture}[font=\small,x=0.95cm,y=0.95cm]
  \node[hpheading] at (1.85,1.0) {(a) Uniform Fiedler vector on $K_{4,6}$};
  \node[hpheading] at (9.35,1.0) {(b) Link of a vertex};
  \draw[hpseparator] (6.55,-3.75)--(6.55,1.15);
  \begin{scope}
\draw[hpedge] (0.000,0.000)--(1.050,0.000);
\draw[hpedge] (0.000,0.000)--(-0.525,-0.909);
\draw[hpedge] (0.000,0.000)--(0.525,-0.909);
\draw[hpedge] (1.050,0.000)--(2.100,0.000);
\draw[hpedge] (1.050,0.000)--(0.525,-0.909);
\draw[hpedge] (1.050,0.000)--(1.575,-0.909);
\draw[hpedge] (2.100,0.000)--(3.150,0.000);
\draw[hpedge] (2.100,0.000)--(1.575,-0.909);
\draw[hpedge] (2.100,0.000)--(2.625,-0.909);
\draw[hpedge] (3.150,0.000)--(4.200,0.000);
\draw[hpedge] (3.150,0.000)--(2.625,-0.909);
\draw[hpedge] (3.150,0.000)--(3.675,-0.909);
\draw[hpedge] (4.200,0.000)--(5.250,0.000);
\draw[hpedge] (4.200,0.000)--(3.675,-0.909);
\draw[hpedge] (4.200,0.000)--(4.725,-0.909);
\draw[hpedge] (5.250,0.000)--(4.725,-0.909);
\draw[hpedge] (-0.525,-0.909)--(0.525,-0.909);
\draw[hpedge] (-0.525,-0.909)--(-1.050,-1.819);
\draw[hpedge] (-0.525,-0.909)--(0.000,-1.819);
\draw[hpedge] (0.525,-0.909)--(1.575,-0.909);
\draw[hpedge] (0.525,-0.909)--(0.000,-1.819);
\draw[hpedge] (0.525,-0.909)--(1.050,-1.819);
\draw[hpedge] (1.575,-0.909)--(2.625,-0.909);
\draw[hpedge] (1.575,-0.909)--(1.050,-1.819);
\draw[hpedge] (1.575,-0.909)--(2.100,-1.819);
\draw[hpedge] (2.625,-0.909)--(3.675,-0.909);
\draw[hpedge] (2.625,-0.909)--(2.100,-1.819);
\draw[hpedge] (2.625,-0.909)--(3.150,-1.819);
\draw[hpedge] (3.675,-0.909)--(4.725,-0.909);
\draw[hpedge] (3.675,-0.909)--(3.150,-1.819);
\draw[hpedge] (3.675,-0.909)--(4.200,-1.819);
\draw[hpedge] (4.725,-0.909)--(4.200,-1.819);
\draw[hpedge] (-1.050,-1.819)--(0.000,-1.819);
\draw[hpedge] (-1.050,-1.819)--(-1.575,-2.728);
\draw[hpedge] (-1.050,-1.819)--(-0.525,-2.728);
\draw[hpedge] (0.000,-1.819)--(1.050,-1.819);
\draw[hpedge] (0.000,-1.819)--(-0.525,-2.728);
\draw[hpedge] (0.000,-1.819)--(0.525,-2.728);
\draw[hpedge] (1.050,-1.819)--(2.100,-1.819);
\draw[hpedge] (1.050,-1.819)--(0.525,-2.728);
\draw[hpedge] (1.050,-1.819)--(1.575,-2.728);
\draw[hpedge] (2.100,-1.819)--(3.150,-1.819);
\draw[hpedge] (2.100,-1.819)--(1.575,-2.728);
\draw[hpedge] (2.100,-1.819)--(2.625,-2.728);
\draw[hpedge] (3.150,-1.819)--(4.200,-1.819);
\draw[hpedge] (3.150,-1.819)--(2.625,-2.728);
\draw[hpedge] (3.150,-1.819)--(3.675,-2.728);
\draw[hpedge] (4.200,-1.819)--(3.675,-2.728);
\draw[hpedge] (-1.575,-2.728)--(-0.525,-2.728);
\draw[hpedge] (-0.525,-2.728)--(0.525,-2.728);
\draw[hpedge] (0.525,-2.728)--(1.575,-2.728);
\draw[hpedge] (1.575,-2.728)--(2.625,-2.728);
\draw[hpedge] (2.625,-2.728)--(3.675,-2.728);
\fill[hpblue!42!white] (0.000,0.000) circle (0.17); \draw[hpgray,line width=0.5pt] (0.000,0.000) circle (0.17);
\fill[hpblue!20!white] (1.050,0.000) circle (0.17); \draw[hpgray,line width=0.5pt] (1.050,0.000) circle (0.17);
\fill[hporange!12!white] (2.100,0.000) circle (0.17); \draw[hpgray,line width=0.5pt] (2.100,0.000) circle (0.17);
\fill[hporange!44!white] (3.150,0.000) circle (0.17); \draw[hpgray,line width=0.5pt] (3.150,0.000) circle (0.17);
\fill[hporange!69!white] (4.200,0.000) circle (0.17); \draw[hpgray,line width=0.5pt] (4.200,0.000) circle (0.17);
\fill[hporange!85!white] (5.250,0.000) circle (0.17); \draw[hpgray,line width=0.5pt] (5.250,0.000) circle (0.17);
\fill[hpblue!55!white] (-0.525,-0.909) circle (0.17); \draw[hpgray,line width=0.5pt] (-0.525,-0.909) circle (0.17);
\fill[hpblue!36!white] (0.525,-0.909) circle (0.17); \draw[hpgray,line width=0.5pt] (0.525,-0.909) circle (0.17);
\fill[hpblue!7!white] (1.575,-0.909) circle (0.17); \draw[hpgray,line width=0.5pt] (1.575,-0.909) circle (0.17);
\fill[hporange!25!white] (2.625,-0.909) circle (0.17); \draw[hpgray,line width=0.5pt] (2.625,-0.909) circle (0.17);
\fill[hporange!53!white] (3.675,-0.909) circle (0.17); \draw[hpgray,line width=0.5pt] (3.675,-0.909) circle (0.17);
\fill[hporange!72!white] (4.725,-0.909) circle (0.17); \draw[hpgray,line width=0.5pt] (4.725,-0.909) circle (0.17);
\fill[hpblue!72!white] (-1.050,-1.819) circle (0.17); \draw[hpgray,line width=0.5pt] (-1.050,-1.819) circle (0.17);
\fill[hpblue!53!white] (0.000,-1.819) circle (0.17); \draw[hpgray,line width=0.5pt] (0.000,-1.819) circle (0.17);
\fill[hpblue!25!white] (1.050,-1.819) circle (0.17); \draw[hpgray,line width=0.5pt] (1.050,-1.819) circle (0.17);
\fill[hporange!7!white] (2.100,-1.819) circle (0.17); \draw[hpgray,line width=0.5pt] (2.100,-1.819) circle (0.17);
\fill[hporange!36!white] (3.150,-1.819) circle (0.17); \draw[hpgray,line width=0.5pt] (3.150,-1.819) circle (0.17);
\fill[hporange!55!white] (4.200,-1.819) circle (0.17); \draw[hpgray,line width=0.5pt] (4.200,-1.819) circle (0.17);
\fill[hpblue!85!white] (-1.575,-2.728) circle (0.17); \draw[hpgray,line width=0.5pt] (-1.575,-2.728) circle (0.17);
\fill[hpblue!69!white] (-0.525,-2.728) circle (0.17); \draw[hpgray,line width=0.5pt] (-0.525,-2.728) circle (0.17);
\fill[hpblue!44!white] (0.525,-2.728) circle (0.17); \draw[hpgray,line width=0.5pt] (0.525,-2.728) circle (0.17);
\fill[hpblue!12!white] (1.575,-2.728) circle (0.17); \draw[hpgray,line width=0.5pt] (1.575,-2.728) circle (0.17);
\fill[hporange!20!white] (2.625,-2.728) circle (0.17); \draw[hpgray,line width=0.5pt] (2.625,-2.728) circle (0.17);
\fill[hporange!42!white] (3.675,-2.728) circle (0.17); \draw[hpgray,line width=0.5pt] (3.675,-2.728) circle (0.17);

  \node[font=\scriptsize,anchor=north east] at (-1.72,-2.86) {$a$, $60^\circ$};
  \node[font=\scriptsize,anchor=west] at (5.45,0.0) {$b$, $60^\circ$};
  \node[font=\scriptsize,anchor=south] at (0,0.2) {$(0,0)$, $120^\circ$};
  \node[font=\scriptsize,anchor=west] at (3.9,-2.73) {$120^\circ$};
  \draw[hpteal,line width=0.9pt,-{Stealth[length=2mm]}] (0.2,-3.6)--(1.9,-3.6) node[right,font=\scriptsize,text=hpteal] {$j$ increases: $\varphi$ increases};
  \draw[hpteal,line width=0.9pt,-{Stealth[length=2mm]}] (-1.75,-2.0)--(-1.05,-0.8);
  \node[font=\scriptsize,text=hpteal,anchor=east] at (-1.45,-1.3) {$i$ decreases};
  \end{scope}
  \begin{scope}[shift={(9.35,-1.35)}]
    \coordinate (P) at (0,0);
    \foreach \k/\ang in {1/0,2/-60,3/-120,4/180,5/120,6/60}{\coordinate (N\k) at (\ang:1.75);}
    \draw[hpedge] (N1)--(N2)--(N3)--(N4)--(N5)--(N6)--cycle;
    \foreach \k in {1,...,6}{\draw[hpgrid,line width=0.5pt] (P)--(N\k);}
    \draw[hpblue,line width=2.4pt,line cap=round] (N3)--(N4);
    \draw[hpblue,densely dashed,line width=1.6pt] (N2)--(N3) (N4)--(N5);
    \fill[white] (P) circle (0.22); \draw[hpgray] (P) circle (0.22); \node[font=\scriptsize] at (P) {$p$};
    \foreach \k/\pos in {1/right,6/above right}{\fill[hporange!60!white] (N\k) circle (0.2); \draw[hpgray] (N\k) circle (0.2); \node[font=\scriptsize] at (N\k) {$N_\k$};}
    \foreach \k/\pos in {3/below left,4/left}{\fill[hpblue!60!white] (N\k) circle (0.2); \draw[hpgray] (N\k) circle (0.2); \node[font=\scriptsize] at (N\k) {$N_\k$};}
    \foreach \k in {2,5}{\fill[white] (N\k) circle (0.2); \draw[hpgray,dashed] (N\k) circle (0.2); \node[font=\scriptsize] at (N\k) {$N_\k$};}
    \node[hpnotestyle,align=center] at (0,-2.5) {solid blue edge: forced lower arc\\dashed extensions: optional};
  \end{scope}
\end{tikzpicture}
\caption{(a) The computed uniform Fiedler mode on $K_{4,6}$ is coloured from its minimum at $a$ (blue) to its maximum at $b$ (orange). The arrows show the two directions of strict increase. (b) At an interior vertex $p$ of an injective strictly doubly monotone function, $N_3,N_4$ are lower and $N_1,N_6$ higher. The lower link contains the solid edge, and $N_2$ and $N_5$ can extend it at either end. It remains one arc. The boundary cases are included in Theorem~\ref{thm:reduction}.}
\label{fig:grid}
\end{figure}
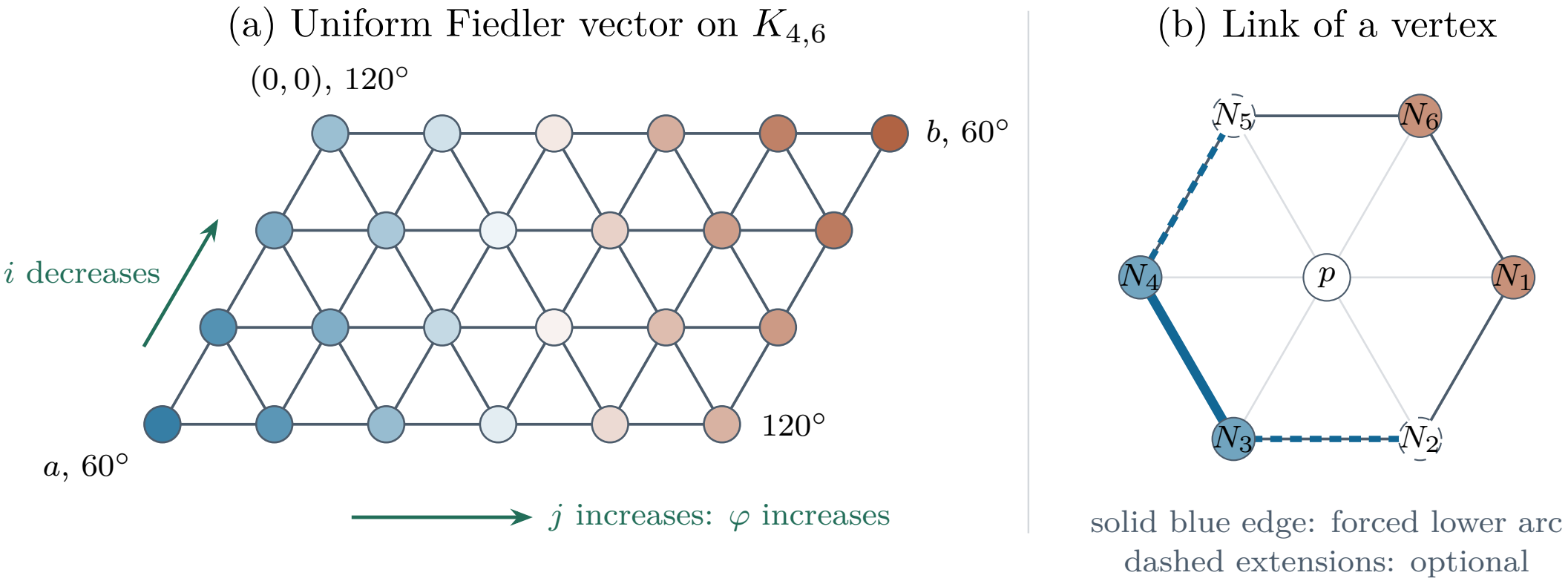

Embedding $(i,j)\mapsto i\alpha+j\beta$ with $\beta=(1,0)$ and $\alpha=(-\tfrac12,-\tfrac{\sqrt3}2)$ makes all triangles equilateral. The image is a parallelogram with angles $120^\circ$ at $(0,0)$ and $(m-1,k-1)$ (the \emph{obtuse corners}) and $60^\circ$ at $a$ and $b$ (the \emph{acute corners}). Figure~\ref{fig:grid}(a) shows the uniform Fiedler vector in this embedding.

\subsection{Links and critical vertices}
To pass from an edge inequality to a claim about persistence, we need the order in which neighbours meet around a vertex. This order determines whether the lower neighbours form one arc, the test used in Section~\ref{sec:reduction}.

For $p=(i,j)$ list its potential neighbours in cyclic order:
\[
\begin{gathered}
N_1=(i,j+1),\quad N_2=(i+1,j+1),\quad N_3=(i+1,j),\\
N_4=(i,j-1),\quad N_5=(i-1,j-1),\quad N_6=(i-1,j).
\end{gathered}
\]
\begin{lemma}\label{lem:link}
The link of $p$ in $K_{m,k}$ is the subgraph of the hexagon $N_1N_2\cdots N_6N_1$ induced on those $N_t$ that belong to $P$. Moreover $N_2\in P\iff N_1,N_3\in P$, and $N_5\in P\iff N_4,N_6\in P$.
\end{lemma}
\begin{proof}
The six triangles that can contain $p$ are $pN_1N_2$ and $pN_2N_3$ in the unit index square $s(i,j)=[i,i+1]\times[j,j+1]$; $pN_3N_4$ in $s(i,j-1)$; $pN_4N_5$ and $pN_5N_6$ in $s(i-1,j-1)$; and $pN_6N_1$ in $s(i-1,j)$. A triangle is present if and only if its square is, and one checks case by case that the square is present if and only if the two link vertices of the triangle lie in $P$. For instance $s(i,j-1)$ exists iff $i\le m-2$ and $j\ge1$, iff $N_3,N_4\in P$; and $s(i,j)$ exists iff $N_2\in P$, in which case $N_1,N_3\in P$. The other cases are symmetric, and the last assertion is read off from the index ranges.
\end{proof}

For an injective $x\colon P\to\R$, the \emph{lower link} $\lk^-(p)$ is the full subcomplex of the link spanned by the neighbours $q$ with $x_q<x_p$. The vertex $p$ is \emph{critical} if $\lk^-(p)$ has nonzero reduced augmented homology; by Lemma~\ref{lem:link} this means that $\lk^-(p)$ is empty, disconnected or the whole hexagon. These are exactly the vertices whose values appear as endpoints of the lower-star persistence diagrams of $x$~\cite{EH,PaperIII}. The function $x$ is \emph{two-sided perfect} if $x$ and $-x$ each have exactly one critical vertex.

\subsection{Two lemmas on triangulated disks}
The fixed-contrast proof will produce a higher and a lower neighbour at each nonextremal vertex. Euler characteristic turns these comparisons into perfection on a disk. A second test along the boundary will let a certified edge reversal detect failure.

Let $K$ be a triangulated disk with boundary cycle $\partial K$. The link of an interior vertex is a cycle; the link of a boundary vertex is a path whose endpoints are its two neighbours on $\partial K$. A vertex is a \emph{graph-local minimum} (maximum) of $x$ if all its neighbours have larger (smaller) values.

\begin{lemma}[Perfection on disks \tP]\label{lem:disk}
An injective function $x$ on the vertices of a triangulated disk $K$ is two-sided perfect if and only if it has exactly one graph-local minimum and exactly one graph-local maximum, and both lie on $\partial K$.
\end{lemma}
\begin{proof}
A graph-local minimum has empty lower link and is critical for $x$; a graph-local maximum is critical for $-x$. An interior global maximum has the whole cycle as lower link and is critical for $x$, besides the global minimum. This proves necessity. Conversely, group the simplices of $K$ by their highest vertex: the simplices with top vertex $v$ are $\{v\}$ and the joins $v*\tau$ with $\tau$ a simplex of $\lk^-(v)$. Hence
\[
\sum_{v}\bigl(1-\chi(\lk^-(v))\bigr)=\chi(K)=1,
\]
with $\chi(\varnothing)=0$. The minimum contributes $1$. The maximum lies on $\partial K$, its lower link is the whole path link, and it contributes $0$. Every other vertex has a nonempty lower link and a nonempty upper link, so its lower link is a nonempty proper induced subgraph of a path or of a cycle, a disjoint union of paths; its contribution is one minus its number of components, hence nonpositive. All these contributions therefore vanish, every such lower link is a nonempty arc, and $x$ has a single critical vertex. The same argument applies to $-x$.
\end{proof}

\begin{lemma}[Boundary unimodality \tP]\label{lem:unimodal}
If an injective $x$ on a triangulated disk $K$ is two-sided perfect, then the restriction of $x$ to the cycle $\partial K$ has exactly one strict local maximum and one strict local minimum; equivalently, the cyclic sequence of increments of $x$ along $\partial K$ changes sign exactly twice.
\end{lemma}
\begin{proof}
On a cycle an injective function has as many strict local maxima as minima, and at least one of each. Suppose there are two strict local maxima on $\partial K$; one of them, $p$, is not the global maximum of $x$ on $K$. Its link is a path $\mathcal P$ whose endpoints $p_\pm$ are its boundary neighbours, both lower than $p$. If every vertex of $\mathcal P$ is lower than $p$, then $p$ is a graph-local maximum, critical for $-x$, and so is the global maximum. Otherwise some vertex of $\mathcal P$ is higher than $p$; it is not an endpoint, so it separates $p_-$ from $p_+$ in $\mathcal P$, the lower link of $p$ is disconnected, and $p$ is critical for $x$, besides the global minimum.
\end{proof}

Traverse $\partial K_{m,k}$ from $a$ to $(0,0)$, $b$, $(m-1,k-1)$ and back to $a$. For a strictly doubly monotone function the increments are positive on the first two sides and negative on the last two.

\begin{corollary}[One reversed difference \tP]\label{cor:reversal}
Let $x$ be injective on $K_{m,k}$, and suppose that exactly one horizontal or vertical difference of $x$ has the wrong sign.
\begin{enumerate}
\item If its edge lies on $\partial K_{m,k}$ and is not incident to $a$ or $b$, then $x$ is not two-sided perfect.
\item If its edge is not on $\partial K_{m,k}$, then $x$ is two-sided perfect, with critical vertices $a$ and $b$.
\item If its edge lies on $\partial K_{m,k}$ and is incident to $a$ or $b$, then $x$ is two-sided perfect, and only the position of one extremum changes: it moves to the other endpoint of the edge.
\end{enumerate}
More generally, any set of boundary increments whose certified signs change at least four times around $\partial K_{m,k}$ certifies that $x$ is not two-sided perfect.
\end{corollary}
\begin{proof}
(i) The reversed increment lies strictly inside one of the two monotone blocks of the cycle, so it creates two new sign changes; apply Lemma~\ref{lem:unimodal}. For~(ii) and~(iii) we use Lemma~\ref{lem:disk}. Every vertex $v\ne a$ has a lower neighbour among $N_3,N_4$, and every $v\ne b$ an upper neighbour among $N_1,N_6$, through horizontal or vertical comparisons that are unchanged unless the comparison is the reversed edge. (ii) Let the edge be $p=(i,j)$, $q=(i,j+1)$ with $1\le i\le m-2$ and $x(q)<x(p)$. Then $p$ still has the higher neighbour $(i-1,j)$ and $q$ still has the lower neighbour $(i+1,j+1)$, so neither becomes a local extremum, and $a$, $b$ remain the only graph-local minimum and maximum. Interior vertical edges are the image of this case under the transposition $(i,j)\mapsto(j,i)$ combined with $x\mapsto-x$. (iii) Let the edge be $a=(m-1,0)$, $q=(m-1,1)$ with $x(q)<x(a)$. Then $a$ is no longer a local minimum, while all neighbours of $q$ are higher: $a$ by assumption, $(m-1,2)$ and $(m-2,1)$ by unchanged comparisons, and $(m-2,0)$ because $x(m-2,0)>x(a)>x(q)$. So $q$ is the unique local minimum and $b$ the unique local maximum. The other edges at $a$ and $b$ follow by symmetry. The last assertion holds because a subsequence of the cyclic increments has no more sign changes than the whole cycle, and ties are excluded by injectivity.
\end{proof}

\noindent\tE\ All three cases were checked exhaustively on every order type with one reversed difference on $K_{2,3}$, $K_{3,3}$, $K_{3,4}$ and $K_{4,4}$; on $K_{4,4}$ there are $98\,896$ interior cases (all perfect), $211\,408$ cases of type~(i) (none perfect) and $63\,624$ of type~(iii) (all perfect). Interior critical vertices therefore need at least two reversed differences, while one boundary reversal away from $a,b$ suffices.

\section{The Morse reduction lemma}\label{sec:reduction}
A strict coordinate order fixes the four axial comparisons at each interior vertex. The cyclic links of Section~\ref{sec:setting} show why the two remaining diagonal comparisons cannot split the lower arc. This is how the monotone regime gives perfection for both signs.

\begin{theorem}[Reduction lemma \tP]\label{thm:reduction}
Let $x\colon P\to\R$ be injective and strictly doubly monotone. Then $x$ is two-sided perfect on $K_{m,k}$: the unique critical vertex of $x$ is $a=(m-1,0)$ and that of $-x$ is $b=(0,k-1)$. If instead $x$ is injective and strictly decreasing in both $i$ and $j$, then $x$ is again two-sided perfect, with critical vertices $(m-1,k-1)$ and $(0,0)$.
\end{theorem}
\begin{proof}
\emph{First pattern.} Strict double monotonicity gives $x(N_3),x(N_4)<x(p)<x(N_1),x(N_6)$ whenever these vertices exist; nothing is known about $N_2,N_5$. Hence the set $\Lambda$ of lower neighbours satisfies $\{N_3,N_4\}\cap P\subseteq\Lambda\subseteq\{N_2,N_3,N_4,N_5\}\cap P$. If $p=a$ then $N_3,N_4\notin P$, and by Lemma~\ref{lem:link} also $N_2,N_5\notin P$; so $\Lambda=\varnothing$ and $a$ is critical. Otherwise at least one of $N_3,N_4$ lies in $P$, so $\Lambda\neq\varnothing$. The lower link is a connected sub-path of $N_2N_3N_4N_5$: if $N_2\in\Lambda$ then $N_3\in P$ by Lemma~\ref{lem:link}, so $N_3\in\Lambda$ and the edge $N_2N_3$ is in the link; similarly $N_5\in\Lambda$ forces $N_4\in\Lambda$ and the edge $N_4N_5$; and if $N_3,N_4$ both lie in $P$ they are joined by an edge of the link. A nonempty connected sub-path is contractible, and it is not the whole hexagon because it misses $N_1$ and $N_6$, or because the link itself is a path. So $p$ is not critical. The argument does not distinguish interior vertices, boundary vertices and the other three corners. For $-x$ the lower neighbours are the upper neighbours of $x$, with $\{N_6,N_1\}\cap P\subseteq\Lambda'\subseteq\{N_5,N_6,N_1,N_2\}\cap P$; these are all absent iff $p=b$, and otherwise the same reasoning applies to the path $N_5N_6N_1N_2$.

\emph{Second pattern.} If $x$ is strictly decreasing in $i$ and in $j$, then $x(N_1),x(N_2),x(N_3)<x(p)<x(N_4),x(N_5),x(N_6)$, so $\Lambda=\{N_1,N_2,N_3\}\cap P$. It is empty iff $p=(m-1,k-1)$; if $N_1,N_3\in P$ then $N_2\in P$ and $\Lambda$ is the path $N_1N_2N_3$; if only one of $N_1,N_3$ is in $P$ then $N_2\notin P$ and $\Lambda$ is a point. The case of $-x$ is identical with $\{N_4,N_5,N_6\}$ and the corner $(0,0)$.
\end{proof}

\begin{remark}[Ties and the two patterns]\label{rem:ties}
The proof uses only the strict inequalities along horizontal and vertical edges. If $x$ is strictly doubly monotone but not injective, ties occur only between $\preceq$-incomparable vertices, and every injective perturbation preserving the strict axis signs is two-sided perfect with the same critical vertices; by stability of persistence~\cite{EH}, the lower-star diagrams of $x$ itself consist of a single essential degree-zero interval born at $x(a)$. The triangulation does not distinguish the two sign patterns at the level of Morse theory; what selects the first pattern is the spectrum. In the continuous picture of Section~\ref{sec:discussion} the first pattern puts the extrema at the acute corners of the parallelogram, the second at the obtuse corners.
\end{remark}

\section{The differenced generator and invariance of the monotone cone}\label{sec:generator}
To apply the Morse reduction, we need a condition on the conductances that the heat flow preserves. We derive the evolution of the axis differences and characterize the weights for which initially nonnegative differences remain nonnegative.

For a diagonal edge put $\Delta f(i,j)=f(i+1,j+1)-f(i,j)$. On every square,
\begin{equation}\label{eq:squareid}
\Delta(i,j)=H(i,j)-V(i,j+1)=H(i+1,j)-V(i,j).
\end{equation}
With the zero extension of the weights and the convention that a term with zero weight is absent,
\begin{equation}\label{eq:Lexpand}
\begin{aligned}
(-Lf)(i,j)={}&h_{i,j}H(i,j)-h_{i,j-1}H(i,j-1)-v_{i,j}V(i,j)+v_{i-1,j}V(i-1,j)\\
&+d_{i,j}\Delta(i,j)-d_{i-1,j-1}\Delta(i-1,j-1).
\end{aligned}
\end{equation}
For every square $0\le i\le m-2$, $0\le j\le k-2$ define the \emph{cross coefficients}
\begin{equation}\label{eq:cross}
\begin{aligned}
a^{\downarrow}_{i,j}&=(v_{i,j}+d_{i,j})-(v_{i,j+1}+d_{i,j+1}),&\qquad a^{\uparrow}_{i,j}&=(v_{i,j+1}+d_{i,j})-(v_{i,j}+d_{i,j-1}),\\
b^{\rightarrow}_{i,j}&=(h_{i,j}+d_{i,j})-(h_{i+1,j}+d_{i+1,j}),&\qquad b^{\leftarrow}_{i,j}&=(h_{i+1,j}+d_{i,j})-(h_{i,j}+d_{i-1,j}).
\end{aligned}
\end{equation}

\begin{proposition}[Differenced generator \tP\ and \tE]\label{prop:intertwining}
Let $f_t=e^{-tL}f$ and write $\dot H,\dot V$ for the $t$-derivatives of $H_{f_t},V_{f_t}$. For every horizontal edge $(i,j)$,
\begin{equation}\label{eq:Hdot}
\begin{aligned}
\dot H(i,j)={}&-\bigl(2h_{i,j}+v_{i,j}+d_{i,j}+v_{i-1,j+1}+d_{i-1,j}\bigr)H(i,j)\\
&+h_{i,j+1}H(i,j+1)+h_{i,j-1}H(i,j-1)+v_{i,j}H(i+1,j)\\
&+v_{i-1,j+1}H(i-1,j)\\
&+d_{i,j+1}H(i+1,j+1)+d_{i-1,j-1}H(i-1,j-1)\\
&+a^{\downarrow}_{i,j}V(i,j+1)+a^{\uparrow}_{i-1,j}V(i-1,j),
\end{aligned}
\end{equation}
and for every vertical edge $(i,j)$,
\begin{equation}\label{eq:Vdot}
\begin{aligned}
\dot V(i,j)={}&-\bigl(2v_{i,j}+h_{i,j}+d_{i,j}+h_{i+1,j-1}+d_{i,j-1}\bigr)V(i,j)\\
&+v_{i-1,j}V(i-1,j)+v_{i+1,j}V(i+1,j)+h_{i,j}V(i,j+1)\\
&+h_{i+1,j-1}V(i,j-1)\\
&+d_{i+1,j}V(i+1,j+1)+d_{i-1,j-1}V(i-1,j-1)\\
&+b^{\rightarrow}_{i,j}H(i+1,j)+b^{\leftarrow}_{i,j-1}H(i,j-1).
\end{aligned}
\end{equation}
Every coefficient multiplying a nonexistent $H$ or $V$ vanishes. Hence $D(-L)=MD$, where $M=M_w$ is the matrix of coefficients of~\eqref{eq:Hdot}--\eqref{eq:Vdot}, linear in $w$.
\end{proposition}
\begin{proof}
$\dot H(i,j)=(-Lf)(i,j+1)-(-Lf)(i,j)$. By~\eqref{eq:Lexpand} the horizontal terms give $h_{i,j+1}H(i,j+1)-2h_{i,j}H(i,j)+h_{i,j-1}H(i,j-1)$, and the remaining terms split as $T^\downarrow+T^\uparrow$ with
\begin{align*}
T^\downarrow&=-v_{i,j+1}V(i,j+1)+v_{i,j}V(i,j)+d_{i,j+1}\Delta(i,j+1)-d_{i,j}\Delta(i,j),\\
T^\uparrow&=v_{i-1,j+1}V(i-1,j+1)-v_{i-1,j}V(i-1,j)-d_{i-1,j}\Delta(i-1,j)+d_{i-1,j-1}\Delta(i-1,j-1).
\end{align*}
All weights in $T^\downarrow$ vanish unless $i\le m-2$. In that case the square $(i,j)$ exists and~\eqref{eq:squareid} gives $V(i,j)=V(i,j+1)+H(i+1,j)-H(i,j)$, $\Delta(i,j)=H(i,j)-V(i,j+1)$ and, when $j+1\le k-2$, $\Delta(i,j+1)=H(i+1,j+1)-V(i,j+1)$. Substituting,
\[
T^\downarrow=a^{\downarrow}_{i,j}V(i,j+1)+v_{i,j}H(i+1,j)+d_{i,j+1}H(i+1,j+1)-(v_{i,j}+d_{i,j})H(i,j).
\]
All weights in $T^\uparrow$ vanish unless $i\ge1$. Then the square $(i-1,j)$ exists, $V(i-1,j+1)=V(i-1,j)+H(i-1,j)-H(i,j)$, $\Delta(i-1,j)=H(i,j)-V(i-1,j)$ and, when $j\ge1$, $\Delta(i-1,j-1)=H(i-1,j-1)-V(i-1,j)$; so
\[
T^\uparrow=a^{\uparrow}_{i-1,j}V(i-1,j)+v_{i-1,j+1}H(i-1,j)+d_{i-1,j-1}H(i-1,j-1)-(v_{i-1,j+1}+d_{i-1,j})H(i,j).
\]
This is~\eqref{eq:Hdot}. Equation~\eqref{eq:Vdot} follows in the same way from $\dot V(i,j)=(-Lf)(i,j)-(-Lf)(i+1,j)$; it is also the image of~\eqref{eq:Hdot} under the transposition $(i,j)\mapsto(j,i)$, $f\mapsto-f$, $h\leftrightarrow v$, which maps $K_{m,k}$ to $K_{k,m}$ and preserves $\cC$. Since $\frac{d}{dt}Df_t=D(-L)f_t$ at $t=0$ for all $f$, the identity $D(-L)=MD$ follows. \tE\ Both sides are linear in $w$, and the identity was checked in integer arithmetic for every single-edge weight vector for all $2\le m,k\le7$.
\end{proof}

In the interior and for uniform weights~\eqref{eq:Hdot} reads $\dot H=-6H+\sum(\text{six translates of }H)$: $H$ solves the same equation as $f$, because $L$ commutes with translations. All coupling between $H$ and $V$ comes from the variation of the weights and from the boundary, where the zero extension of $d$ makes cross coefficients nonzero.

\begin{lemma}\label{lem:telescope}
For all weights and all squares,
\[
\sum_{j'=0}^{k-2}\bigl(a^\downarrow_{i,j'}+a^\uparrow_{i,j'}\bigr)=d_{i,0}+d_{i,k-2},\qquad
\sum_{i'=0}^{m-2}\bigl(b^\rightarrow_{i',j}+b^\leftarrow_{i',j}\bigr)=d_{0,j}+d_{m-2,j}.
\]
\end{lemma}
\begin{proof}
$a^\downarrow_{i,j}+a^\uparrow_{i,j}=2d_{i,j}-d_{i,j+1}-d_{i,j-1}$, which telescopes because $d_{i,-1}=d_{i,k-1}=0$. The second identity is symmetric.
\end{proof}

\begin{definition}\label{def:W}
$\cW=\cW_{m,k}$ is the set of nonnegative weights with $a^\downarrow_{i,j},a^\uparrow_{i,j},b^\rightarrow_{i,j},b^\leftarrow_{i,j}\ge0$ for all squares. Equivalently, for $0\le i\le m-2$, $0\le j\le k-2$,
\begin{equation}\label{eq:Wineq}
d_{i,j+1}-d_{i,j}\le v_{i,j}-v_{i,j+1}\le d_{i,j}-d_{i,j-1},\qquad d_{i+1,j}-d_{i,j}\le h_{i,j}-h_{i+1,j}\le d_{i,j}-d_{i-1,j}.
\end{equation}
In words: each zero-extended row $j\mapsto d_{i,j}$ and column $i\mapsto d_{i,j}$ of diagonal weights is concave, and the increments of the vertical (horizontal) weights across a square are sandwiched between consecutive increments of $d$.
\end{definition}

\begin{theorem}[Invariance of the monotone cone \tP]\label{thm:cone}
For nonnegative weights the following are equivalent:
\begin{enumerate}
\item $e^{-tL}\cC\subseteq\cC$ for all $t\ge0$; that is, the continuous-time random walk with generator $-L$ is stochastically monotone for $\preceq$;
\item $M_w$ is a Metzler matrix, that is, nonnegative off the diagonal;
\item $w\in\cW$.
\end{enumerate}
\end{theorem}
\begin{proof}
(ii)$\Leftrightarrow$(iii) is Definition~\ref{def:W} together with Proposition~\ref{prop:intertwining}: the off-diagonal entries of $M$ are weights or cross coefficients, and each cross coefficient of each square occurs. (ii)$\Rightarrow$(i): if $M$ is Metzler then $M+sI\ge0$ for large $s$ and $e^{tM}=e^{-st}e^{t(M+sI)}\ge0$ entrywise; from $D(-L)=MD$ we get $De^{-tL}=e^{tM}D$, so $Df\ge0$ implies $De^{-tL}f\ge0$. (i)$\Rightarrow$(iii): suppose $a^\downarrow_{i,j}<0$ for some square. Let $f(i',j')=\one_{\{i'\le i\}}$. Then $f\in\cC$, $H_f\equiv0$, and $V_f$ vanishes except $V_f(i,\cdot)=1$. By~\eqref{eq:Hdot}, $\dot H(i,j)=a^\downarrow_{i,j}<0$ at $t=0$ while $H(i,j)=0$, so $e^{-tL}f\notin\cC$ for small $t>0$. If $a^\uparrow_{i,j}<0$ use the same $f$ and the edge $H(i+1,j)$. The coefficients $b^\rightarrow,b^\leftarrow$ are treated symmetrically with $f(i',j')=\one_{\{j'>j\}}$.
\end{proof}

\begin{remark}\label{rem:SV}
The equivalence (i)$\Leftrightarrow$(ii) follows the pattern of the theorem of Schneider and Vidyasagar~\cite{SchneiderVidyasagar}: $e^{tA}$ preserves a proper cone if and only if $A$ is cross-positive on it, and for a polyhedral cone cross-positivity amounts, by Farkas' lemma, to an intertwining with a Metzler matrix. The proof above is direct. Condition~(i) is stochastic monotonicity in the sense of~\cite{Massey}. For uniform weights and $m,k\ge3$ all interior cross coefficients vanish, so $\one$ lies on the boundary of $\cW$.
\end{remark}

\section{Perron--Frobenius: monotone Fiedler vectors}\label{sec:perron}
Section~\ref{sec:generator} gives a positive flow on a space of edge arrays larger than the space of vertex differences. We show that its Perron eigenvector is an actual gradient. This identifies the first nonconstant vertex mode and completes the spectral part of Theorem~\ref{thm:A}.

\begin{lemma}\label{lem:irreducible}
If $w\in\cW$ and all weights are positive, then $M$ is an irreducible Metzler matrix.
\end{lemma}
\begin{proof}
By~\eqref{eq:Hdot}, $M_{H(i,j),H(i,j\pm1)}=h_{i,j\pm1}>0$, $M_{H(i,j),H(i+1,j)}=v_{i,j}>0$ and $M_{H(i,j),H(i-1,j)}=v_{i-1,j+1}>0$ whenever the second edge exists, so the horizontal edges form one strongly connected class; the same holds for the vertical edges by~\eqref{eq:Vdot}. By Lemma~\ref{lem:telescope} and $d>0$, in every row pair $i$ some $a^\downarrow_{i,j}$ or $a^\uparrow_{i,j}$ is nonzero, hence positive since $w\in\cW$: some horizontal edge has a positive entry towards a vertical edge. Symmetrically some vertical edge has a positive entry towards a horizontal one.
\end{proof}

When $d\equiv0$ (the four-neighbour grid), Lemma~\ref{lem:telescope} shows that all cross coefficients vanish on $\cW$: $M$ is block diagonal, $\cW$ reduces to Cartesian products of weighted paths, the eigenvectors are separable, and monotonicity is only weak. This is the precise sense in which the diagonals are needed.

\begin{theorem}[Monotone Fiedler vector \tP]\label{thm:monotone}
Let $m,k\ge2$ and let $w\in\cW$ have all weights positive. Then
\begin{enumerate}
\item $\lambda_1$ is a simple eigenvalue of $L$;
\item its eigenvector $\varphi$, normalized by $\varphi(a)<0$, is strictly doubly monotone: $D\varphi>0$;
\item every eigenvector of $L$ that lies in $\cC$ is constant or a positive multiple of $\varphi$.
\end{enumerate}
In particular $\min\varphi$ is attained only at $a$ and $\max\varphi$ only at $b$.
\end{theorem}
\begin{proof}
Let $G=D(\R^P)$. Since the horizontal and vertical edges connect $P$, $\ker D=\R\one$ and $D\colon\one^\perp\to G$ is an isomorphism. By $D(-L)=MD$, $G$ is $M$-invariant and $M|_G$ is conjugate to $-L|_{\one^\perp}$; so the eigenvalues of $M|_G$ are $-\lambda_1\ge-\lambda_2\ge\cdots$, with multiplicity. Since $M$ is Metzler and irreducible (Lemma~\ref{lem:irreducible}), the Perron--Frobenius theorem applied to $M+sI$ for large $s$ (nonnegative, irreducible, with positive diagonal, hence primitive) gives a real eigenvalue $r$ of $M$, algebraically simple, with $\operatorname{Re}\mu<r$ for every other eigenvalue $\mu$; positive right and left eigenvectors $p,q$; and $e^{-rt}e^{tM}\to pq^\top/(q^\top p)$ as $t\to\infty$. Let $f_0(i,j)=j-i$, so $Df_0=\one>0$. Then
\[
e^{-rt}De^{-tL}f_0=e^{-rt}e^{tM}\one\longrightarrow\frac{q^\top\one}{q^\top p}\,p,
\]
a positive multiple of $p$. The left side lies in the closed subspace $G$, hence $p\in G$: $p=D\psi$ with $\psi\in\one^\perp$, and $MD\psi=rD\psi$ gives $D(L\psi+r\psi)=0$, i.e.\ $L\psi=-r\psi$. Thus $-r\in\{\lambda_1,\lambda_2,\dots\}$. Conversely each $-\lambda_i$ is an eigenvalue of $M$, so $-\lambda_1\le r$. Hence $r=-\lambda_1$. As $r$ is algebraically simple for $M$, it is simple for $M|_G$, so $\lambda_1$ is simple and $\varphi=\psi$ satisfies $D\varphi=p>0$. This proves (i) and (ii); the location of the extrema follows since $a$ and $b$ are the least and greatest elements of $(P,\preceq)$. (iii) Let $L\psi=\lambda\psi$ with $\psi\in\cC$ nonconstant. Then $D\psi\ge0$, $D\psi\ne0$ and $MD\psi=-\lambda D\psi$. A nonnegative eigenvector of an irreducible Metzler matrix is a multiple of the Perron vector, so $D\psi\in\R D\varphi$ and $\psi\in\R\varphi+\R\one$. A nonconstant eigenvector has $\lambda\ne0$ and is orthogonal to $\one$, as is $\varphi$; hence $\psi\in\R\varphi$.
\end{proof}

\begin{corollary}[Explicit families \tP]\label{cor:families}
The conclusions of Theorem~\ref{thm:monotone} hold for all $m,k\ge2$ in each of the following cases:
\begin{enumerate}
\item uniform weights $w\equiv1$;
\item weights depending only on the edge direction, $h_{i,j}=h$, $v_{i,j}=v$, $d_{i,j}=d$, for any $h,v,d>0$;
\item $h_{i,j}=\eta_j$, $v_{i,j}=\nu_i$, $d_{i,j}=d$ for arbitrary positive $\eta_j,\nu_i,d$: Cartesian products of two weighted paths with constant diagonals;
\item $d_{i,j}=\alpha_i\beta_j$, $v_{i,j}=c-\tfrac12\alpha_i(\beta_j+\beta_{j-1})$, $h_{i,j}=c-\tfrac12\beta_j(\alpha_i+\alpha_{i-1})$, where the zero-extended sequences $\alpha,\beta$ are positive and concave on their index ranges and $c>\max\alpha\max\beta$. If $\alpha,\beta$ are strictly concave these weights are interior points of $\cW$.
\end{enumerate}
\end{corollary}
\begin{proof}
(i),(ii): interior squares have all cross coefficients $0$, and on the boundary the zero extension gives values in $\{0,d\}$. (iii): $a^\downarrow_{i,j}=d-d_{i,j+1}\in\{0,d\}$, $a^\uparrow_{i,j}=d-d_{i,j-1}\in\{0,d\}$, and symmetrically. (iv): $v_{i,j}-v_{i,j+1}=\tfrac12\alpha_i(\beta_{j+1}-\beta_{j-1})$ is the midpoint of the interval in~\eqref{eq:Wineq}, whose length is $\alpha_i(2\beta_j-\beta_{j+1}-\beta_{j-1})\ge0$; the same holds for $h$, and positivity follows from $c>\max\alpha\max\beta$.
\end{proof}

\begin{remark}[Uniform squares are not injective]\label{rem:uniformsquare}
For $w\equiv1$ and $m=k$, the transposition $\tau(i,j)=(j,i)$ is an automorphism of $K_{m,m}$. Since $\lambda_1$ is simple, $\varphi\circ\tau=\pm\varphi$, and monotonicity forces $\varphi\circ\tau=-\varphi$. Hence $\varphi(i,i)=0$ for all $i$, and $\varphi(i,j)=\varphi(k-1-j,k-1-i)$ by composing with the half-turn. On uniform square grids $\varphi$ is strictly doubly monotone but not injective; an observation of perfection in double precision for $w\equiv1$, $m=k$, is an artefact of rounding. For $w\equiv1$ and all $m,k$ the half-turn gives $\varphi(a)=-\varphi(b)$.
\end{remark}

\begin{example}[Small uniform grids; \tE\ and by hand]\label{ex:small}
$K_{2,2}$: spectrum $\{0,2,4,4\}$ and $\varphi(i,j)=j-i$. $K_{3,3}$: $\lambda_1=1$ and $\varphi(i,j)=j-i$; one checks $L(j-i)=j-i$ vertex by vertex, and a Sturm count shows that $1$ is the smallest positive eigenvalue. $K_{2,3}$: by half-turn antisymmetry $\varphi$ is determined by $(\varphi(0,0),\varphi(0,1),\varphi(0,2))$, an eigenvector of
$\left(\begin{smallmatrix}3&0&1\\0&5&-1\\1&-1&2\end{smallmatrix}\right)$; $\lambda_1\approx1.186393$ is the smallest root of $t^3-10t^2+29t-22$, irreducible over $\mathbb Q$, and $\varphi\approx(-0.5514,0.2622,1;-1,-0.2622,0.5514)$. For all $2\le m\le k\le6$, simplicity of $\lambda_1$ and $D\varphi>0$ were certified independently of Theorem~\ref{thm:monotone}.
\end{example}

\begin{theorem}[Generic perfection near the monotone regime \tP]\label{thm:generic}
Let $U\subset(0,\infty)^E$ be a connected open set on which $\lambda_1$ is simple and the Fiedler vector is strictly doubly monotone; by Theorem~\ref{thm:monotone} and continuity such a $U$ exists around every positive point of $\cW$. There is a relatively closed Lebesgue-null set $Z\subset U$ with empty interior such that for every $w\in U\setminus Z$:
\begin{enumerate}
\item $\varphi$ is injective, hence two-sided perfect, with $a=\arg\min\varphi$ and $b=\arg\max\varphi$;
\item the spectrum of $L$ is simple and no eigenvector vanishes at $a$ or at $b$;
\item $|\varphi(a)|\ne|\varphi(b)|$.
\end{enumerate}
\end{theorem}
\begin{proof}
On $U$, $\lambda_1$ and the projection $\varphi\varphi^\top$ ($\|\varphi\|=1$) are real-analytic, and we may choose $\varphi$ analytically with $\varphi(a)<0<\varphi(b)$. First-order perturbation theory gives, for the edge $e=\{s,t\}$,
\begin{equation}\label{eq:linresp}
\partial_{w_e}\varphi=-(\varphi_s-\varphi_t)(L-\lambda_1)^+(e_s-e_t),
\end{equation}
where $(L-\lambda_1)^+$ is the Moore--Penrose inverse. Let $\ell\in\R^P\setminus\R\one$ with $\ell^\top\varphi(w)=0$ at some $w\in U$, and $g=(L-\lambda_1)^+\ell$. By~\eqref{eq:linresp}, $\partial_{w_e}(\ell^\top\varphi)=-(\varphi_s-\varphi_t)(g_s-g_t)$, and $\varphi_s\ne\varphi_t$ on horizontal and vertical edges. If all these derivatives vanished, $g$ would be constant along horizontal and vertical edges, hence $g=\gamma\one$, and then $\ell=\ell-(\ell^\top\varphi)\varphi=(L-\lambda_1)g=-\lambda_1\gamma\one$, a contradiction. So the analytic function $w\mapsto\ell^\top\varphi(w)$ does not vanish on any open subset of $U$. (i) Apply this to $\ell=e_u-e_v$ for $u\ne v$ (not a multiple of $\one$ since $|P|\ge4$); the union of the zero sets is a proper analytic subset, closed and null, and off it $\varphi$ is injective and Theorem~\ref{thm:reduction} applies. (iii) $|\varphi(a)|=|\varphi(b)|$ iff $\varphi(a)+\varphi(b)=0$; apply the same argument with $\ell=e_a+e_b$. (ii) Let $K_a(w)=\det[e_a,Le_a,\dots,L^{n-1}e_a]$, $n=|P|$. Diagonalizing, $K_a=\pm\prod_iu_i(a)\prod_{i<j}(\lambda_j-\lambda_i)$, so $K_a(w)\ne0$ iff the spectrum is simple and no eigenvector vanishes at $a$. $K_a$ is a polynomial in $w\in\R^E$; it is not the zero polynomial, since with weight $1$ on the edges of a Hamiltonian boustrophedon path starting at $a$ and $0$ elsewhere, $L$ is a Jacobi matrix with simple spectrum whose eigenvectors do not vanish at an endpoint. The same holds for $b$. Take for $Z$ the union of the three exceptional sets.
\end{proof}

\begin{corollary}[Rank of the eigenvector response \tP]\label{cor:eigenrank}
Let $u$ be a locally oriented unit eigenvector for a positive simple eigenvalue $\lambda$ of a connected weighted graph on $n$ vertices, with independent positive edge weights. Form the spanning subgraph of edges $st$ with $u_s\ne u_t$ and let $k_u$ be its number of connected components, including isolated vertices. The derivative of the weight-to-eigenvector map has rank $n-k_u-1$. If this subgraph is connected, the map is a local submersion onto the unit sphere of $\one^\perp$. In particular the weights producing a coordinate tie form a null set in a neighbourhood of that weight.
\end{corollary}
\begin{proof}
Formula~\eqref{eq:linresp} holds for every simple branch, with $\lambda,u$ in place of $\lambda_1,\varphi$. Let $S$ be the span of the incidence vectors of the edges with nonzero increment. Its orthogonal complement consists of vectors constant on each component, so $\dim S=n-k_u$. Moreover $\lambda u=Lu\in S$. The image of the derivative is $(L-\lambda I)^+S$, and the kernel of this pseudoinverse is $\R u\subset S$, proving the rank formula. When $k_u=1$, this rank equals the sphere dimension $n-2$ and remains maximal in a neighbourhood. Every tie hyperplane cuts the sphere in a lower-dimensional subsphere or the empty set. The submersion theorem gives the assertion by taking their finite union of inverse images.
\end{proof}

\begin{remark}
Items (i)--(iii) are the hypotheses under which the companion paper produces an open cone of signals with exact, inequivalent persistence twins~\cite{PaperIII}. Item~(i) for the Fiedler vector also follows from the general theorem that generically weighted Laplacians have eigenvectors with pairwise distinct coordinates~\cite{PinedaFiedler}, whose exceptional set is the zero set of one nonzero integer polynomial; the union with $Z$ is still closed and null.
\end{remark}

\section{Explicit neighbourhoods}\label{sec:explicit}
Theorem~\ref{thm:A} identifies an order-preserving class. There are two ways to turn its uniform member into a quantitative neighbourhood of monotonicity. Perturbing the eigenvector gives a centred box, while perturbing the conductance inequalities gives an explicit shifted box.

\subsection{A centred radius}
At uniform weights the spectral gap bounds the change in the eigenvector. Its smallest oriented increment determines how much change each sign can tolerate. Together they give a radius centred at the weights used in Section~\ref{sec:perron}.

For $f\colon P\to\R$ put $(Af)_v=\sum_{u\sim v}|f_u-f_v|$.
\begin{theorem}[Centred radius \tP]\label{thm:radius}
Let $\varphi$ be the unit Fiedler vector of the uniform Laplacian $L$ on $K_{m,k}$, and put $\gamma=\lambda_2-\lambda_1$, $\mu=\min_{e\in E_h\sqcup E_v}(D\varphi)_e>0$ and $B=\|A\varphi\|_2$. Let
\[
\varepsilon_0=\min\Bigl\{\frac{\gamma}{24},\ \frac{\mu\gamma}{2B+12\mu}\Bigr\}.
\]
If $|w_e-1|<\varepsilon_0$ for every edge, then $\lambda_1(w)$ is simple and the Fiedler vector of $L_w$ is strictly doubly monotone. For all weights in this box outside a closed null set, the conclusions of Theorem~\ref{thm:generic} hold.
\end{theorem}
\begin{proof}
Let $\varepsilon=\max_e|w_e-1|$ and $\Delta=L_w-L=\sum_e\delta_eb_eb_e^\top$, $|\delta_e|\le\varepsilon$. Row $v$ of $\Delta$ has absolute sum at most $2\sum_{e\ni v}|\delta_e|\le12\varepsilon$, since degrees are at most six, so $\|\Delta\|\le12\varepsilon$. Both $L$ and $L_w$ preserve $\one^\perp$, and Weyl's inequality gives $\lambda_1(L_w)\le\lambda_1+12\varepsilon<\lambda_2-12\varepsilon\le\lambda_2(L_w)$ when $24\varepsilon<\gamma$. Let $\varphi'$ be the unit eigenvector of $L_w$ with $\varphi\cdot\varphi'\ge0$, and write $\varphi=\cos\theta\,\varphi'+\sin\theta\,\psi$ with $\psi\perp\varphi'$, $\psi\in\one^\perp$ a unit vector. From $L\varphi=\lambda_1\varphi$ we get $(L_w-\lambda_1)\varphi=\Delta\varphi$; projecting onto $\varphi'^\perp$ gives $\sin\theta(L_w-\lambda_1)\psi=\Pi\Delta\varphi$, and $\psi$ is spanned by eigenvectors of $L_w$ with eigenvalues $\ge\lambda_2-12\varepsilon$. Hence $|\sin\theta|\le\|\Delta\varphi\|/(\gamma-12\varepsilon)$. Next $|(\Delta\varphi)_v|\le\varepsilon(A\varphi)_v$, so $\|\Delta\varphi\|\le\varepsilon B$, and $\|\varphi-\varphi'\|^2=2-2\cos\theta\le2\sin^2\theta$. For an oriented edge $(p,q)$,
\[
|(\varphi_p-\varphi_q)-(\varphi'_p-\varphi'_q)|\le\sqrt2\|\varphi-\varphi'\|\le\frac{2\varepsilon B}{\gamma-12\varepsilon},
\]
which is $<\mu$ exactly when $\varepsilon<\mu\gamma/(2B+12\mu)$. Then $D\varphi'>0$. The box is open and connected, so Theorem~\ref{thm:generic} applies to it.
\end{proof}

\noindent\tE\ The three quantities can be certified for a given size: an exact $LDL^\top$ inertia count at a rational $\beta$ shows that exactly two eigenvalues lie below $\beta$, so $\lambda_2\ge\beta$; an integer vector $y\perp\one$ has Rayleigh quotient $\rho\ge\lambda_1$, so $\gamma\ge\beta-\rho$; the residual of $y$ gives $\|\varphi-y/\|y\|\|\le\eta$, whence $\mu\ge\min D(y/\|y\|)-\sqrt2\eta$ and $B\le\|A(y/\|y\|)\|+12\eta$. All comparisons are in rationals. For $N\ge64$ the exact factorization is too slow and is replaced by the following equally rigorous device.

\begin{lemma}[Approximate inertia \tP]\label{lem:approxinertia}
Let $B$ be real symmetric, $\hat L$ unit lower triangular, $\hat D$ diagonal and nonsingular with exactly $\kappa$ negative entries, and $e\ge\|B-\hat L\hat D\hat L^\top\|_\infty$. Then $B$ has at most $\kappa$ eigenvalues $\le-e$.
\end{lemma}
\begin{proof}
$E=B-\hat L\hat D\hat L^\top$ is symmetric with $\|E\|_2\le\|E\|_\infty\le e$, so $B+eI\succeq\hat L\hat D\hat L^\top$. By Sylvester's law of inertia $\hat L\hat D\hat L^\top$ has exactly $\kappa$ negative eigenvalues and no zero eigenvalue, so its $(\kappa+1)$-st smallest eigenvalue is positive, and by monotonicity of ordered eigenvalues so is that of $B+eI$.
\end{proof}
We apply it to $B=\Pi(L-\beta I)\Pi^\top$ with a dyadic $\beta$ and a nested-dissection permutation $\Pi$; $\hat L,\hat D$ are a floating-point factorization rounded to dyadic rationals and $e$ is computed exactly in integer arithmetic. If $\kappa=2$ then $\lambda_2>\beta-e$. Both methods were run for $N=8,16,24$ and agree; for $N=64$ the exact residual is $e\approx5\cdot10^{-12}$.

\begin{table}[ht]
\centering
\small
\begin{tabular}{rcccc}
\toprule
$N$ & $\gamma_{\rm lo}$ & $\mu_{\rm lo}$ & $B_{\rm hi}$ & $\varepsilon_0\ge$ \\
\midrule
4 & $7.144\cdot10^{-1}$ & $1.370\cdot10^{-1}$ & $2.006\cdot10^{0}$ & $1.730\cdot10^{-2}$\\
8 & $2.105\cdot10^{-1}$ & $1.935\cdot10^{-2}$ & $1.139\cdot10^{0}$ & $1.622\cdot10^{-3}$\\
16 & $5.636\cdot10^{-2}$ & $2.507\cdot10^{-3}$ & $5.993\cdot10^{-1}$ & $1.150\cdot10^{-4}$\\
32 & $1.452\cdot10^{-2}$ & $3.169\cdot10^{-4}$ & $3.064\cdot10^{-1}$ & $7.462\cdot10^{-6}$\\
64$^*$ & $3.681\cdot10^{-3}$ & $3.976\cdot10^{-5}$ & $1.548\cdot10^{-1}$ & $4.720\cdot10^{-7}$\\
128$^*$ & $9.263\cdot10^{-4}$ & $4.976\cdot10^{-6}$ & $7.777\cdot10^{-2}$ & $2.900\cdot10^{-8}$\\
256$^*$ & $2.323\cdot10^{-4}$ & $6.081\cdot10^{-7}$ & $3.898\cdot10^{-2}$ & $1.811\cdot10^{-9}$\\
\bottomrule
\end{tabular}
\caption{\tE\ Theorem~\ref{thm:radius} on $K_{N,N}$ with uniform weights. The first three columns display the computed enclosure endpoints, rounded to nearest for readability. The last column gives a rational lower bound, rounded down, for $\varepsilon_0$. Rows marked $^*$ use Lemma~\ref{lem:approxinertia}.}
\label{tab:radius}
\end{table}

On squares, Proposition~\ref{prop:gap} and Corollary~\ref{cor:sharpaxis} show that $\gamma\asymp N^{-2}$, $B\asymp N^{-1}$ and $\mu\asymp N^{-3}$. The resulting spectral certificate has order $N^{-4}$. The actual monotonicity threshold has the larger order given by Theorem~\ref{thm:C} after subtraction of one.

\subsection{Uniform spectral gap and a polynomial radius}
To use the centred-radius formula at arbitrary size, we need bounds on its spectral inputs. A uniform comparison gives simplicity at fixed contrast, also needed for Theorem~\ref{thm:B}, and the estimates on squares give a polynomial radius.

\begin{proposition}[Uniform gap \tP]\label{prop:gap}
Let $N=\max(m,k)$. There are absolute constants $0<a_0\le A_0$ such that the uniform Laplacian satisfies $a_0N^{-2}\le\lambda_1\le A_0N^{-2}$ and $a_0N^{-2}\le\lambda_2-\lambda_1\le A_0N^{-2}$. Consequently there is $c_{\rm sp}>1$, independent of $m,k$, such that $\lambda_1(w)$ is simple for every $w\in[1/c_{\rm sp},c_{\rm sp}]^E$.
\end{proposition}
\begin{proof}
By transposition take $m=N\ge k$, and write $\nu_r(n)=4\sin^2(\pi r/(2n))$ for the eigenvalues of the path Laplacian on $n$ vertices. The form of $L$ dominates that of the Cartesian product of two paths. For an $i$-dependent test the Rayleigh quotient is $(2-1/k)$ times the path quotient on $m$ vertices, since a vertical cut has $k$ axial and $k-1$ diagonal edges while a layer has $k$ vertices. Min--max gives $\nu_1(N)\le\lambda_1\le(2-1/k)\nu_1(N)$ and, when $N\ge3$, $\lambda_2\le(2-1/k)\nu_2(N)$; for $N=2$ use Example~\ref{ex:small}. If $k\le N/2$, then $\nu_1(k)\ge\nu_2(N)$, so the third eigenvalue of the Cartesian product is $\nu_2(N)$ and
\[
\lambda_2-\lambda_1\ge\nu_2(N)-(2-1/k)\nu_1(N)\ge\nu_1(N)\ge4N^{-2},
\]
using $\nu_2(N)/\nu_1(N)=4\cos^2(\pi/(2N))\ge3$ for $N\ge3$. If $k>N/2$ and $N^2(\lambda_2-\lambda_1)\to0$ along a sequence, embed the grids in equilateral meshes of size $h=1/(N-1)$ on $60^\circ/120^\circ$ parallelograms with side lengths $1$ and $\ell\in[1/2,1]$, pass to a subsequence with $\ell\to\ell_0$, and pull back to a fixed reference domain. The exact mass and stiffness identities of Lemma~\ref{lem:spiralweights} and Lemma~\ref{lem:mass} below show that the first three scaled eigenvalues $2\lambda_j/(3h^2)$ converge to the first three Neumann eigenvalues of the limit parallelogram, which is a lip domain distinct from a square, so its first positive eigenvalue is simple~\cite{AtarBurdzy}; this contradicts $N^2(\lambda_2-\lambda_1)\to0$. Finitely many sizes have a positive gap by Theorem~\ref{thm:monotone}. Hence $\inf_{m,k}\lambda_2/\lambda_1>1$. Choose $1<c_{\rm sp}<(\inf\lambda_2/\lambda_1)^{1/2}$. For $w$ in the contrast box, $c_{\rm sp}^{-1}L\preceq L_w\preceq c_{\rm sp}L$ as quadratic forms, so $\lambda_2(w)\ge\lambda_2/c_{\rm sp}>c_{\rm sp}\lambda_1\ge\lambda_1(w)$.
\end{proof}

\begin{proposition}[Explicit centred bounds \tP]\label{prop:explicitcentered}
Let $d=m+k-2$, $D_0=2d-1$ and $n=mk$. For uniform weights, $\mu\ge7^{-D_0}/(d\sqrt n)$, $\gamma\ge7^{-2D_0}/D_0$ and $B\le12$; hence $\varepsilon_0$ in Theorem~\ref{thm:radius} has an explicit positive lower bound for every size. For aspect ratios in a compact subset of $(0,\infty)$, $\mu\ge c\,N^{-q}$ for some finite $q$, and $\varepsilon_0$ is bounded below by a positive inverse power of $N$.
\end{proposition}
\begin{proof}
For uniform weights $A_0=M+7I$ is nonnegative, each nonzero entry including the loops is at least one, and its spectral radius is $\rho=7-\lambda_1\le7$. Each of the two axis edge families has directed diameter at most $d-1$ and there are cross arcs in both directions (Lemma~\ref{lem:irreducible}), so every entry of $A_0^{D_0}$ is at least one. With $p=D\varphi>0$, $\rho^{D_0}p_i\ge p_j$ for all $i,j$. The oscillation of a unit mean-zero vector is at least $1/\sqrt n$ and its extremal corners are joined by a monotone path of length $d$, so $\max p\ge1/(d\sqrt n)$ and $\mu\ge7^{-D_0}/(d\sqrt n)$. The stochastic matrix $\rho^{-1}\operatorname{diag}(p)^{-1}A_0\operatorname{diag}(p)$ has every entry of its $D_0$-th power at least $7^{-2D_0}$; removing this mass in a fixed column contracts oscillations by $1-7^{-2D_0}$, and applying this to an eigenvector at the shifted eigenvalue $(7-\lambda_2)/\rho$ gives $\gamma\ge7^{-2D_0}/D_0$. Finally $B^2\le12\lambda_1\le12\cdot12$ by double counting edges. For the polynomial bound on comparable rectangles, $U=D\varphi$ satisfies $MU=-\lambda_1U$. In the interior of the two difference grids this is the uniform triangular-lattice equation; lifting $U$ to $U(x)e^{\alpha n}$ on the product with $\Z$, $2(\cosh\alpha-1)=\lambda_1$, gives a positive harmonic function to which the scale-invariant elliptic Harnack inequality of Delmotte~\cite{Delmotte} applies. Within each of the two rectangular edge arrays, start a bounded number of steps inside the boundary. Along a segment toward the centre the distance to the boundary grows at least linearly in the distance travelled, up to constants depending only on the aspect bound. Dyadic pieces of this segment can therefore be covered by a bounded number of overlapping balls at each scale, with doubled balls in the uniform interior stencil. Use these balls at height zero in the product graph. The final bounded number of boundary steps cost at most a factor six each: if $M_{ij}\ge1$, then $U_j\le(-M_{ii}-\lambda_1)U_i\le6U_i$. Same-type adjacent edges have arcs in both directions. Thus within each family the maximum is at most a fixed power of $N$ times its minimum. A cross arc in each direction relates the two families by the same one-step inequality. This gives $\min U\ge cN^{-q}\max U$ and, with $\max U\ge1/(2N^2)$, $\mu\ge c'N^{-q-2}$. Together with $\gamma\asymp N^{-2}$ from Proposition~\ref{prop:gap} and $2\lambda_1\le B^2\le12\lambda_1$, Theorem~\ref{thm:radius} gives the claim.
\end{proof}

\subsection{An explicit open box for every size}
The conductance inequalities of Section~\ref{sec:generator} give another quantitative statement. Moving the centre slightly into the order-preserving cone leaves room to vary every edge independently. The resulting box is the one used for twin images in the companion paper.

For $m,k\ge2$ put $Q=(m-1)^2+(k-1)^2$, $i_0=(m-2)/2$, $j_0=(k-2)/2$, and for $\eta>0$ define $w^\eta$ by
\[
h_{i,j}=1-\eta\,i(m-1-i),\qquad v_{i,j}=1-\eta\,j(k-1-j),\qquad d_{i,j}=1-\eta\bigl((i-i_0)^2+(j-j_0)^2\bigr).
\]
\begin{theorem}[Explicit box \tP\ and \tE]\label{thm:box}
Let $0<\eta\le1/(Q+1)$. Every weight vector $w$ with $\max_e|w_e-w^\eta_e|<\eta/4$ is positive, belongs to $\cW$, and satisfies $1-\eta(Q+1)/4<w_e<1+\eta/4$. Hence $\lambda_1(w)$ is simple and its eigenvector is strictly doubly monotone, and for all such $w$ outside a closed null set the conclusions of Theorem~\ref{thm:generic} hold. In particular, for every $\varepsilon\in(0,1/4]$ the $\varepsilon$-neighbourhood of the uniform weights in the maximum norm contains the box of radius $\varepsilon/(Q+1)$ centred at $w^\eta$, $\eta=4\varepsilon/(Q+1)$. For $K_{N,N}$ the radius is $\varepsilon/(2(N-1)^2+1)$.
\end{theorem}
\begin{proof}
Since $i(m-1-i)\le(m-1)^2/4$ and $(i-i_0)^2\le(m-2)^2/4$, and likewise in $j$, we have $1-\eta Q/4\le w^\eta_e\le1$. A direct computation gives $v_{i,j}-v_{i,j+1}=-2\eta(j-j_0)$ and, for $0\le j\le k-3$, $d_{i,j}-d_{i,j+1}=\eta(2(j-j_0)+1)$. With the zero extension of $d$,
\[
a^\downarrow_{i,j}=\eta\ (j\le k-3),\quad a^\downarrow_{i,k-2}=d_{i,k-2}-\eta(k-2),\quad a^\uparrow_{i,j}=\eta\ (j\ge1),\quad a^\uparrow_{i,0}=d_{i,0}-\eta(k-2),
\]
and symmetrically $b^\rightarrow_{i,j}=\eta$ for $i\le m-3$, $b^\rightarrow_{m-2,j}=d_{m-2,j}-\eta(m-2)$, $b^\leftarrow_{i,j}=\eta$ for $i\ge1$, $b^\leftarrow_{0,j}=d_{0,j}-\eta(m-2)$. Since $k-2\le(k-1)^2/4$ and $m-2\le(m-1)^2/4$, the exceptional values are at least $1-\eta Q/2>1/2>\eta$. So every cross coefficient of $w^\eta$ is at least $\eta$ (with equality except on the grid $K_{2,2}$, where the only square is exceptional). Each cross coefficient is a signed sum of at most four weights, hence stays positive when every weight moves by less than $\eta/4$; and the weights stay above $1-\eta Q/4-\eta/4\ge3/4$. So $w\in\cW$ has positive weights and Theorem~\ref{thm:monotone} applies. The box is open and connected, so Theorem~\ref{thm:generic} applies to it. For the last assertion, $|w_e-1|<\eta/4+\eta Q/4=\varepsilon$. \tE\ The range of the weights, the smallest cross coefficient and membership in $\cW$ of random and extreme perturbations were checked in exact arithmetic for ten sizes.
\end{proof}

\begin{remark}\label{rem:boxsize}
The radius $\varepsilon/(Q+1)$ is of order $\varepsilon/N^2$, and this is forced by the method: slack $\sigma$ in~\eqref{eq:Wineq} needs second differences of $d$ of size $\sigma$, hence a variation of $d$ of order $\sigma N^2$ across the grid. Theorems~\ref{thm:radius} and~\ref{thm:box} are complementary: the first is centred at $w\equiv1$ and needs a certificate or the weak bound of Proposition~\ref{prop:explicitcentered} for each size; the second needs none, but its box does not contain $w\equiv1$, which lies on the boundary of $\cW$ for $m,k\ge3$.
\end{remark}

\section{The spiral: monotonicity fails at every contrast}\label{sec:spiral}

The explicit boxes of Section~\ref{sec:explicit} shrink with size. To show that monotonicity can actually fail at arbitrarily small contrast, we build a conductivity that rotates around an interior point $x_0$. Its eigenfunctions have directional derivatives of both signs near $x_0$, and a lattice limit transfers that obstruction to Theorem~\ref{thm:C}(i).

Besides elementary arguments, the proof uses Rellich's compactness theorem, density of $C^2(\overline\Omega)$ in $H^1(\Omega)$ for a convex polygon, interior elliptic regularity, the behaviour of Bessel functions at the origin~\cite{DLMF}, and unique continuation for second-order elliptic equations with Lipschitz principal part~\cite{AKS}.

\subsection{Spiral weights}
We sample a rotating conductivity on the equilateral mesh. A directional derivative on each triangle is exactly a scaled horizontal edge difference. This identity lets the continuum argument detect failure of a specific discrete sign.

Let $\beta=(1,0)$, $\alpha=(-\frac12,-\frac{\sqrt3}2)$ and $\Omega=\{s\alpha+t\beta:0<s,t<1\}$, the open rhombus of side one. For $N\ge2$ put $h=1/(N-1)$ and embed $K_{N,N}$ by $(i,j)\mapsto h(i\alpha+j\beta)$. The triangles become equilateral triangles of side $h$, forming a triangulation $\mathcal T_h$ of $\Omega$. A function $f\colon P\to\R$ is identified with the continuous function on $\overline\Omega$ that is affine on each triangle; $V_h$ denotes the space of these functions. Each triangle has exactly one edge parallel to $\beta$, a horizontal edge of $K_{N,N}$; hence
\begin{equation}\label{eq:dbeta}
\partial_\beta f=H_f(e)/h\qquad\text{on each triangle whose horizontal edge is }e.
\end{equation}

Fix $x_0\in\Omega$, $\rho>0$ with $B(x_0,\rho)\subset\Omega$, and a Lipschitz $\chi\colon[0,\infty)\to[0,1]$ with $\chi=1$ on $[0,\rho]$. With $e_r$ the radial unit vector about $x_0$ and $e_\theta$ its rotation by $+90^\circ$, put, for $0\le b<1$,
\[
A(x)=I+b\,\chi(|x-x_0|)\,S(x),\qquad S=e_r\otimes e_\theta+e_\theta\otimes e_r\ (x\ne x_0),\qquad A(x_0)=I.
\]
$S$ is symmetric with eigenvalues $\pm1$, so $(1-b)I\le A\le(1+b)I$. $A$ is locally Lipschitz on $\Omega\setminus\{x_0\}$ and real-analytic on $D^*=B(x_0,\rho)\setminus\{x_0\}$, where in polar coordinates about $x_0$
\begin{equation}\label{eq:polar}
A\nabla u\cdot\nabla u=u_r^2+\frac{u_\theta^2}{r^2}+\frac{2b}{r}u_ru_\theta,\qquad \operatorname{div}(A\nabla u)=u_{rr}+\frac{u_r}r+\frac{u_{\theta\theta}}{r^2}+\frac{2b}ru_{r\theta}.
\end{equation}
For $T\in\mathcal T_h$ with centroid $c_T$ and barycentric coordinates $\lambda_a$, and an edge $ab$ of $T$, put $k^T_{ab}=-|T|\nabla\lambda_a\cdot A(c_T)\nabla\lambda_b$. The \emph{spiral weights} are
\[
w_e=\sqrt3\sum_{T\supset e}k^T_e\quad(e\text{ interior, two triangles}),\qquad w_e=2\sqrt3\,k^T_e\quad(e\subset\partial\Omega,\text{ one triangle}).
\]
Let $A_h$ be the piecewise constant field equal to $A(c_T)$ on $T$.

\begin{lemma}[\tP]\label{lem:spiralweights}
\leavevmode
\begin{enumerate}
\item For $b=0$ the spiral weights are the uniform weights.
\item For $0\le b<\frac12$ every spiral weight lies in $[1-2b,1+2b]$; after multiplication by $(1-4b^2)^{-1/2}$, which does not change the eigenvectors, all weights lie in $[1/c,c]$ with $c=\sqrt{(1+2b)/(1-2b)}$.
\item For every $f\in V_h$,
\[
\sum_ew_e(f_u-f_v)^2=\sqrt3\bigl(\mathcal A_h(f)+\mathcal B_h(f)\bigr),
\]
where $\mathcal A_h(f)=\int_\Omega A_h\nabla f\cdot\nabla f$ and $\mathcal B_h(f)=\sum_{e\subset\partial\Omega}k^T_e(f_u-f_v)^2$,
and $\frac{\sqrt3}6(1-2b)\le k^T_e\le\frac{\sqrt3}6(1+2b)$ for every edge $e$ of every triangle $T$.
\end{enumerate}
\end{lemma}
\begin{proof}
On an equilateral triangle the barycentric gradients have length $2/(\sqrt3h)$ and pairwise angle $120^\circ$, and $|T|=\sqrt3h^2/4$; so $-|T|\nabla\lambda_a\cdot\nabla\lambda_b=\frac{\sqrt3}6$ and $|T||\nabla\lambda_a||\nabla\lambda_b|=\frac{\sqrt3}3$. Hence $|k^T_{ab}-\frac{\sqrt3}6|\le\frac{\sqrt3}3\|A(c_T)-I\|\le\frac{\sqrt3}6\cdot2b$, which gives the bounds on $k^T_e$ and then (i) and (ii). For (iii): since $\sum_a\nabla\lambda_a=0$, for $f$ affine on $T$, $\int_TA(c_T)\nabla f\cdot\nabla f=\sum_{ab\subset T}k^T_{ab}(f_a-f_b)^2$; sum over $T$ and compare with the definition of $w_e$.
\end{proof}

\subsection{Eigenfunctions of the spiral operator near the centre}
The mesh construction reduces the obstruction to a local question about the differential operator. Separating angular Fourier components near the centre shows that a nonconstant eigenfunction cannot have a directional derivative of one sign there.

\begin{proposition}[\tP]\label{prop:spiraleig}
Let $0<b<1$, $\mu>0$, and let $u\in H^1(\Omega)$, $u\not\equiv0$, satisfy $\int_\Omega A\nabla u\cdot\nabla\phi=\mu\int_\Omega u\phi$ for all $\phi\in H^1(\Omega)$. Then for every unit vector $e$ and every $\delta>0$, each of the sets $\{x\in B(x_0,\delta):\partial_eu(x)>0\}$ and $\{x\in B(x_0,\delta):\partial_eu(x)<0\}$ has nonempty interior.
\end{proposition}
\begin{proof}
Since $A$ is smooth in $D^*$, interior regularity gives $u\in C^\infty(D^*)$, and by~\eqref{eq:polar}
\begin{equation}\label{eq:spiralpde}
u_{rr}+\frac{u_r}r+\frac{u_{\theta\theta}}{r^2}+\frac{2b}ru_{r\theta}+\mu u=0\qquad\text{in }D^*.
\end{equation}

\emph{Step 1: a Fourier--Bessel representation.} For $n\in\Z$ and $0<r<\rho$ let $u_n(r)=\frac1{2\pi}\int_0^{2\pi}u(r,\theta)e^{-in\theta}d\theta$. Multiplying~\eqref{eq:spiralpde} by $e^{-in\theta}$ and integrating,
\[
u_n''+(1+2ibn)\frac{u_n'}r-\frac{n^2}{r^2}u_n+\mu u_n=0.
\]
Put $s=\sqrt{1-b^2}$ and $g_n=r^{ibn}u_n$. A direct computation gives $g_n''+g_n'/r+(\mu-n^2s^2/r^2)g_n=0$, Bessel's equation of order $\nu=|n|s$ in the variable $\sqrt\mu\,r$; so $u_n=r^{-ibn}(c_nJ_\nu(\sqrt\mu r)+c_n'Y_\nu(\sqrt\mu r))$. By Parseval, $\int_0^\rho(|u_n'|^2+n^2|u_n|^2/r^2)r\,dr\le\frac1{2\pi}\int_{D^*}|\nabla u|^2<\infty$. As $z\to0$, $J_\nu$ is bounded, $|Y_\nu(z)|\sim\frac{\Gamma(\nu)}\pi(2/z)^\nu$ for $\nu>0$, and $Y_0'(z)=-Y_1(z)\sim\frac2{\pi z}$~\cite[\S10.7]{DLMF}; so the integral diverges unless $c'_n=0$. Thus $u_n(r)=c_nr^{-ibn}J_{|n|s}(\sqrt\mu r)$, and $c_{-n}=\overline{c_n}$ because $u$ is real.

\emph{Step 2: normalization and bounds.} For $\nu\ge0$ write $J_\nu(z)=\frac{(z/2)^\nu}{\Gamma(\nu+1)}\Theta_\nu(z)$, $\Theta_\nu(z)=\sum_{k\ge0}\frac{(-z^2/4)^k}{k!(\nu+1)_k}$. For $0\le z^2\le2$ this series is alternating with decreasing terms, so $\frac12\le\Theta_\nu(z)\le1$; differentiating termwise, $\Theta_\nu'=-\frac{z}{2(\nu+1)}\Theta_{\nu+1}$, so $|\Theta'_\nu(z)|\le z/2$. Fix $r_1\in(0,\rho)$ with $\mu r_1^2\le2$. For $0<r\le r_1$,
\[
u_n(r)=d_nr^{|n|s-ibn}\vartheta_n(r),\qquad\vartheta_n(r)=\Theta_{|n|s}(\sqrt\mu r)\in[\tfrac12,1],\qquad|r\vartheta_n'(r)|\le\tfrac12\mu r^2\le1,
\]
with $d_n=c_n(\sqrt\mu/2)^{|n|s}/\Gamma(|n|s+1)$ and $d_{-n}=\overline{d_n}$. Parseval on the circle $r=r_1$ gives $\sum_n|u_n(r_1)|^2<\infty$, hence $|d_n|\le Cr_1^{-|n|s}$, and therefore $|u_n(r)|\le C(r/r_1)^{|n|s}$ and $|u_n'(r)|\le C(|n|+1)(r/r_1)^{|n|s}/r$ for $0<r<r_1$. In particular the Fourier series of $u$, $u_r$ and $u_\theta$ converge absolutely.

\emph{Step 3: the complex gradient.} Identify $\R^2$ with $\mathbb C$. In $D^*$ the gradient $\nabla u=u_re_r+\frac{u_\theta}re_\theta$ is the complex number $G=e^{i\theta}(u_r+iu_\theta/r)$, and $\partial_eu=\operatorname{Re}(e^{-i\psi}G)$ for $e=(\cos\psi,\sin\psi)$. By Step~2, for $0<r<r_1$,
\[
G=\sum_{n\in\Z}G_n(r)e^{i(n+1)\theta},\qquad G_n=u_n'-\frac nru_n=d_nr^{|n|s-ibn-1}\bigl((|n|s-ibn-n)\vartheta_n+r\vartheta_n'\bigr).
\]
Here $|n|s-ibn-n=n\kappa$ for $n\ge1$ and $=|n|\kappa'$ for $n\le-1$, with $\kappa=s-1-ib$ and $\kappa'=s+1+ib$; note $\kappa\ne0$ because $b\ne0$. The mean of $\partial_eu$ over the circle of radius $r$ is
\[
M(r):=\frac1{2\pi}\int_0^{2\pi}\partial_eu\,d\theta=\operatorname{Re}\bigl(e^{-i\psi}G_{-1}(r)\bigr),\qquad G_{-1}(r)=d_{-1}r^{s-1+ib}\bigl(\kappa'\vartheta_1(r)+r\vartheta_1'(r)\bigr).
\]

\emph{Step 4: the case $d_1\ne0$.} As $r\to0$, $\vartheta_1(r)\to1$ and $r\vartheta_1'(r)\to0$, so
\[
M(r)=|d_1||\kappa'|r^{s-1}\bigl(\cos(b\log r+\omega_0)+o(1)\bigr),\qquad\omega_0=\arg d_{-1}+\arg\kappa'-\psi.
\]
Since $b>0$, the cosine equals $+1$ and $-1$ at arbitrarily small radii, so there are $r',r''<\delta$ with $M(r')>0>M(r'')$. A continuous function with positive (negative) mean on a circle is positive (negative) on an arc, and $\partial_eu$ is continuous in $D^*$; this proves the claim. Geometrically, the circular mean of the gradient turns by the angle $b\log(r_2/r_1)$ between radii $r_1<r_2$.

\emph{Step 5: the case $d_1=0$.} Then $M\equiv0$ on $(0,r_1)$. If for some $r<\delta'=\min(\delta,r_1)$ the function $\theta\mapsto\partial_eu(r,\theta)$ is not identically zero, it takes both signs and we conclude as in Step~4. Otherwise $\partial_eu\equiv0$ on $B(x_0,\delta')\setminus\{x_0\}$. The $k$-th Fourier coefficient of $2\operatorname{Re}(e^{-i\psi}G)$ is $e^{-i\psi}G_{k-1}+e^{i\psi}\overline{G_{-k-1}}$, so $G_n=-e^{2i\psi}\overline{G_{-n-2}}$ for all $n$ and $0<r<\delta'$. For $n\ge1$, Step~2 gives
\[
|G_n(r)|\ge|d_n|r^{ns-1}\bigl(\tfrac12n|\kappa|-\tfrac12\mu r^2\bigr),\qquad|G_{-n-2}(r)|\le|d_{n+2}|r^{(n+2)s-1}\bigl((n+2)|\kappa'|+1\bigr);
\]
dividing by $r^{ns-1}$ and letting $r\to0$ yields $d_n=0$ for every $n\ge1$, hence for every $n\ne0$. So $u=u_0(r)$ is radial in $B(x_0,\delta')$, and $\partial_eu=u_0'(r)\cos(\theta-\psi)\equiv0$ forces $u_0'\equiv0$. But $u_0'(r)=-d_0\frac{\mu r}2\Theta_1(\sqrt\mu r)$ with $\Theta_1\ge\frac12$, so $d_0=0$ and $u\equiv0$ on $B(x_0,\delta')$.

\emph{Step 6: unique continuation.} $\Omega\setminus\{x_0\}$ is connected, $A$ is locally Lipschitz there, and $u$ solves $\operatorname{div}(A\nabla u)+\mu u=0$ and vanishes on an open subset. By unique continuation for elliptic equations with Lipschitz principal part~\cite{AKS}, $u\equiv0$ in $\Omega$, a contradiction.
\end{proof}

\subsection{From the lattice to the continuum}
To apply the local obstruction to a Fiedler vector, we must identify the limit of discrete first modes. Equal vertex masses at the boundary differ from finite-element masses. The estimates below control this difference and give the variational convergence needed in the final step.

Let $m_0=\frac{\sqrt3}2h^2$ and, for a vertex $v$, $m_v=n_v\frac{\sqrt3}{12}h^2$, where $n_v$ is the number of triangles at $v$ (six in the interior, three on the open sides, two and one at the obtuse and acute corners); so $m_v=m_0$ in the interior and $0<m_v<m_0$ on $\partial\Omega$.

\begin{lemma}[Lumped mass \tP]\label{lem:mass}
For $f\in V_h$ with vertex values $f_v$ put $\mathcal M_h(f)=\int_\Omega f^2+\frac{h^2}8\int_\Omega|\nabla f|^2$ and $\mathcal N_h(f)=\sum_{v\in\partial\Omega}(m_0-m_v)f_v^2\ge0$. Then
\begin{enumerate}
\item $m_0\sum_vf_v^2=\mathcal M_h(f)+\mathcal N_h(f)$;
\item $\int_\Omega f=m_0\sum_vf_v-\sum_{v\in\partial\Omega}(m_0-m_v)f_v$, and $\bigl|\sum_{v\in\partial\Omega}(m_0-m_v)f_v\bigr|\le(2\sqrt3h)^{1/2}\mathcal N_h(f)^{1/2}$;
\item for $N\ge16$, $\mathcal N_h(f)\le26h\bigl(\int_\Omega f^2+\int_\Omega|\nabla f|^2\bigr)$.
\end{enumerate}
\end{lemma}
\begin{proof}
For $f$ affine on a triangle $T$ with vertex values $f_1,f_2,f_3$, $\frac{|T|}3\sum f_a^2-\int_Tf^2=\frac{|T|}{12}\sum_{a<b}(f_a-f_b)^2$ and, $T$ being equilateral, $\int_T|\nabla f|^2=\frac{\sqrt3}6\sum_{a<b}(f_a-f_b)^2$; so $\frac{|T|}3\sum f_a^2=\int_Tf^2+\frac{h^2}8\int_T|\nabla f|^2$. Summing over $T$ gives $\sum_vm_vf_v^2=\mathcal M_h(f)$, which is~(i). Likewise $\int_Tf=\frac{|T|}3\sum f_a$ gives $\int_\Omega f=\sum_vm_vf_v$; the inequality in~(ii) is Cauchy--Schwarz with $\sum_{v\in\partial\Omega}(m_0-m_v)\le4(N-1)m_0=2\sqrt3h$. (iii) For the side $j=0$: $f(i,0)=f(i,j)-\sum_{l<j}H(i,l)$, so $f(i,0)^2\le2f(i,j)^2+2(N-1)\sum_lH(i,l)^2$; averaging over $j$ and summing over $i$, $\sum_if(i,0)^2\le\frac2N\sum_vf_v^2+2(N-1)\sum_{e\in E_h}H(e)^2$. Treating the four sides in the same way, $\sum_{v\in\partial\Omega}f_v^2\le\frac8N\sum_vf_v^2+4(N-1)\sum_e(f_u-f_v)^2$, and the last sum is at most $2\sqrt3\int_\Omega|\nabla f|^2$. Multiplying by $m_0$ and using~(i), $\mathcal N_h\le\frac8N(\mathcal M_h+\mathcal N_h)+12h\int|\nabla f|^2$; for $N\ge16$ this gives $\mathcal N_h\le\frac{16}N\mathcal M_h+24h\int|\nabla f|^2$, and $16/N\le16h$ and $(16/N)h^2/8\le2h$ give~(iii).
\end{proof}

\begin{proposition}[Spectral convergence \tP]\label{prop:spiralconv}
Fix $b\in[0,\frac12)$, $x_0$ and $\chi$, let $\lambda_1(N)$ be the smallest positive eigenvalue of the spiral Laplacian on $K_{N,N}$, and let $f_N$ be any eigenvector for $\lambda_1(N)$ normalized by $m_0\sum_vf_N(v)^2=1$. Then
\begin{enumerate}
\item $\mu_h:=\frac{2\lambda_1(N)}{3h^2}\to\mu:=\min\bigl\{\int_\Omega A\nabla v\cdot\nabla v:v\in H^1(\Omega),\ \int_\Omega v=0,\ \int_\Omega v^2=1\bigr\}>0$;
\item every sequence of sizes has a subsequence along which $f_N\to u$ in $L^2(\Omega)$, where $u\in H^1(\Omega)$, $\int u^2=1$, $\int u=0$, and $\int_\Omega A\nabla u\cdot\nabla\phi=\mu\int_\Omega u\phi$ for all $\phi\in H^1(\Omega)$.
\end{enumerate}
\end{proposition}
\begin{proof}
By Lemmas~\ref{lem:spiralweights}(iii) and~\ref{lem:mass}(i), for $f\in V_h\setminus\{0\}$,
\[
\frac{\sum_ew_e(f_u-f_v)^2}{\sum_vf_v^2}=\frac{3h^2}2\mathcal R_h(f),\qquad\mathcal R_h(f)=\frac{\mathcal A_h(f)+\mathcal B_h(f)}{\mathcal M_h(f)+\mathcal N_h(f)},
\]
so $\mu_h=\min\{\mathcal R_h(f):\sum_vf_v=0\}$, attained at $f_N$, with $(\mathcal M_h+\mathcal N_h)(f_N)=1$ and $(\mathcal A_h+\mathcal B_h)(f_N)=\mu_h$.

\emph{Upper bound.} Given $\varepsilon>0$ pick $v\in C^2(\overline\Omega)$ with $\int v=0$, $\int v^2=1$ and $\int A\nabla v\cdot\nabla v\le\mu+\varepsilon$. Let $I_hv\in V_h$ be its interpolant and $g=I_hv-\bar v_h$ with $\bar v_h=N^{-2}\sum_vv(x_v)$, so $\sum_vg_v=0$. As $h\to0$: $I_hv\to v$ in $W^{1,\infty}$; $\bar v_h\to0$; $\mathcal A_h(g)\to\int A\nabla v\cdot\nabla v$ since $A_h\to A$ boundedly and almost everywhere; $\mathcal B_h(g)\le\frac{\sqrt3}6(1+2b)4(N-1)h^2\|\nabla v\|_\infty^2\to0$; $\mathcal M_h(g)\to1$; and $\mathcal N_h(g)\le m_04(N-1)\|g\|_\infty^2\to0$. Hence $\limsup\mu_h\le\mu+\varepsilon$.

\emph{Compactness.} For large $N$, $(1-b)\int|\nabla f_N|^2\le\mathcal A_h(f_N)\le\mu+1$ and $\int f_N^2\le1$. By Rellich a subsequence converges in $L^2$ and weakly in $H^1$ to some $u$. By Lemma~\ref{lem:mass}(iii), $\mathcal N_h(f_N)\to0$, so $\int u^2=\lim(1-\frac{h^2}8\int|\nabla f_N|^2-\mathcal N_h(f_N))=1$, and by Lemma~\ref{lem:mass}(ii) and $\sum_vf_N(v)=0$, $\int u=\lim\int f_N=0$.

\emph{Lower bound.} Expanding $0\le\int A_h\nabla(f_N-u)\cdot\nabla(f_N-u)$ and using $A_h\nabla u\to A\nabla u$ in $L^2$ and $\nabla f_N\rightharpoonup\nabla u$, we get $\int A\nabla u\cdot\nabla u\le\liminf\mathcal A_h(f_N)\le\liminf\mu_h$. Since $u$ is admissible, $\mu\le\int A\nabla u\cdot\nabla u\le\liminf\mu_h\le\limsup\mu_h\le\mu$. Thus $\mu_h\to\mu$ along the subsequence, hence along the whole sequence, and $u$ is a minimizer; the Euler--Lagrange equation gives the weak eigenvalue equation for mean-zero tests, and both sides vanish for constants. Finally $\mu>0$ because a mean-zero function with zero energy vanishes.
\end{proof}

\subsection{The theorem}
A sequence of grids with monotone first modes would, by the preceding convergence result, give a continuum mode with a one-signed derivative. The spiral calculation excludes it. This proves failure at fixed contrast and gives a terminating search for a witnessing size.

\begin{theorem}[Spiral failure of monotonicity \tP]\label{thm:spiral}
Let $0<b<\frac12$ and let $w$ be the spiral weights on $K_{N,N}$. There is $N_0=N_0(b,x_0,\chi)$ such that for every $N\ge N_0$ no eigenvector $f$ of $L_w$ for $\lambda_1$ has all its horizontal differences $H_f\ge0$, nor all $\le0$. In particular no Fiedler vector is doubly monotone, for either sign. Consequently, for every $c>1$ there are $N$ and weights in $[1/c,c]^E$ on $K_{N,N}$ for which the conclusion of Theorem~\ref{thm:monotone} fails.
\end{theorem}
\begin{proof}
Suppose that for infinitely many $N$ there is an eigenvector $f_N$ for $\lambda_1(N)$ with $H_{f_N}\ge0$ (replace $f_N$ by $-f_N$ in the other case), normalized as in Proposition~\ref{prop:spiralconv}. Along a subsequence $f_N\to u$ in $L^2(\Omega)$, where $u\not\equiv0$ is an eigenfunction for $\mu>0$ in the sense of Proposition~\ref{prop:spiraleig}. By~\eqref{eq:dbeta}, $\partial_\beta f_N\ge0$ almost everywhere, so for every nonnegative $\psi\in C_c^\infty(\Omega)$, $\int f_N\partial_\beta\psi=-\int(\partial_\beta f_N)\psi\le0$; letting $N\to\infty$, $\int u\,\partial_\beta\psi\le0$. As $u\in H^1(\Omega)$ this means $\partial_\beta u\ge0$ almost everywhere, contradicting Proposition~\ref{prop:spiraleig} with $e=\beta$. For the last assertion, given $c>1$ choose $b\in(0,\frac12)$ with $\sqrt{(1+2b)/(1-2b)}\le c$ and apply Lemma~\ref{lem:spiralweights}(ii).
\end{proof}

\begin{remark}\label{rem:spiral}
(1) The same proof with $e=\alpha$ shows that the vertical differences also take both signs. (2) The proof also permits changing parameters if the sampled fields converge boundedly almost everywhere to a limit with an interior centre and a positive-radius spiral core as in Proposition~\ref{prop:spiraleig}. (3) Unique continuation can be avoided. If all $f_N$ were doubly monotone, the limit $u$ would be nondecreasing for the order $\preceq$ on $\Omega$; if $u$ vanished on a ball $B$, then $u\ge0$ on $U^+=\{x:x\succeq y\text{ for some }y\in B\}$ and $u\le0$ on the analogous set $U^-$, so $\operatorname{div}(A\nabla u)=-\mu u$ has a sign there, Hopf's strong maximum principle gives $u\equiv0$ on $U^+\cup U^-$, and every point of $\Omega$ lies below a point of $U^+$ and above a point of $U^-$. (4) Compactness yields a positive variational separation: minimize the limiting energy over unit, mean-zero functions with $\partial_\beta u\ge0$. The constraint is weakly closed, the minimum is attained by Rellich, and equality to $\mu$ would contradict Proposition~\ref{prop:spiraleig}. This argument alone does not give a numerical value of $N_0$.
\end{remark}

\begin{figure}[tbp]
\centering
\begin{tikzpicture}[font=\small]
  \node[hpheading] at (0,3.45) {(a) Gradient of $\varphi$ near $x_0$, $N=128$, $b=0.3$};
  \begin{scope}
    \clip (0,0) circle (3.05);
\draw[hpblue,line width=0.6pt,-{Stealth[length=1.3mm]}] (-0.581,2.709)--(-0.259,2.868);
\draw[hpblue,line width=0.6pt,-{Stealth[length=1.3mm]}] (-0.164,2.714)--(0.164,2.863);
\draw[hpblue,line width=0.6pt,-{Stealth[length=1.3mm]}] (0.254,2.720)--(0.586,2.857);
\draw[hpblue,line width=0.6pt,-{Stealth[length=1.3mm]}] (-1.210,2.343)--(-0.890,2.507);
\draw[hpblue,line width=0.6pt,-{Stealth[length=1.3mm]}] (-0.793,2.347)--(-0.467,2.502);
\draw[hpblue,line width=0.6pt,-{Stealth[length=1.3mm]}] (-0.375,2.353)--(-0.045,2.497);
\draw[hpblue,line width=0.6pt,-{Stealth[length=1.3mm]}] (0.043,2.359)--(0.377,2.491);
\draw[hpblue,line width=0.6pt,-{Stealth[length=1.3mm]}] (0.460,2.365)--(0.800,2.485);
\draw[hpblue,line width=0.6pt,-{Stealth[length=1.3mm]}] (0.879,2.370)--(1.221,2.480);
\draw[hpblue,line width=0.6pt,-{Stealth[length=1.3mm]}] (-1.841,1.981)--(-1.519,2.141);
\draw[hpblue,line width=0.6pt,-{Stealth[length=1.3mm]}] (-1.423,1.984)--(-1.097,2.138);
\draw[hpblue,line width=0.6pt,-{Stealth[length=1.3mm]}] (-1.004,1.988)--(-0.676,2.134);
\draw[hpblue,line width=0.6pt,-{Stealth[length=1.3mm]}] (-0.586,1.993)--(-0.254,2.130);
\draw[hpblue,line width=0.6pt,-{Stealth[length=1.3mm]}] (-0.169,1.998)--(0.169,2.124);
\draw[hpblue,line width=0.6pt,-{Stealth[length=1.3mm]}] (0.249,2.005)--(0.591,2.117);
\draw[hpblue,line width=0.6pt,-{Stealth[length=1.3mm]}] (0.667,2.011)--(1.013,2.111);
\draw[hpblue,line width=0.6pt,-{Stealth[length=1.3mm]}] (1.086,2.016)--(1.434,2.107);
\draw[hpblue,line width=0.6pt,-{Stealth[length=1.3mm]}] (1.505,2.018)--(1.855,2.104);
\draw[hpblue,line width=0.6pt,-{Stealth[length=1.3mm]}] (-2.055,1.626)--(-1.725,1.769);
\draw[hpblue,line width=0.6pt,-{Stealth[length=1.3mm]}] (-1.637,1.629)--(-1.303,1.766);
\draw[hpblue,line width=0.6pt,-{Stealth[length=1.3mm]}] (-1.218,1.632)--(-0.882,1.763);
\draw[hpblue,line width=0.6pt,-{Stealth[length=1.3mm]}] (-0.799,1.635)--(-0.461,1.760);
\draw[hpblue,line width=0.6pt,-{Stealth[length=1.3mm]}] (-0.381,1.640)--(-0.039,1.755);
\draw[hpblue,line width=0.6pt,-{Stealth[length=1.3mm]}] (0.037,1.646)--(0.383,1.749);
\draw[hpblue,line width=0.6pt,-{Stealth[length=1.3mm]}] (0.456,1.653)--(0.804,1.742);
\draw[hpblue,line width=0.6pt,-{Stealth[length=1.3mm]}] (0.874,1.658)--(1.226,1.736);
\draw[hpblue,line width=0.6pt,-{Stealth[length=1.3mm]}] (1.294,1.662)--(1.646,1.733);
\draw[hpblue,line width=0.6pt,-{Stealth[length=1.3mm]}] (1.713,1.662)--(2.067,1.732);
\draw[hpblue,line width=0.6pt,-{Stealth[length=1.3mm]}] (-2.269,1.273)--(-1.931,1.395);
\draw[hpblue,line width=0.6pt,-{Stealth[length=1.3mm]}] (-1.851,1.278)--(-1.509,1.390);
\draw[hpblue,line width=0.6pt,-{Stealth[length=1.3mm]}] (-1.432,1.281)--(-1.088,1.386);
\draw[hpblue,line width=0.6pt,-{Stealth[length=1.3mm]}] (-1.013,1.283)--(-0.667,1.384);
\draw[hpblue,line width=0.6pt,-{Stealth[length=1.3mm]}] (-0.593,1.285)--(-0.247,1.382);
\draw[hpblue,line width=0.6pt,-{Stealth[length=1.3mm]}] (-0.175,1.290)--(0.175,1.377);
\draw[hpblue,line width=0.6pt,-{Stealth[length=1.3mm]}] (0.244,1.297)--(0.596,1.370);
\draw[hpblue,line width=0.6pt,-{Stealth[length=1.3mm]}] (0.663,1.303)--(1.017,1.364);
\draw[hpblue,line width=0.6pt,-{Stealth[length=1.3mm]}] (1.082,1.307)--(1.438,1.361);
\draw[hpblue,line width=0.6pt,-{Stealth[length=1.3mm]}] (1.502,1.307)--(1.858,1.360);
\draw[hpblue,line width=0.6pt,-{Stealth[length=1.3mm]}] (1.922,1.305)--(2.278,1.363);
\draw[hpblue,line width=0.6pt,-{Stealth[length=1.3mm]}] (-2.483,0.920)--(-2.137,1.020);
\draw[hpblue,line width=0.6pt,-{Stealth[length=1.3mm]}] (-2.065,0.927)--(-1.715,1.013);
\draw[hpblue,line width=0.6pt,-{Stealth[length=1.3mm]}] (-1.646,0.934)--(-1.294,1.005);
\draw[hpblue,line width=0.6pt,-{Stealth[length=1.3mm]}] (-1.227,0.939)--(-0.873,1.000);
\draw[hpblue,line width=0.6pt,-{Stealth[length=1.3mm]}] (-0.808,0.941)--(-0.452,0.999);
\draw[hpblue,line width=0.6pt,-{Stealth[length=1.3mm]}] (-0.388,0.940)--(-0.032,1.000);
\draw[hpblue,line width=0.6pt,-{Stealth[length=1.3mm]}] (0.032,0.945)--(0.388,0.995);
\draw[hpblue,line width=0.6pt,-{Stealth[length=1.3mm]}] (0.451,0.952)--(0.809,0.988);
\draw[hpblue,line width=0.6pt,-{Stealth[length=1.3mm]}] (0.871,0.955)--(1.229,0.985);
\draw[hpblue,line width=0.6pt,-{Stealth[length=1.3mm]}] (1.291,0.954)--(1.649,0.986);
\draw[hpblue,line width=0.6pt,-{Stealth[length=1.3mm]}] (1.711,0.950)--(2.069,0.990);
\draw[hpblue,line width=0.6pt,-{Stealth[length=1.3mm]}] (2.132,0.944)--(2.488,0.996);
\draw[hpblue,line width=0.6pt,-{Stealth[length=1.3mm]}] (-2.695,0.564)--(-2.345,0.648);
\draw[hpblue,line width=0.6pt,-{Stealth[length=1.3mm]}] (-2.277,0.574)--(-1.923,0.638);
\draw[hpblue,line width=0.6pt,-{Stealth[length=1.3mm]}] (-1.859,0.585)--(-1.501,0.627);
\draw[hpblue,line width=0.6pt,-{Stealth[length=1.3mm]}] (-1.440,0.597)--(-1.080,0.616);
\draw[hpblue,line width=0.6pt,-{Stealth[length=1.3mm]}] (-1.020,0.607)--(-0.660,0.606);
\draw[hpblue,line width=0.6pt,-{Stealth[length=1.3mm]}] (-0.600,0.610)--(-0.240,0.602);
\draw[hpblue,line width=0.6pt,-{Stealth[length=1.3mm]}] (-0.180,0.603)--(0.180,0.609);
\draw[hpblue,line width=0.6pt,-{Stealth[length=1.3mm]}] (0.240,0.606)--(0.600,0.606);
\draw[hpblue,line width=0.6pt,-{Stealth[length=1.3mm]}] (0.660,0.608)--(1.020,0.604);
\draw[hpblue,line width=0.6pt,-{Stealth[length=1.3mm]}] (1.080,0.604)--(1.440,0.608);
\draw[hpblue,line width=0.6pt,-{Stealth[length=1.3mm]}] (1.500,0.597)--(1.860,0.616);
\draw[hpblue,line width=0.6pt,-{Stealth[length=1.3mm]}] (1.921,0.588)--(2.279,0.624);
\draw[hpblue,line width=0.6pt,-{Stealth[length=1.3mm]}] (2.342,0.579)--(2.698,0.633);
\draw[hpblue,line width=0.6pt,-{Stealth[length=1.3mm]}] (-2.906,0.205)--(-2.554,0.280);
\draw[hpblue,line width=0.6pt,-{Stealth[length=1.3mm]}] (-2.488,0.216)--(-2.132,0.269);
\draw[hpblue,line width=0.6pt,-{Stealth[length=1.3mm]}] (-2.069,0.228)--(-1.711,0.257);
\draw[hpblue,line width=0.6pt,-{Stealth[length=1.3mm]}] (-1.650,0.242)--(-1.290,0.243);
\draw[hpblue,line width=0.6pt,-{Stealth[length=1.3mm]}] (-1.229,0.260)--(-0.871,0.225);
\draw[hpblue,line width=0.6pt,-{Stealth[length=1.3mm]}] (-0.805,0.283)--(-0.455,0.202);
\draw[hpblue,line width=0.6pt,-{Stealth[length=1.3mm]}] (-0.379,0.305)--(-0.041,0.180);
\draw[hpblue,line width=0.6pt,-{Stealth[length=1.3mm]}] (0.034,0.280)--(0.386,0.205);
\draw[hpblue,line width=0.6pt,-{Stealth[length=1.3mm]}] (0.453,0.272)--(0.807,0.213);
\draw[hpblue,line width=0.6pt,-{Stealth[length=1.3mm]}] (0.871,0.258)--(1.229,0.226);
\draw[hpblue,line width=0.6pt,-{Stealth[length=1.3mm]}] (1.290,0.245)--(1.650,0.240);
\draw[hpblue,line width=0.6pt,-{Stealth[length=1.3mm]}] (1.710,0.232)--(2.070,0.253);
\draw[hpblue,line width=0.6pt,-{Stealth[length=1.3mm]}] (2.131,0.221)--(2.489,0.264);
\draw[hpblue,line width=0.6pt,-{Stealth[length=1.3mm]}] (2.553,0.210)--(2.907,0.275);
\draw[hpblue,line width=0.6pt,-{Stealth[length=1.3mm]}] (-2.698,-0.148)--(-2.342,-0.095);
\draw[hpblue,line width=0.6pt,-{Stealth[length=1.3mm]}] (-2.279,-0.136)--(-1.921,-0.106);
\draw[hpblue,line width=0.6pt,-{Stealth[length=1.3mm]}] (-1.860,-0.123)--(-1.500,-0.119);
\draw[hpblue,line width=0.6pt,-{Stealth[length=1.3mm]}] (-1.440,-0.108)--(-1.080,-0.134);
\draw[hpblue,line width=0.6pt,-{Stealth[length=1.3mm]}] (-1.017,-0.090)--(-0.663,-0.153);
\draw[hpblue,line width=0.6pt,-{Stealth[length=1.3mm]}] (-0.592,-0.067)--(-0.248,-0.176);
\draw[hpblue,line width=0.6pt,-{Stealth[length=1.3mm]}] (-0.147,-0.017)--(0.147,-0.226);
\draw[hpblue,line width=0.6pt,-{Stealth[length=1.3mm]}] (0.256,-0.048)--(0.584,-0.195);
\draw[hpblue,line width=0.6pt,-{Stealth[length=1.3mm]}] (0.663,-0.086)--(1.017,-0.156);
\draw[hpblue,line width=0.6pt,-{Stealth[length=1.3mm]}] (1.080,-0.109)--(1.440,-0.133);
\draw[hpblue,line width=0.6pt,-{Stealth[length=1.3mm]}] (1.500,-0.127)--(1.860,-0.116);
\draw[hpblue,line width=0.6pt,-{Stealth[length=1.3mm]}] (1.921,-0.141)--(2.279,-0.102);
\draw[hpblue,line width=0.6pt,-{Stealth[length=1.3mm]}] (2.343,-0.153)--(2.697,-0.090);
\draw[hpblue,line width=0.6pt,-{Stealth[length=1.3mm]}] (-2.908,-0.514)--(-2.552,-0.456);
\draw[hpblue,line width=0.6pt,-{Stealth[length=1.3mm]}] (-2.489,-0.505)--(-2.131,-0.465);
\draw[hpblue,line width=0.6pt,-{Stealth[length=1.3mm]}] (-2.070,-0.495)--(-1.710,-0.475);
\draw[hpblue,line width=0.6pt,-{Stealth[length=1.3mm]}] (-1.650,-0.484)--(-1.290,-0.486);
\draw[hpblue,line width=0.6pt,-{Stealth[length=1.3mm]}] (-1.230,-0.475)--(-0.870,-0.495);
\draw[hpblue,line width=0.6pt,-{Stealth[length=1.3mm]}] (-0.809,-0.469)--(-0.451,-0.501);
\draw[hpblue,line width=0.6pt,-{Stealth[length=1.3mm]}] (-0.390,-0.475)--(-0.030,-0.495);
\draw[hpblue,line width=0.6pt,-{Stealth[length=1.3mm]}] (0.032,-0.461)--(0.388,-0.509);
\draw[hpblue,line width=0.6pt,-{Stealth[length=1.3mm]}] (0.452,-0.461)--(0.808,-0.509);
\draw[hpblue,line width=0.6pt,-{Stealth[length=1.3mm]}] (0.870,-0.477)--(1.230,-0.493);
\draw[hpblue,line width=0.6pt,-{Stealth[length=1.3mm]}] (1.290,-0.493)--(1.650,-0.477);
\draw[hpblue,line width=0.6pt,-{Stealth[length=1.3mm]}] (1.711,-0.507)--(2.069,-0.463);
\draw[hpblue,line width=0.6pt,-{Stealth[length=1.3mm]}] (2.133,-0.519)--(2.487,-0.451);
\draw[hpblue,line width=0.6pt,-{Stealth[length=1.3mm]}] (2.556,-0.530)--(2.904,-0.440);
\draw[hpblue,line width=0.6pt,-{Stealth[length=1.3mm]}] (-2.698,-0.874)--(-2.342,-0.823);
\draw[hpblue,line width=0.6pt,-{Stealth[length=1.3mm]}] (-2.279,-0.867)--(-1.921,-0.830);
\draw[hpblue,line width=0.6pt,-{Stealth[length=1.3mm]}] (-1.860,-0.860)--(-1.500,-0.837);
\draw[hpblue,line width=0.6pt,-{Stealth[length=1.3mm]}] (-1.440,-0.856)--(-1.080,-0.842);
\draw[hpblue,line width=0.6pt,-{Stealth[length=1.3mm]}] (-1.020,-0.855)--(-0.660,-0.842);
\draw[hpblue,line width=0.6pt,-{Stealth[length=1.3mm]}] (-0.599,-0.862)--(-0.241,-0.835);
\draw[hpblue,line width=0.6pt,-{Stealth[length=1.3mm]}] (-0.179,-0.870)--(0.179,-0.827);
\draw[hpblue,line width=0.6pt,-{Stealth[length=1.3mm]}] (0.241,-0.866)--(0.599,-0.831);
\draw[hpblue,line width=0.6pt,-{Stealth[length=1.3mm]}] (0.661,-0.865)--(1.019,-0.832);
\draw[hpblue,line width=0.6pt,-{Stealth[length=1.3mm]}] (1.081,-0.871)--(1.439,-0.826);
\draw[hpblue,line width=0.6pt,-{Stealth[length=1.3mm]}] (1.503,-0.880)--(1.857,-0.817);
\draw[hpblue,line width=0.6pt,-{Stealth[length=1.3mm]}] (1.925,-0.890)--(2.275,-0.808);
\draw[hpblue,line width=0.6pt,-{Stealth[length=1.3mm]}] (2.347,-0.899)--(2.693,-0.798);
\draw[hpblue,line width=0.6pt,-{Stealth[length=1.3mm]}] (-2.488,-1.239)--(-2.132,-1.186);
\draw[hpblue,line width=0.6pt,-{Stealth[length=1.3mm]}] (-2.069,-1.235)--(-1.711,-1.190);
\draw[hpblue,line width=0.6pt,-{Stealth[length=1.3mm]}] (-1.649,-1.233)--(-1.291,-1.192);
\draw[hpblue,line width=0.6pt,-{Stealth[length=1.3mm]}] (-1.229,-1.234)--(-0.871,-1.191);
\draw[hpblue,line width=0.6pt,-{Stealth[length=1.3mm]}] (-0.808,-1.240)--(-0.452,-1.185);
\draw[hpblue,line width=0.6pt,-{Stealth[length=1.3mm]}] (-0.386,-1.248)--(-0.034,-1.176);
\draw[hpblue,line width=0.6pt,-{Stealth[length=1.3mm]}] (0.035,-1.254)--(0.385,-1.171);
\draw[hpblue,line width=0.6pt,-{Stealth[length=1.3mm]}] (0.455,-1.255)--(0.805,-1.170);
\draw[hpblue,line width=0.6pt,-{Stealth[length=1.3mm]}] (0.875,-1.255)--(1.225,-1.169);
\draw[hpblue,line width=0.6pt,-{Stealth[length=1.3mm]}] (1.296,-1.259)--(1.644,-1.166);
\draw[hpblue,line width=0.6pt,-{Stealth[length=1.3mm]}] (1.718,-1.265)--(2.062,-1.160);
\draw[hpblue,line width=0.6pt,-{Stealth[length=1.3mm]}] (2.140,-1.272)--(2.480,-1.153);
\draw[hpblue,line width=0.6pt,-{Stealth[length=1.3mm]}] (-2.277,-1.607)--(-1.923,-1.545);
\draw[hpblue,line width=0.6pt,-{Stealth[length=1.3mm]}] (-1.857,-1.606)--(-1.503,-1.546);
\draw[hpblue,line width=0.6pt,-{Stealth[length=1.3mm]}] (-1.437,-1.608)--(-1.083,-1.544);
\draw[hpblue,line width=0.6pt,-{Stealth[length=1.3mm]}] (-1.016,-1.613)--(-0.664,-1.539);
\draw[hpblue,line width=0.6pt,-{Stealth[length=1.3mm]}] (-0.594,-1.620)--(-0.246,-1.532);
\draw[hpblue,line width=0.6pt,-{Stealth[length=1.3mm]}] (-0.172,-1.628)--(0.172,-1.524);
\draw[hpblue,line width=0.6pt,-{Stealth[length=1.3mm]}] (0.249,-1.633)--(0.591,-1.519);
\draw[hpblue,line width=0.6pt,-{Stealth[length=1.3mm]}] (0.670,-1.635)--(1.010,-1.517);
\draw[hpblue,line width=0.6pt,-{Stealth[length=1.3mm]}] (1.091,-1.638)--(1.429,-1.515);
\draw[hpblue,line width=0.6pt,-{Stealth[length=1.3mm]}] (1.512,-1.641)--(1.848,-1.511);
\draw[hpblue,line width=0.6pt,-{Stealth[length=1.3mm]}] (1.934,-1.646)--(2.266,-1.507);
\draw[hpblue,line width=0.6pt,-{Stealth[length=1.3mm]}] (-2.066,-1.978)--(-1.714,-1.902);
\draw[hpblue,line width=0.6pt,-{Stealth[length=1.3mm]}] (-1.646,-1.980)--(-1.294,-1.900);
\draw[hpblue,line width=0.6pt,-{Stealth[length=1.3mm]}] (-1.225,-1.984)--(-0.875,-1.896);
\draw[hpblue,line width=0.6pt,-{Stealth[length=1.3mm]}] (-0.803,-1.990)--(-0.457,-1.890);
\draw[hpblue,line width=0.6pt,-{Stealth[length=1.3mm]}] (-0.381,-1.997)--(-0.039,-1.883);
\draw[hpblue,line width=0.6pt,-{Stealth[length=1.3mm]}] (0.042,-2.004)--(0.378,-1.876);
\draw[hpblue,line width=0.6pt,-{Stealth[length=1.3mm]}] (0.464,-2.008)--(0.796,-1.871);
\draw[hpblue,line width=0.6pt,-{Stealth[length=1.3mm]}] (0.885,-2.012)--(1.215,-1.868);
\draw[hpblue,line width=0.6pt,-{Stealth[length=1.3mm]}] (1.306,-2.015)--(1.634,-1.865);
\draw[hpblue,line width=0.6pt,-{Stealth[length=1.3mm]}] (1.728,-2.018)--(2.052,-1.861);
\draw[hpblue,line width=0.6pt,-{Stealth[length=1.3mm]}] (-1.433,-2.353)--(-1.087,-2.254);
\draw[hpblue,line width=0.6pt,-{Stealth[length=1.3mm]}] (-1.011,-2.358)--(-0.669,-2.249);
\draw[hpblue,line width=0.6pt,-{Stealth[length=1.3mm]}] (-0.589,-2.365)--(-0.251,-2.242);
\draw[hpblue,line width=0.6pt,-{Stealth[length=1.3mm]}] (-0.167,-2.371)--(0.167,-2.236);
\draw[hpblue,line width=0.6pt,-{Stealth[length=1.3mm]}] (0.256,-2.377)--(0.584,-2.230);
\draw[hpblue,line width=0.6pt,-{Stealth[length=1.3mm]}] (0.678,-2.382)--(1.002,-2.226);
\draw[hpblue,line width=0.6pt,-{Stealth[length=1.3mm]}] (1.100,-2.386)--(1.420,-2.222);
\draw[hpblue,line width=0.6pt,-{Stealth[length=1.3mm]}] (-0.798,-2.731)--(-0.462,-2.603);
\draw[hpblue,line width=0.6pt,-{Stealth[length=1.3mm]}] (-0.376,-2.738)--(-0.044,-2.597);
\draw[hpblue,line width=0.6pt,-{Stealth[length=1.3mm]}] (0.047,-2.743)--(0.373,-2.591);
\draw[hpblue,line width=0.6pt,-{Stealth[length=1.3mm]}] (0.469,-2.749)--(0.791,-2.586);
\draw[hporange,line width=2.2pt,line cap=round] (-0.105,0.182)--(-0.210,0.000);
\draw[hporange,line width=2.2pt,line cap=round] (0.105,0.182)--(0.000,0.000);
\draw[hporange,line width=2.2pt,line cap=round] (0.000,0.000)--(-0.105,-0.182);
\draw[hporange,line width=2.2pt,line cap=round] (0.210,0.000)--(0.105,-0.182);

  \end{scope}
  \draw[hpgray!50,line width=0.4pt] (0,0) circle (3.05);
  \fill[hpink] (0,0) circle (0.06);
  \node[hpnotestyle] at (0,-3.35) {radius $13$ lattice units; reversed axis differences in orange};
\end{tikzpicture}\hspace{0.6cm}%
\begin{tikzpicture}[font=\small]
\begin{axis}[width=7.0cm,height=6.2cm,
  title={(b) Direction of the averaged gradient},
  title style={font=\small},
  axis line style={hpgray,line width=0.48pt}, tick style={hpgray},
  tick label style={font=\scriptsize}, label style={font=\scriptsize},
  grid=major, grid style={hpgray!20,line width=0.38pt},
  xmode=log, log basis x=2, xmin=1.4, xmax=42,
  xtick={2,4,8,16,32}, xticklabels={2,4,8,16,32},
  ymin=-25, ymax=45, ytick={-20,0,20,40},
  xlabel={radius $r$ about $x_0$ (lattice units)},
  ylabel={direction of the mean gradient (degrees)},
  legend style={font=\scriptsize,draw=none,at={(0.5,-0.24)},anchor=north,row sep=-1pt},
  legend cell align=left]
\addplot[hpgray,line width=1.0pt,mark=*,mark size=1.4pt] coordinates {(1.699,30.00) (2.181,30.00) (2.798,30.00) (3.591,30.00) (4.608,30.00) (5.914,30.00) (7.589,30.00) (9.740,30.00) (12.499,30.00) (16.039,30.00) (20.583,30.00) (26.414,30.00) (33.898,30.00)};
\addlegendentry{uniform weights}
\addplot[hpblue,line width=1.05pt,mark=*,mark size=1.4pt] coordinates {(1.699,-17.92) (2.181,-13.04) (2.798,-8.56) (3.591,-3.57) (4.608,0.81) (5.914,5.03) (7.589,9.23) (9.740,13.46) (12.499,17.73) (16.039,22.05) (20.583,26.43) (26.414,30.83) (33.898,35.34)};
\addlegendentry{spiral weights, $b=0.3$}
\addplot[hporange,dashed,line width=0.9pt] coordinates {(1.500,-18.55) (40.000,37.89)};
\addlegendentry{continuum slope $b$ (radians per $\ln r$)}
\end{axis}
\end{tikzpicture}
\caption{\tN\ Fiedler mode on $K_{128,128}$ for a spiral of strength $b=0.3$ centred at $x_0$ (contrast bound $2$). (a) Arrows give normalized gradient directions on sampled triangles within 13 lattice units of the centre. Orange segments mark the four reversed axis increments. (b) Points give the direction of the averaged gradient at the indicated radii. The reference line has slope $b$ radians per unit of $\ln r$, or $180b/\pi$ degrees, as predicted for the leading angular mode in Proposition~\ref{prop:spiraleig}.}
\label{fig:spiral}
\end{figure}
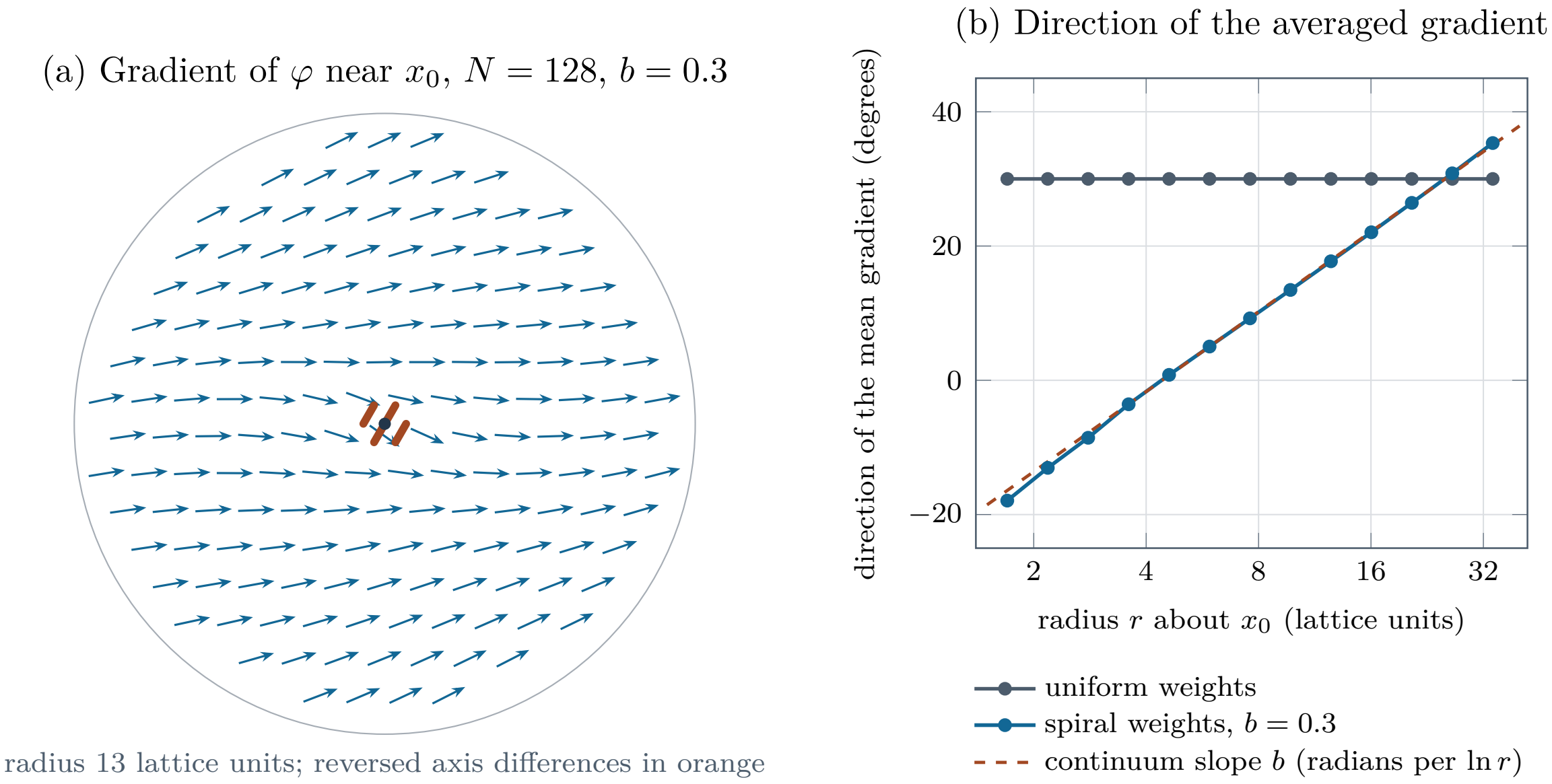

Figure~\ref{fig:spiral} shows the rotation of the mean gradient on a finite grid, with the slope predicted by Step~4 of the proof of Proposition~\ref{prop:spiraleig}.

\begin{remark}[Effective search for a spiral threshold]
For computable $b,x_0,\chi$ with a given Lipschitz bound for $\chi$, one can in fact compute an admissible $N_0$. We give the termination argument because an upper estimate for the unconstrained eigenvalue alone cannot certify the separation. Write $P_j$ for cell averaging on the dyadic partition of the parameter square into $4^j$ cells, transported to $\Omega$. A fixed affine trial function and ellipticity give a computable $H^1$ bound for every unit-graph-mass Fiedler vector $f$. Cellwise Poincar\'e and Lemma~\ref{lem:mass} give a computable $C$ with
\[
 \|f-P_j f\|_2\le C2^{-j},\quad
 |\|f\|_2-1|+\bigl|\textstyle\int f\bigr|\le Ch
 \qquad(N\ge16).
\]
At stage $j$ put $\delta=2^{-j}$. Enumerate rational polynomial trials of zero mean, and let $Q_j$ be the least of the Rayleigh quotients of the first $j$ trials, rounded upwards within $\delta$. Then $Q_j\to\mu$ by density. For these finitely many trials one can choose a computable $h_j\le1/15$ such that $h\le h_j$ implies $\mu_h\le Q_j+\delta$ and $Ch\le\delta$. Indeed interpolation and boundary sums for each polynomial have computable $O(h)$ errors; to integrate the coefficient error, bound the area of $B(x_0,2\sqrt h)$ by $4\pi h$ and use the Lipschitz bound $O(1/\sqrt h)$ for $A$ outside $B(x_0,\sqrt h)$. The same bound gives an effective modulus for $\|A_h^{-1}-A^{-1}\|_{L^1}\to0$.

Enumerate nonnegative smooth compactly supported translated and scaled approximate-identity bumps $p_i$ with rational parameters and smooth compactly supported vector fields $F_i$ from their rational span, dense in the compactly supported $H^1$ tests. Round each level-$j$ cell mean of $f$ to a multiple of $\delta$, obtaining $g$. There are finitely many possibilities since every such mean is bounded by $2|\Omega|^{-1/2}2^j$, and $\|f-g\|_2\le C'\delta$ with computable $C'$. Enumerate all these finite-valued arrays. Retain only arrays satisfying, with tolerance for rounding and quadrature,
\[
\begin{gathered}
 \|g\|_2=1,\quad \int g=0,\quad
 \|g-P_k g\|_2\le C2^{-k}\quad (k<j),\\
 \int g\,\partial_\beta p_i\le0,\qquad
 -2\int g\,\operatorname{div}F_i-\int F_i^\top A^{-1}F_i\le Q_j
 \quad (i\le j).
\end{gathered}
\]
Explicitly, relax each test with $L^2$ Lipschitz constant $L$ by $(3+C'L)\delta$ and use rational approximations with error at most $\delta$. Take $h_j$ small enough that $\|A_h^{-1}-A^{-1}\|_{L^1}\max_{i\le j}\|F_i\|_\infty^2\le\delta$. If $h\le h_j$ and $f$ has nonnegative horizontal differences, its rounded array passes every test. The last test follows by completing the square with $A_h$ and using the nonnegative boundary energy.

If arrays pass at arbitrarily large stages, the bounds for $g-P_k g$ give a strongly $L^2$ convergent subsequence (each $P_k$ has finite rank). Its limit $u$ has unit norm, zero mean, $\partial_\beta u\ge0$ distributionally and all the limiting dual energy inequalities with right side $\mu$. Density and optimization over multiples of $F$ first yield $|\int u\,\operatorname{div}F|\le C\|F\|_2$, hence $u\in H^1$, then $\int A\nabla u\cdot\nabla u\le\mu$ by taking the supremum over $F$. This contradicts the separation in Remark~\ref{rem:spiral}. The first empty stage returns $1+\lceil1/h_j\rceil$ as a valid $N_0$. This finite search gives no numerical estimate here.
\end{remark}

\section{A twisted conductivity: the logarithmic upper bound}\label{sec:twist}
The spiral shows that some sufficiently large grid loses monotonicity at any fixed contrast. To bound the contrast at a given size, we now rotate a known Neumann mode inside a disk. Spreading the rotation across logarithmically many scales controls the conductance cost.

\begin{theorem}[Upper bound \tP]\label{thm:logupper}
There are $C<\infty$ and $N_0$ such that for every $N\ge N_0$ there are weights on $K_{N,N}$ of contrast at most $1+C/\log N$ for which $\lambda_1$ is simple and the horizontal differences of the Fiedler vector take both signs. In particular $\cmon(N,N)-1\le C/\log N$.
\end{theorem}

\begin{lemma}[Continuous monotonicity \tP]\label{lem:contmono}
Let $\Omega_\ell$ be a $60^\circ/120^\circ$ parallelogram with sides parallel to $\alpha,\beta$, and let $U$ be its first nonconstant Neumann eigenfunction, which is simple, oriented to be negative at the acute corner corresponding to $a$. Then $\partial_\beta U>0$ and $\partial_{-\alpha}U>0$ in $\Omega_\ell$, and the tangential derivative of $U$ is strictly signed on each open side.
\end{lemma}
\begin{proof}
Write $\mu$ for the eigenvalue of $U$. The parallelogram $\Omega_\ell$ is a lip domain distinct from a square, so $\mu$ is simple~\cite{AtarBurdzy}. By Proposition~\ref{prop:spiralconv} with $b=0$ (and its obvious extension to rectangles $m\ne k$ of fixed aspect ratio) and Theorem~\ref{thm:monotone}, $U$ is an $L^2$ limit of interpolated uniform Fiedler vectors with $\partial_\beta\ge0$ and $\partial_{-\alpha}\ge0$, so these weak inequalities hold for $U$. Each derivative $V$ is a nonnegative solution of $-\Delta V=\mu V$, hence superharmonic, and the strong minimum principle gives $V>0$ unless $V\equiv0$. If $\partial_\beta U\equiv0$, then $U$ depends only on the coordinate perpendicular to $\beta$, and the Neumann condition on a side parallel to $\alpha$, which is oblique to $\beta$, forces that one-variable eigenfunction to have vanishing derivative, so $U$ is constant; similarly for $-\alpha$. At open sides the tangential derivative is strictly signed by even reflection and the same principle. Alternatively, strict monotonicity along a cone of directions containing $\beta$ and $-\alpha$ is part of~\cite{AtarBurdzy,Rohleder}.
\end{proof}

\begin{proof}[Proof of Theorem~\ref{thm:logupper}]
\emph{The continuum twist.} Logarithmic rotations with small distortion are classical in planar quasiconformal theory~\cite{AstalaTwist}. We use one to prescribe a continuum Neumann eigenfunction and estimate the cost of reversing a lattice difference. Embed the uniform grid in the rhombus $\Omega$ with mesh $h=(N-1)^{-1}$ and let $U$ be the $L^2$-unit mean-zero first Neumann eigenfunction of the Euclidean Laplacian, with eigenvalue $\mu$ and positive gap $g_0$ to the next eigenvalue. $U\in H^2(\Omega)$ since $\Omega$ is a convex polygon~\cite{Grisvard}. By Lemma~\ref{lem:contmono}, $\partial_\beta U>0$ at an interior point $x_0$. Fix $r_0>0$ with $B(x_0,2r_0)\subset\Omega$, let $r_h=h^{a}$ with $0<a<1/5$, and choose a smooth angle function $\omega_h(\log r)$ equal to $\pi$ for $r\le r_h$ and to $0$ for $r\ge r_0$, with its first two derivatives in $\log r$ bounded by $C/\log(1/h)$. In polar coordinates about $x_0$ put $\Phi_h(r,\theta)=(r,\theta+\omega_h(\log r))$. This is an area-preserving diffeomorphism of $\Omega$, a half-turn on $B(x_0,r_h)$ and the identity off $B(x_0,r_0)$. In a polar frame its differential is a rotation times $I+s\,e_\theta\otimes e_r$ with $s=\omega_h'(\log r)$, so
\[
A=(D\Phi_h)^{-1}(D\Phi_h)^{-\top},\qquad\|A-I\|_\infty\le\frac C{\log(1/h)},\qquad\|\nabla A\|_\infty\le\frac C{r_h}.
\]
Changing variables in the Neumann form ($\det D\Phi_h=1$), $u_h=U\circ\Phi_h$ is the normalized first nonconstant eigenfunction of $-\operatorname{div}(A\nabla\cdot)$, with the same spectrum and gap as the Euclidean Laplacian, and $\|u_h\|_{H^2}\le C/r_h$. On $B(x_0,r_h)$, $u_h(x)=U(2x_0-x)$, so $\partial_\beta u_h\le-b_0<0$ on $B(x_0,r_h/2)$ for small $h$; and $\partial_\beta u_h=\partial_\beta U>0$ on a fixed ball outside $B(x_0,r_0)$.

\emph{The graph weights.} Let $d_1,d_2,d_3$ be the unit edge directions. Since $\frac23\sum_\ell d_\ell d_\ell^\top=I$ and the $d_\ell d_\ell^\top$ are linearly independent, every symmetric matrix can be written $A=\frac23\sum_\ell a_\ell(A)d_\ell d_\ell^\top$ with linear forms $a_\ell$, $a_\ell(I)=1$. Give the edge $e$ in direction $d_\ell$ the weight $w_e=a_\ell(A(x_e))$, $x_e$ its midpoint; then $\max_e|w_e-1|\le C/\log(1/h)$, so the contrast is $1+O(1/\log N)$. On each triangle define the constant field $A_h=\frac23\sum_\ell w_{e_\ell}d_\ell d_\ell^\top$ from its three edges; then $\|A_h-A\|_\infty\le Ch/r_h$. For $q\in V_h$ and $T$ a triangle, $\int_TA_h\nabla q\cdot\nabla q=\frac{\sqrt3}6\sum_{e\subset T}w_e(q_u-q_v)^2$, because $h\,d_\ell\cdot\nabla q$ is the increment along the edge in direction $d_\ell$. Summing over triangles, the normalized graph energy is
\[
\frac1{\sqrt3}\sum_ew_e(q_u-q_v)^2=\int_\Omega A_h\nabla q\cdot\nabla q+\frac{\sqrt3}6\sum_{e\subset\partial\Omega}w_e(q_u-q_v)^2,
\]
and the normalized mass is $m_0\sum_vq_v^2=\mathcal M_h(q)+\mathcal N_h(q)$ as in Lemma~\ref{lem:mass}. The scaled first eigenvalue $\mu_h$ is the minimum of their ratio over vertex-mean-zero $q$.

\emph{Spectral approximation.} Test $\mu_h$ with $I_hu_h$ minus its vertex mean. Interpolation gives $\|I_hu_h-u_h\|_{H^1}\le Ch/r_h$, the subtracted mean is $O(h/r_h)$ by Lemma~\ref{lem:mass}(ii) and $\int u_h=0$, and the boundary term is $O(h)$: on each boundary edge $e$, $|U(v)-U(w)|^2\le h\int_e|\partial_\tau U|^2$, and the trace of $\nabla U$ belongs to $L^2(\partial\Omega)$ since $U\in H^2(\Omega)$. Here $u_h=U$ near $\partial\Omega$. So $\mu_h\le\mu+Ch/r_h$. Let $q_h$ be a first graph eigenvector with unit graph mass and vertex mean zero. Then $q_h$ is bounded in $H^1$, and positivity of the boundary term with the coefficient approximation gives $\int_\Omega A\nabla q_h\cdot\nabla q_h\le\mu+Ch/r_h$, $\|q_h\|_2^2=1+O(h)$ and $\int q_h=O(h)$. Expanding $q_h$ minus its mean in the eigenbasis of the form $\int A\nabla\cdot\nabla$, whose gap $g_0$ does not depend on $h$, the squared mass orthogonal to $u_h$ is $O(h/r_h)$. Orienting the sign,
\[
\|q_h-u_h\|_{L^2(\Omega)}\le C(h/r_h)^{1/2}.
\]
The same estimate shows that a multiple Fiedler eigenspace would contain a unit vector almost orthogonal to $u_h$, which is impossible; so $\lambda_1$ is simple for large $N$. (Simplicity also follows from Proposition~\ref{prop:gap}, since the contrast tends to one.)

\emph{Reversal.} If all horizontal differences of $q_h$ are nonnegative, then $\partial_\beta q_h\ge0$ on every triangle by~\eqref{eq:dbeta}. Let $\zeta_h(x)=\zeta(|x-x_0|/r_h)$ for a fixed nonnegative bump $\zeta$ supported in $[0,\frac12]$. Then
\[
\Bigl|\int_\Omega(q_h-u_h)\partial_\beta\zeta_h\Bigr|=\int_\Omega(\partial_\beta q_h-\partial_\beta u_h)\zeta_h\ge c\,r_h^2,
\]
while $\|\partial_\beta\zeta_h\|_2$ is bounded independently of $h$ in dimension two. Hence $\|q_h-u_h\|_2\ge c'r_h^2$, contradicting the approximation estimate because $h/r_h^5=h^{1-5a}\to0$. If all horizontal differences are nonpositive, a fixed bump outside $B(x_0,r_0)$, where $\partial_\beta u_h>0$, gives a lower bound independent of $h$, again impossible. Thus both signs occur.

For the finitely many smaller sizes, isolate an obtuse corner by giving all its incident edges weight $\varepsilon$ and all other edges weight one. At $\varepsilon=0$ the complementary graph is connected, so the kernel on $\one^\perp$ is a line, spanned by a vector constant on each of the two components. For small positive $\varepsilon$ the Fiedler eigenvalue is simple and its unit vector converges, up to orientation, to that two-level vector. The obtuse corner is therefore a strict global extremum, which precludes both monotone orientations. Rescaling the positive weights into a symmetric contrast box shows that $\cmon(N,N)<\infty$ at each remaining size, so the constant in the upper bound can be enlarged to include them.
\end{proof}

\begin{remark}
For the fixed spiral field, experiments give a contrast $c-1\approx1.8/\log(0.15N)$ (Table~\ref{tab:spiral}), about twice the contrast of numerically optimized weights.
\end{remark}

\begin{corollary}[An explicit asymptotic cost \tP]\label{cor:twistconstant}
With the symmetric contrast convention of this paper and the natural logarithm,
\[
 \limsup_{N\to\infty}(\cmon(N,N)-1)\log N\le\frac{2\pi}{3}.
\]
\end{corollary}
\begin{proof}
Choose the open side parallel to $-\alpha$, which makes angle $\pi/3$ with $\beta$. By Lemma~\ref{lem:contmono} and the Neumann condition, the gradient at its midpoint is a positive multiple of $-\alpha$. Smooth reflection across the side gives interior points $x_0$ at which its direction is arbitrarily close to angle $\pi/3$. Fix any angle $\theta$ slightly larger than $\pi/6$, then fix such an $x_0$ so that rotation of the gradient by $+\theta$ makes its $\beta$-component strictly negative. All comparison constants below may depend on these fixed choices. Take a fixed ball around $x_0$ compactly contained in $\Omega$.

Use the preceding twist with core angle $-\theta$, core radius $r_h=h^a$, $0<a<1/2$, and fixed outer radius $r_0$. For every fixed $\eta>0$ a smooth cutoff in the affine rescaling of $\log r$ can be chosen with
\[
 S_h:=\|\omega_h'\|_\infty\le (1+\eta)\theta/\log(r_0/r_h),
 \qquad \|\omega_h''\|_\infty=O(\log^{-2}(1/h)).
\]
Indeed the derivative of the rescaled cutoff can be a smooth probability density on $(0,1)$ of supremum at most $1+\eta$. In the core the gradient of $u_h=U\circ\Phi_h$ is the $+\theta$ rotation of $\nabla U(\Phi_h(x))$. Its $\beta$-component is at most a fixed negative number throughout $B(x_0,r_h)$ for small $h$.

We give the error estimate needed at these smaller radii. On the twisting annulus, direct differentiation of the rotation gives
\[
 |D^2\Phi_h|+|\nabla A|\le C/(r\log(1/h)).
\]
Consequently $\|D^2\Phi_h\|_{L^2}$ is bounded (its square is $O(1/\log(1/h))$), and $\|u_h\|_{H^2}\le C$ by the chain rule, since $U$ is smooth on the fixed twist ball and belongs to $H^2$ elsewhere. Write $J_h=A_h-A$ for the midpoint approximation above. We have $\|J_h\|_\infty=o(1)$ because both fields approach $I$ uniformly, and $\|J_h\|_{L^1}\le Ch$. Indeed $h=o(r_h)$, so at a point of a triangle within distance $h$ of the annulus the coefficient oscillation is at most $Ch/(r\log(1/h))$; its integral in polar coordinates is $O(h)$. Outside these triangles the error is zero. In particular $\int |J_h|\,|\nabla u_h|^2\le Ch$, as the gradient is uniformly bounded on their fixed interior neighbourhood. Interpolation now costs $O(h)$ in $H^1$. Testing with the centered interpolant, using the preceding trace bound and the mass identity, yields $\mu_h\le\mu+Ch$.

Let $q_h$ be a unit-graph-mass Fiedler vector. Its continuum squared norm is $1+O(h)$ and its mean is $O(h)$ by Lemma~\ref{lem:mass}. Write $q_h=\overline q_h+s u_h+v$, where $v\perp\{1,u_h\}$ in $L^2$, and orient so that $s\ge0$. Put $E(z)=\int A\nabla z\cdot\nabla z$. The fixed continuum gap yields
\[
 E(q_h)-\mu\|q_h-\overline q_h\|_2^2
 = E(v)-\mu\|v\|_2^2\ge\frac{g_0}{\mu+g_0}E(v).
\]
By positivity of the graph boundary energy,
$E(q_h)\le\mu_h+2s^2\int|J_h|\,|\nabla u_h|^2+
2\|J_h\|_\infty\|\nabla v\|_2^2$.
Uniform ellipticity absorbs the last term into the gap estimate for small $h$. Thus $E(v)=O(h)$, $s=1+O(h)$ and $\|q_h-u_h\|_{H^1}=O(\sqrt h)$. Nonnegative horizontal differences would give an $H^1$ error at least $c r_h$ on the core disk. This is impossible since $a<1/2$. Nonpositive horizontal differences are excluded on a fixed positive-derivative ball outside the twist as before. Simplicity follows from Proposition~\ref{prop:gap}.

For the three equilateral directions the coefficient form is explicitly $a_\ell(A)=2d_\ell^\top A d_\ell-\tfrac12\operatorname{tr}A$, as is checked on the basis $d_jd_j^\top$. In the radial frame $A=I-s'(e_\theta\otimes e_r+e_r\otimes e_\theta)+(s')^2e_\theta\otimes e_\theta$, where $s'=\omega_h'(\log r)$. Hence $|a_\ell(A)-1|\le2S_h+\tfrac32 S_h^2$. The contrast needed for the weights is at most $1+2S_h+O(S_h^2)$. Multiplying by $\log N$ after subtracting one gives a limsup bound $2(1+\eta)\theta/a$. Let $a\uparrow1/2$, $\theta\downarrow\pi/6$ and $\eta\downarrow0$.
\end{proof}
\section{Local analysis on the triangular lattice}\label{sec:local}

The preceding examples rotate an interior gradient enough to reverse an edge. To prove that the two extrema can nevertheless remain fixed, we need estimates that distinguish an interior vertex, a side and each type of corner. We develop those estimates on nested patches for Theorems~\ref{thm:B} and~\ref{thm:D}.

\subsection{Ambient graphs, patches and norms}
The four possible local geometries are the plane, a half-plane and the two corner sectors. A single normalization of the quadratic mean allows us to compare errors at different radii and then iterate the estimates on each geometry.

Let $\Lambda$ be the triangular lattice: vertices $(i,j)\in\Z^2$, each joined to the six neighbours $N_1,\dots,N_6$ of Section~\ref{sec:setting}, embedded with equilateral triangles of side one. We use four \emph{ambient graphs} with their induced triangulations and natural (Neumann) Laplacians: the plane $\Lambda$; a half-lattice $\{i\ge0\}$ or one of its images under the symmetries of $K_{m,k}$; the acute wedge $\Wedge=\{p,q\ge0\}$ in the coordinates $p=m-1-i$, $q=j$, whose apex $o$ corresponds to $a$; and the obtuse wedge $\{i,j\ge0\}$ with apex $(0,0)$. In $\Wedge$ the neighbours of $(p,q)$ are $(p,q\pm1)$, $(p\pm1,q)$, $(p+1,q-1)$ and $(p-1,q+1)$, when present. Every vertex of $K_{m,k}$ at lattice distance $r$ from the nearest of the other three corners and from the far sides sees, within distance $r$, one of these four graphs.

A \emph{patch} $V_R$ of radius $R$ is: the vertices of $\Lambda$ within Euclidean distance $R$ of a centre (plane); the vertices of a half-lattice within distance $R$ of a vertex on its boundary line (half-plane); $\{p+q\le R\}$ in $\Wedge$ (acute); the vertices of the obtuse wedge within distance $R$ of its apex (obtuse). We write
\[
\|f\|_R=\Bigl(|V_R|^{-1}\sum_{v\in V_R}f(v)^2\Bigr)^{1/2},\qquad E_R(f)=\inf_{c\in\R}\|f-c\|_R,
\]
and use the same normalization $|V_R|^{-1/2}$ for edge fields. For nested patches the norm on the smaller patch is at most the norm on the larger one times the square root of the vertex-count ratio. The same inequality holds for $E_R$ by restricting a minimizing constant. Let $B$ be the incidence operator of an orientation, so that $L_w=B^*wB$. We say that $h$ solves $L_wh=f+B^*F$ in $V_R$ if the identity holds at every vertex of $V_R$ all of whose ambient neighbours lie in $V_R$; true boundary vertices carry the Neumann condition automatically. Put
\[
J_R(f,F)=R^2\|f\|_R+R\|F\|_R.
\]

\subsection{Exact harmonic models}
Each patch needs a model adapted to its boundary. A tangential affine function works on a flat side, a quadratic Poisson solution at an acute corner, and a harmonic mode of degree $3/2$ at an obtuse corner. These are the comparison functions for the next estimate.

\begin{lemma}[Acute quadratic \tP]\label{lem:quadratic}
The function $\psi^*(p,q)=\frac16(p^2+pq+q^2+2p+2q)$ satisfies $\sum_{u\sim v}(\psi^*(u)-\psi^*(v))=1$ at every vertex $v$ of $\Wedge$, the vertices on the two rays and the apex included; that is, $L_\one\psi^*=-1$. It is strictly increasing in $p$ and in $q$.
\end{lemma}
\begin{proof}
Write $6\psi^*=Q+2\ell$ with $Q=p^2+pq+q^2$ and $\ell=p+q$. The second differences of $Q$ in the three lattice directions $(1,0)$, $(0,1)$, $(1,-1)$ all equal $2$, and those of $\ell$ vanish, so the sum is $\frac16(2+2+2)=1$ at a vertex with six neighbours. At $(p,0)$ with $p\ge1$ the neighbours are $(p\pm1,0)$, $(p,1)$, $(p-1,1)$, and the sum is $\frac16\bigl(2+(Q(p,1)-Q(p,0))+(Q(p-1,1)-Q(p,0))+2\bigr)=\frac16(2+(p+1)+(1-p)+2)=1$. At the apex the neighbours are $(1,0)$ and $(0,1)$ and the sum is $\frac16(1+1+2+2)=1$. The ray $p=0$ follows by the symmetry $(p,q)\leftrightarrow(q,p)$. Finally $\psi^*(p+1,q)-\psi^*(p,q)=\frac16(2p+q+3)>0$.
\end{proof}

\begin{corollary}[The Fiedler vector near an acute corner \tP]\label{cor:corneridentity}
Let $w\equiv1$, let $\varphi$ be the Fiedler vector of $K_{m,k}$ with $\varphi(a)<0$, and $\kappa=-\lambda_1\varphi(a)>0$. Then $\chi=\varphi-\varphi(a)-\kappa\psi^*$ vanishes at $a$ and satisfies $\sum_{u\sim v}(\chi(v)-\chi(u))=\lambda_1(\varphi(v)-\varphi(a))\ge0$ at every vertex $(i,j)$ with $i\ge1$ and $j\le k-2$.
\end{corollary}
\begin{proof}
Such vertices have the same neighbours in $K_{m,k}$ and in $\Wedge$. There $\sum_{u\sim v}(\varphi(v)-\varphi(u))=\lambda_1\varphi(v)$ and, by Lemma~\ref{lem:quadratic}, $\sum_{u\sim v}(\psi^*(v)-\psi^*(u))=-1$; subtract.
\end{proof}

Thus next to an acute corner the Fiedler vector is the explicit quadratic $\kappa\psi^*$, the response to the constant source $\kappa$, up to a correction whose source is smaller by the factor $\lambda_1(\varphi-\varphi(a))/\kappa$. In the continuum a neighbourhood of $a$ is a Neumann sector of opening $\pi/3$; the forced solution is quadratic, while the homogeneous solutions $r^{3n}\cos(3n\vartheta)$ have degree at least three~\cite{KozlovMazyaRossmann}. At an interior or flat boundary point the gradient is carried by a homogeneous solution of degree one, and at an obtuse corner, generically, by one of degree $3/2$. Only the acute corners have $\pi/\omega>2$.

\begin{lemma}[Flat models \tP]\label{lem:flatmodels}
Affine functions are harmonic for the unweighted plane lattice. On a half-lattice the tangential physical coordinate $\ell$ along the boundary line is harmonic, at the boundary vertices as well as in the interior.
\end{lemma}
\begin{proof}
At an interior vertex the six neighbours come in opposite pairs. At a boundary vertex the four neighbours have tangential increments $1,-1,\frac12,-\frac12$.
\end{proof}

\begin{lemma}[Obtuse model \tP]\label{lem:obtuse}
On the unweighted obtuse wedge, with the increasing $j$ direction at angle $0$ and the increasing $i$ direction at angle $2\pi/3$, there is $H$ with $L_\one H=0$, $H(0,0)=0$ and
\[
H=H_0+O(1),\qquad H_0=r'^{3/2}\cos(3\vartheta'/2),
\]
where $(r',\vartheta')$ are polar coordinates about the point $o'$ obtained by shifting both rays outward, parallel to themselves, by $1/(2\sqrt3)$. All $j$-increasing and $i$-decreasing differences of $H$ are strictly positive, and every first difference is $O(\sqrt{1+r})$.
\end{lemma}
\begin{proof}
$H_0$ is harmonic, even across each shifted ray and odd under $i\leftrightarrow j$, and its derivatives of order $k$ are $O((1+r)^{3/2-k})$ away from a fixed finite region. At an interior vertex the opposite-pair second-order terms vanish by harmonicity, so $L_\one H_0=O((1+r)^{-5/2})$. At a side vertex, in tangent and inward normal coordinates with the true side $y=0$, the four edge increments are $(\pm1,0)$ and $(\pm\frac12,\frac{\sqrt3}2)$, and the sum of the function increments is $\sqrt3\,\partial_yH_0+\frac54\partial_x^2H_0+\frac34\partial_y^2H_0+O((1+r)^{-3/2})$. The Neumann condition on the shifted line $y=-1/(2\sqrt3)$ gives $\partial_yH_0=(2\sqrt3)^{-1}\partial_y^2H_0+O((1+r)^{-3/2})$ at $y=0$, so the second derivatives combine into $\frac54\Delta H_0=0$ and $L_\one H_0=O((1+r)^{-3/2})$ on the sides. Hence $f=-L_\one H_0$ is odd under $i\leftrightarrow j$ and $\sum_x|f_x|\log(2+r_x)<\infty$.

For each pair $x,x'$ exchanged by $i\leftrightarrow j$ solve $L_\one g=\delta_x-\delta_{x'}$ on finite induced wedges and pin $g$ at the apex. By the maximum principle and the voltage--energy identity the oscillation of $g$ equals the effective resistance between $x$ and $x'$, which by Rayleigh monotonicity is at most the resistance in a Cartesian square subgrid of side $R\asymp1+r_x$ containing both. In that subgrid the normalized products of path cosine eigenvectors are bounded by $2/(R+1)$ and the nonzero eigenvalues are at least $4(k^2+l^2)/(R+1)^2$, so the resistance is at most $C\sum_{0<k+l\le2R}(k^2+l^2)^{-1}\le C'\log(2+R)$. A diagonal subsequence gives a pinned dipole potential on the infinite wedge with the same bound. Summing these potentials weighted by $f_x$ converges uniformly and gives a bounded $h$ with $L_\one h=f$, $h(0,0)=0$; then $H=H_0+h$ is harmonic with the stated asymptotics.

The $j$-derivative of $H_0$ is $\frac32r'^{1/2}\cos(\vartheta'/2)\ge\frac34r'^{1/2}$ and the increasing-$i$ derivative is $\frac32r'^{1/2}\cos(\frac{2\pi}3+\frac{\vartheta'}2)\le-\frac34r'^{1/2}$, so the stated differences are positive outside a finite set. For the remaining ones, the differenced-generator identity of Proposition~\ref{prop:intertwining} applies on the wedge by zero extension: $D(-L_\one)=MD$ with $M$ Metzler and row sums $M\one=D(-L_\one)(j-i)\le0$, since $(-L_\one)(j-i)$ equals $-1$ on $\{i=0,j>0\}$, $+1$ on $\{j=0,i>0\}$ and $0$ elsewhere. If $DH$ had a nonpositive entry, take a minimal one; in $MDH=0$ at that row the off-diagonal contributions and the row-sum term force equality along every positive outgoing arc, and same-type translations reach arbitrarily large radius, contradicting eventual positivity.
\end{proof}

\subsection{Excess decay}
The local models are useful only if their errors decrease when the radius is reduced. We prove a one-step improvement with an exponent adapted to each opening angle. Iterating it will bring the approximation down to a single lattice neighbourhood.

\begin{lemma}[One-step improvement \tP]\label{lem:decay}
Fix an exponent $2<\beta<3$ in (i) and, for each patch type $X$ in (iv), an exponent $0<\beta_X<d_X$, where the first nonconstant Neumann degrees $d_X$ are $1$ in the plane and half-plane, $3$ in the acute wedge and $3/2$ in the obtuse wedge. For these choices there are $\theta\in(0,\frac18)$, $R_0$, $\delta_0>0$, $\nu>0$ and $C,C_1<\infty$ with the following properties, for every $R\ge R_0$, every patch $V_R$ and every $w$ with $\|w-\one\|_\infty\le\delta_0$ on $V_R$.
\begin{enumerate}
\item \emph{(Acute patches.)} If $L_wh=f+B^*F$ in $V_R$, then $E_{\theta R}(h)\le\theta^\beta E_R(h)+CJ_R(f,F)$.
\item \emph{(Flat patches.)} If $\|h\|_R\le1$ and $J_R\le\nu$, there are $|a|+|b|\le C_1$ such that $\|h-a-b\cdot(x-x_0)/R\|_{\theta R}\le\theta/4$ for a plane patch, and $\|h-a-b\ell/R\|_{\theta R}\le\theta/4$ for a half-plane patch, with $\ell$ the tangential coordinate centred at the side vertex.
\item \emph{(Obtuse patches.)} If $\|h\|_R\le1$ and $J_R\le\nu$, there are $|a|+|b|\le C_1$ with $\|h-a-bH/R^{3/2}\|_{\theta R}\le\theta^{3/2}/4$.
\item \emph{(Mean excess.)} For each patch type with first nonconstant Neumann-harmonic degree $d_X$ (one for plane and half-plane, three for acute, $3/2$ for obtuse patches) and the chosen exponent $\beta_X$, one has $E_{\theta R}(h)\le\theta^{\beta_X} E_R(h)+CJ_R$.
\end{enumerate}
Statement~(i) also holds, with $R_0$ and $C$ depending on the defect, for any fixed finite set of exceptional edges with conductances in a fixed compact subset of $(0,\infty)$.
\end{lemma}
\begin{proof}
We prove~(i); the others are identical. Suppose that the improvement $E_{\theta R}(h)\le\theta^\beta E_R(h)$ fails under the extra hypothesis $J_R\le\nu E_R(h)$, for every choice of large $R_0$ and small $\delta_0,\nu$. Normalizing by subtracting the mean and dividing by $E_R(h)$, we obtain a sequence with $R\to\infty$, $E_R(h)=1$, $J_R\to0$ and $w\to\one$ uniformly (in the fixed-defect variant, the same finite set of exceptional edges at all radii, with conductances bounded above and below).

\emph{Energy bound.} Use a cutoff $\eta$ supported in a slightly smaller patch, equal to one on a smaller one, with slope $O(R^{-1})$. Across each edge $Bh\,B(\eta^2h)=|B(\eta h)|^2-h(x)h(y)|B\eta|^2$, so testing the equation with $\eta^2h$ bounds the inner edge energy by a constant: $\|h\|_{\ell^2}=O(R)$, the cutoff error is $O(1)$, the scalar source contributes $O(R^2\|f\|_R)$ and the divergence term $O(R\|F\|_R)$ times the cutoff energy norm plus a bounded term, which is absorbed by Cauchy--Schwarz and ellipticity.

\emph{Passage to the limit.} Scale lengths by $R^{-1}$ and interpolate linearly on the equilateral triangles. The edge energy is comparable with the $H^1$ seminorm, and the normalized nodal and integral $L^2$ norms are equivalent (Lemma~\ref{lem:mass}). Rellich's theorem gives strong $L^2$ convergence on smaller truncations, including up to the true boundary. Test against samples of smooth functions supported away from the artificial boundary: the equilateral finite-element form agrees with the graph form up to a fixed scalar in the interior and half contributions on true boundary edges, whose error against a smooth test is $O(R^{-1/2})$ since there are $O(R)$ such edges with test increments $O(R^{-1})$; the weight error tends to zero, uniformly or as $O(R^{-1})$ for a fixed defect; and the scalar and divergence terms vanish by $J_R\to0$. The limit is therefore weakly harmonic, with the Neumann condition on the rays or on the flat side.

\emph{Contradiction.} Even reflection across the two rays of the acute sector gives a harmonic function near the apex that is invariant under rotation by $2\pi/3$; its first nonconstant homogeneous term has degree three, so its RMS oscillation on the $\theta$-patch is $O(\theta^3)$, with a constant controlled by the limiting $L^2$ norm. For a half-plane reflect once: the normal derivative vanishes on the line, so the Taylor polynomial of degree one is $a+b\ell/R$ and the remainder is $O(\theta^2)$ in RMS. In the plane the remainder after the affine Taylor polynomial is $O(\theta^2)$. At an obtuse sector the Neumann expansion has only a constant and the mode $r^{3/2}\cos(3\vartheta/2)$ below degree three, and $H(R\cdot)/R^{3/2}\to r^{3/2}\cos(3\vartheta/2)$ locally uniformly by Lemma~\ref{lem:obtuse}; the remainder is $O(\theta^3)=o(\theta^{3/2})$. To transfer a continuum approximation, first subtract the samples of its continuous model, using uniform convergence of the rescaled discrete obtuse model on compact sets. Elementwise mass equivalence bounds the inner nodal RMS by a universal multiple of the interpolated $L^2$ norm on a slightly larger patch (say $2\theta$). Strong convergence on that larger patch therefore gives the stated powers, with constants independent of $\theta$. Taking $\theta$ small enough that they are strictly below $\theta^\beta$, $\theta/4$ and $\theta^{3/2}/4$ respectively gives a contradiction. Finally, if $J_R>\nu E_R(h)$, use $E_{\theta R}(h)\le C_\theta E_R(h)\le(C_\theta/\nu)J_R$. A common $\theta$ works for the finitely many exponents fixed above. In the fixed-defect variant the exceptional edges contribute $O(R^{-1})$ against a sampled smooth test by the energy bound, even when their individual weights do not tend to one.
\end{proof}

\subsection{Iterated fits}
We apply the one-step improvement repeatedly, tracking both the error and the leading coefficient. A small error alone does not determine an edge sign if that coefficient can approach zero. The estimates here give the comparison used at lattice scale.

\begin{proposition}[Fit iteration \tP]\label{prop:iteration}
Write $P_b(x)=b\cdot(x-x_0)$ in the plane, $P_b=b\ell$ on a half-plane, and $P_b=bH$ in the obtuse wedge. Their degrees $\alpha$ are $1,1,3/2$, respectively. Suppose $L_wU=f_0+\lambda U$ in $V_R$, with $f_0$ constant, $\lambda\ge0$, and $\delta=\|w-\one\|_\infty\le\delta_0$. For a fit with $b\ne0$ put $A=|a|+C_*|b|R^\alpha$, where $C_*$ is a sufficiently large model constant. Suppose
\[
\|U-a-P_b\|_R\le\kappa |b|R^\alpha,\qquad
\frac{R^{2-\alpha}(|f_0|+\lambda A)}{\kappa|b|}+\frac{C\delta}{\kappa}\le\nu'.
\]
If $\kappa,\nu'>0$ are sufficiently small, then for $r_n=\theta^nR\ge R_0$ there are fits $a_n+P_{b_n}$ starting with $(a,b)$, with
\begin{gather*}
\|U-a_n-P_{b_n}\|_{r_n}\le\kappa |b_n|r_n^\alpha,\qquad
|b_{n+1}-b_n|\le C_1\kappa |b_n|,\\
|a_{n+1}-a_n|\le C_1\kappa |b_n|r_n^\alpha.
\end{gather*}
The scalar slope keeps its sign. A plane slope can change direction. The normalized scalar-source bound with the fixed envelope $A$ decreases geometrically, whereas $C\delta/\kappa$ stays constant.
\end{proposition}
\begin{proof}
Subtract the fit and divide by $\kappa |b_n|r_n^\alpha$. The scalar term is bounded by $r_n^{2-\alpha}(|f_0|+\lambda\|U\|_{r_n})/(\kappa|b_n|)$. The divergence field is $(1-w)BP_{b_n}$ before normalization, with contribution $C\delta/\kappa$, since $\|BP_{b_n}\|_{r_n}\le C|b_n|r_n^{\alpha-1}$ by Lemmas~\ref{lem:flatmodels} and~\ref{lem:obtuse}. Lemma~\ref{lem:decay}(ii)--(iii) gives a new normalized error at most $\theta^\alpha/4$ and coefficient corrections bounded by $C_1$. Rescaling gives the two increment estimates and the next fit bound when $C_1\kappa<1/4$.

To close the induction, let $q_+=\theta^\alpha(1+C_1\kappa)<1$ and $q_-=\theta^{2-\alpha}/(1-C_1\kappa)<1$. The earlier coefficient bounds give $|b_j|r_j^\alpha\le q_+^j|b|R^\alpha$ and $|a_j-a|\le C_1\kappa |b|R^\alpha/(1-q_+)$. Thus $\|U\|_{r_j}\le A$ whenever the fit bound holds, with one $C_*$ chosen before $R,a,b$. Also $r_j^{2-\alpha}/|b_j|\le q_-^j R^{2-\alpha}/|b|$. These estimates verify the small-source hypothesis for every next application and prove the assertion.
\end{proof}

\subsection{Links from fits}
The estimates so far concern fitted functions. At the final radius they give inequalities for the actual neighbours of a vertex. The link tests of Section~\ref{sec:setting} turn these inequalities into regularity for both signs, even when the interior slope has rotated.

\begin{lemma}[Regular links from microscopic fits \tP]\label{lem:links}
Let $x$ be injective and $T\ge1$ fixed.
\begin{enumerate}
\item If at an interior vertex $p$ the differences of $x$ to its six neighbours differ from those of an affine function with slope $b\ne0$ by less than $|b|/8$, then $p$ is regular for $x$ and for $-x$.
\item If at a vertex $p$ on an open flat side, or within distance $T$ of that side with a full interior link, its neighbour differences satisfy the same error bound relative to the tangential affine function $b\ell$, $b\ne0$, then $p$ is regular for both signs.
\item At an obtuse corner or a vertex at bounded distance from it with no other corner in its link, suppose that its incident axis differences differ from those of $bH$, $b\ne0$, by less than the minimum of $|b|\,|(DH)_e|$ on those axis edges. The axis signs agree with those of $bH$ and the vertex is regular for both signs.
\end{enumerate}
\end{lemma}
\begin{proof}
(i) The six neighbour directions form three opposite pairs $60^\circ$ apart. For an affine slope $b\ne0$, at most one opposite pair has projections of absolute value less than $|b|/4$, because $\arcsin\frac14<30^\circ$. The remaining four directions have fixed signs, forming a lower block and a higher block that are consecutive in the cyclic link; each of the two ambiguous directions lies at a block interface, so either choice of its strict sign keeps both the strict lower set and the strict upper set nonempty arcs. If no pair is ambiguous the conclusion follows from the half-plane separation of the signs of a linear function. (ii) At a flat boundary vertex every projection of a tangential slope onto a neighbour has magnitude at least $|b|/2$; the signs split the path link into two nonempty intervals. At a full-link vertex apply (i). (iii) After an overall sign choice the strict signs of $DH$ force the pattern of Theorem~\ref{thm:reduction} on the finitely many edges involved.
\end{proof}

\section{The infinite acute wedge}\label{sec:wedge}
The acute patch of Section~\ref{sec:local} has a nonzero limiting source. We solve the corresponding problem on the infinite wedge and relate it to finite-grid profiles. Monotonicity on the two boundary rays supplies the corner information in Theorem~\ref{thm:D}.

Let $\Wedge$ carry weights $w>0$ equal to one off a finite set of edges, and write $Q=\psi^*$, so $L_\one Q=-1$ by Lemma~\ref{lem:quadratic}.

\begin{theorem}[Corner profile \tP]\label{thm:wedge}
There is exactly one $\psi_w$ with $L_w\psi_w=-1$, $\psi_w(o)=0$ and $\psi_w-Q$ bounded.
\end{theorem}
\begin{proof}
The forcing for $g=\psi_w-Q$ is $L_wg=-1-L_wQ=B^*((1-w)BQ)$, a finite linear combination of edge dipoles. To solve $L_wg=\delta_x-\delta_y$ for an edge $xy$, exhaust $\Wedge$ by induced finite triangles containing that edge, solve the finite compatible Neumann problem and pin $g(o)=0$. By the maximum principle the maximum and minimum are attained at $x$ and $y$, including ties, and testing with $g$ gives $w_{xy}(g(x)-g(y))^2\le\langle g,L_wg\rangle=g(x)-g(y)$. Thus $\|g\|_\infty\le1/w_{xy}$ uniformly in the exhaustion, and a diagonal subsequence solves the infinite problem with the same bound. Adding the finitely many pinned dipole potentials gives existence. For uniqueness, the cutsets separating $\{p+q\le r\}$ from $\{p+q\ge r+1\}$ are disjoint, have $2(r+1)$ edges and eventually unit conductances, so the Nash--Williams lower bound for the effective resistance to infinity diverges and the reversible walk is recurrent~\cite{LyonsPeres}. A bounded harmonic function then equals its value at $o$, by optional stopping at the almost surely finite hitting time of $o$ and bounded convergence.
\end{proof}

\begin{corollary}[Excess of the corner profile \tP]\label{cor:wedgeexcess}
There are $C,R_0$, independent of the support of the defect, such that $\delta=\|w-\one\|_\infty\le\delta_0$ implies
\[
E_r(\psi_w-Q)\le C\delta r^2\qquad(r\ge R_0).
\]
\end{corollary}
\begin{proof}
Apply Lemma~\ref{lem:decay}(i) to $\psi_w-Q$ with $F=(1-w)BQ$, so $\|F\|_R\le C\delta R$ and $J_R\le C\delta R^2$: $E_{\theta R}\le\theta^\beta E_R+C\delta R^2$. Iterate down from $r\theta^{-j}$. Boundedness of $\psi_w-Q$ (Theorem~\ref{thm:wedge}) suppresses the outer term as $j\to\infty$, whatever its dependence on the defect, and $\beta>2$ makes the geometric sum $O(\delta r^2)$.
\end{proof}

\begin{theorem}[Convergence of finite-square profiles \tP]\label{thm:profiles}
Implant the defect $w$ at the acute corner $a$ of $K_{N,N}$, all other weights being one, and orient the Fiedler vector $\varphi_N$ so that its macroscopic limit is negative at $a$. For every fixed vertex $v$,
\[
\frac{\varphi_N(v)-\varphi_N(a)}{-\lambda_1\varphi_N(a)}\longrightarrow\psi_w(v)\qquad(N\to\infty).
\]
\end{theorem}
\begin{proof}
\emph{Macroscopic limit.} Give the interpolants coordinates of mesh $(N-1)^{-1}$ in the unit rhombus. The defect changes the unscaled edge energy of smooth samples by $O(N^{-2})$ and the boundary weights by $O(N^{-1})$; with Lemmas~\ref{lem:spiralweights} and~\ref{lem:mass} and the min--max argument of Proposition~\ref{prop:spiralconv} (lower semicontinuity on compact subdomains avoiding the defect, then exhaustion), the first two scaled eigenvalues converge to the corresponding Neumann eigenvalues. The first is simple (Lemma~\ref{lem:contmono}) and the acute corner is a strict extremum, so $\lambda_1\asymp N^{-2}$ and the normalized eigenvectors converge, with the chosen orientation, to $U$ with $U(a)<0$.

\emph{From scale $N$ to scale one.} Write $g_N=N\varphi_N$ with $\|\varphi_N\|_{\ell^2}=1$. For $R\le cN$ the global norm gives $\|g_N\|_R\le CN/R$, and the scalar forcing in Lemma~\ref{lem:decay}(i) satisfies $R^2\|\lambda_1g_N\|_R\le CR/N$. Starting at $R\asymp N$ and iterating, $\beta>2$ gives $E_R(g_N)\le CR/N$ down to $R_0$. Averages on nested comparable scales differ by at most a constant times the outer oscillation; telescoping and comparing the average at radius $R_0$ with $g_N(a)$ through the finite vertex count gives $\|g_N-g_N(a)\|_R\le CR/N$ for $R_0\le R\le cN$. At $R\sim tN$ strong convergence identifies the limiting average with that of $U$ on the macroscopic truncation; letting $t\downarrow0$ and using continuity of $U$ at the corner, $g_N(a)\to U(a)<0$.

\emph{The pinned profile.} Put $u_N=(g_N-g_N(a))/(-\lambda_1g_N(a))$. It vanishes at $a$ and $L_wu_N=-1+\lambda_1u_N$. The preceding bound gives $R^2\|-1+\lambda_1u_N\|_R\le CR^2$; since the starting oscillation is $O(N^2)$, a second iteration followed by telescoping gives $\|u_N\|_R\le CR^2$. Now apply Lemma~\ref{lem:decay}(i) to $u_N-\psi_w$: its source is $\lambda_1u_N$, so $J_R\le CR^4/N^2$, and its starting oscillation is $O(N^2)$ because $\psi_w=Q+O_w(1)$. At any fixed $r\ge R_0$, the geometric sum with $2<\beta<4$ gives $E_r(u_N-\psi_w)\le CN^{2-\beta}r^\beta\to0$. Both profiles vanish at $a$, so on a fixed truncation containing $a$ the oscillation bounds the pointwise error.
\end{proof}

The same argument applies to arbitrary near-uniform weights on squares, and on rectangles of bounded aspect ratio with constants depending on the aspect bound. For $\delta$ small and $N$ large, $|g_N(a)|$ is bounded below uniformly: otherwise take $\delta\to0$, $N\to\infty$ and repeat the compactness argument with the uniform-in-$\delta$ constants of Lemma~\ref{lem:decay}; for bounded $N$ use Theorem~\ref{thm:monotone} and continuity. With $H_N=u_N-Q$, whose scalar source is $\lambda_1u_N$ and divergence field $(1-w)BQ$, one obtains
\begin{equation}\label{eq:finiteexcess}
E_r(H_N)\le C\bigl(N^{2-\beta}r^\beta+\delta r^2\bigr)\qquad(R_0\le r\le cN).
\end{equation}

\begin{theorem}[Uniform boundary monotonicity \tP]\label{thm:raymonotone}
There is $\delta_*>0$, independent of the radius and of the number of perturbed edges, such that for every finite defect with $\|w-\one\|_\infty<\delta_*$, $\psi_w$ is strictly increasing along both rays of $\Wedge$ away from $o$.
\end{theorem}
\begin{proof}
Consider a ray vertex $(s,0)$ and the half-plane patch of radius $R=\eta s$ about it, with $\eta$ small enough that the patch does not meet the other ray. Write $x=p-s$ and $\ell=x+q/2$, the tangential coordinate, which is exactly harmonic for the unweighted half-lattice (Lemma~\ref{lem:flatmodels}). The quadratic expands as
\[
Q(s+x,q)=Q(s,0)+b\ell+\tfrac16(x^2+xq+q^2+q),\qquad b=\tfrac{2s+2}6,
\]
and the quadratic remainder has RMS at most $C(R^2+R)$ on the patch. By Corollary~\ref{cor:wedgeexcess} on an acute patch containing the half-plane patch, the RMS of $\psi_w-Q$ modulo a constant there is at most $C\delta s^2/\eta$. Hence, after adjusting a constant $a$, $\|\psi_w-a-b\ell\|_R\le\kappa bR$ if $s$ is large, $\eta$ is small compared with $\kappa$, and $\delta$ is small compared with $\kappa\eta^2$. Apply Proposition~\ref{prop:iteration} with the half-plane model, $f_0=-1$ and $\lambda=0$: the normalized source is $R/(\kappa b)+C\delta/\kappa$, small at the start by the choice of $\eta,\delta$ and decreasing afterwards, since $(\theta R)/b'\le\theta R/((1-C_1\kappa)b)$. The slope stays positive. Stop at a radius in $[R_0,R_0/\theta]$: the error on an individual side increment is at most $2|V_R|^{1/2}\kappa b'R\le C\kappa b'(R_0/\theta)^2$, which is less than $b'/2$ once $\kappa$ is chosen small after the constants of Lemma~\ref{lem:decay} and before $\eta,\delta$. So the increment is strictly positive. The finitely many ray vertices with $s$ below the starting threshold are handled by the pointwise consequence of Corollary~\ref{cor:wedgeexcess} on a fixed truncation, after decreasing $\delta_*$ once more. Interchanging $p$ and $q$ proves the claim for the other ray.
\end{proof}

\begin{corollary}\label{cor:wedgethreshold}
Let $c_\Wedge(D)$ be the infimum of the contrasts $c$ for which some $w$ with values in $[1/c,c]$, equal to one outside distance $D$ of $o$, gives $\psi_w$ a strict local maximum along the boundary path of $\Wedge$. Then $\inf_Dc_\Wedge(D)>1$.
\end{corollary}

Theorems~\ref{thm:wedge}, \ref{thm:profiles} and~\ref{thm:raymonotone} prove Theorem~\ref{thm:D}. The bound in Corollary~\ref{cor:wedgethreshold} allows the support radius to diverge. The excess estimate also gives a profile for coefficients distributed over the whole wedge.

\begin{corollary}[Profiles for infinite perturbations \tP]\label{cor:globalwedge}
For some $\delta_0'>0$, every system of wedge conductances with $\delta=\|w-\one\|_\infty\le\delta_0'$ has a unique solution $L_w\psi=-1$, $\psi(o)=0$, with $\|\psi\|_R=O(R^2)$. It satisfies $\|\psi-Q\|_R\le C\delta R^2$ for $R\ge R_0$ and is strictly increasing on both rays. For growing rectangles of any fixed bounded aspect, reduce the contrast allowance if necessary depending on that aspect bound. If their conductances converge on each fixed edge near $a$ to $w$, their pinned, normalized Fiedler profiles converge pointwise to $\psi$.
\end{corollary}
\begin{proof}
Truncate $w$ to unit weights outside successively larger triangles. Corollary~\ref{cor:wedgeexcess} gives $E_R(\psi-Q)\le C\delta R^2$ uniformly for their solutions. Since $(\psi-Q)(o)=0$, its mean on the fixed $R_0$ patch is bounded by $|V_{R_0}|^{1/2}E_{R_0}(\psi-Q)$. Telescoping means on geometrically increasing radii gives $\|\psi-Q\|_R\le C\delta R^2$. This bounds each fixed coordinate and a diagonal limit solves the equation with the asserted growth. A harmonic difference $h$ of two such solutions has $E_R(h)=O(R^2)$; applying Lemma~\ref{lem:decay}(i) from $R=r\theta^{-j}$ to $r\ge R_0$ gives $E_r(h)\le C r^2\theta^{(\beta-2)j}\to0$. Pinning gives uniqueness. The proof of Theorem~\ref{thm:raymonotone} uses only the excess bound and the equation, so its strict microscopic increment bound applies to this limit as well. For the finite rectangles, orient at $a$ and use the uniform estimates preceding~\eqref{eq:finiteexcess}, whose constants may depend on the aspect bound. They give $|g_N(a)|\ge c$ and $\|u_N\|_R\le CR^2$. Every subsequential pointwise limit solves $L_wu=-1$ since $\lambda_1\to0$, has the specified growth and vanishes at $o$. Uniqueness identifies every limit.
\end{proof}

For constant conductances $w_e=t$, the solution is $Q/t$ by the equation and uniqueness. When $t\ne1$ its difference from $Q$ grows quadratically. Thus the growth class in Corollary~\ref{cor:globalwedge} accommodates even the constant-coefficient example, and the order $\delta R^2$ in its error estimate is attained.

\section{Fixed contrast for bounded aspect ratios}\label{sec:aspect}
When the side lengths are comparable, the first mode of the continuum parallelogram supplies the initial approximation. We combine it with the lattice estimates and the acute-corner profile to prove the fixed-contrast result in this first range of shapes.

\begin{theorem}[Bounded aspect \tP]\label{thm:aspect}
For each $A\ge1$ there is $c_A>1$ such that for all $m,k$ with $A^{-1}\le(m-1)/(k-1)\le A$ and all $w\in[1/c_A,c_A]^E$, $\lambda_1(w)$ is simple, and whenever $\varphi$ is injective it is two-sided perfect with critical vertices exactly the two acute corners, one for each sign.
\end{theorem}

\begin{lemma}[Corner expansions of the continuous eigenfunction \tP]\label{lem:cornerexp}
Let $U$ be as in Lemma~\ref{lem:contmono}, with eigenvalue $\mu$. Near a corner of opening $\omega$, $U$ has a convergent expansion in the modes $J_{n\pi/\omega}(\sqrt\mu\,r)\cos(n\pi\vartheta/\omega)$, which may be differentiated termwise on smaller radii. At an acute corner $o$ the constant term is nonzero and $U=U(o)(1-\mu r^2/4)+O(r^3)$. At an obtuse corner the coefficient of $r^{3/2}\cos(3\vartheta/2)$ is nonzero.
\end{lemma}
\begin{proof}
The expansion follows by cosine projection in the angle, solving the Bessel equations, and excluding the singular branches by finite local energy; convergence with derivatives follows from the $L^2$ bound of the coefficients on a fixed circle and the small-argument Bessel estimates, as in Step~2 of Proposition~\ref{prop:spiraleig}. At the acute corner $U(o)\ne0$ because $o$ is a strict extremum (Lemma~\ref{lem:contmono}). At an obtuse corner, if the $r^{3/2}$ coefficient vanished and the corner value were nonzero, the radial quadratic $-\mu U r^2/4$ would give equal signs to the derivatives along the two outward rays, contrary to the two oriented monotonicities of Lemma~\ref{lem:contmono}. If the corner value also vanished, the first term would be $r^{3n/2}\cos(3n\vartheta/2)$ with $n\ge2$, whose derivative along the first side is proportional to $\cos((3n/2-1)\vartheta)$ and changes sign inside the wedge, again a contradiction.
\end{proof}

\begin{proof}[Proof of Theorem~\ref{thm:aspect}]
Simplicity holds for $c_A\le c_{\rm sp}$ by Proposition~\ref{prop:gap}. Suppose the assertion fails. Then there is a sequence of grids and weights with $\|w-\one\|_\infty\to0$ and a vertex $v_n$, other than the two acute corners, that is critical for $\varphi$ or $-\varphi$, or at which an acute corner fails to be the extremum. Bounded sizes are excluded by Theorem~\ref{thm:radius} and Theorem~\ref{thm:generic}. Hence the long side $N\to\infty$ and, after a subsequence, the rescaled grids converge to a fixed $60^\circ/120^\circ$ parallelogram with both sides of positive length. The min--max argument of Theorem~\ref{thm:profiles} works on these varying domains after pulling back to a fixed reference rhombus, where the metric tensors converge uniformly and stay uniformly elliptic. Limits of two nodally orthonormal Fiedler vectors would give two orthonormal first continuum eigenfunctions, impossible by Lemma~\ref{lem:contmono}. Fix the orientation and let $g_N=\sqrt{mk}\,\varphi_N\to U$ in the normalized interpolated $L^2$ norm, with $N^2\lambda_1\to\frac32\mu$ up to the mesh normalization. Pass to a further subsequence along which the macroscopic position of $v_n$ converges. In each case below we start a fit on a patch of radius $tN$ with $t$ small, take $N$ large to transfer the continuum Taylor expansion through strong local $L^2$ convergence and norm equivalence, and iterate Proposition~\ref{prop:iteration} down to a fixed microscopic radius. Since $\lambda_1N^2=O(1)$ and the intercepts stay bounded, the normalized source in Proposition~\ref{prop:iteration} is $O(t^{2-\alpha}/\kappa)$ at the start. The order of choices is: $\theta,R_0$ from Lemma~\ref{lem:decay}; the terminal radius; $\kappa$; then $t$; then $N$.

\emph{Interior limit.} The continuum gradient at the limit point is nonzero (Lemma~\ref{lem:contmono}). Start a plane fit; its relative Taylor error and its source ratio tend to zero as $t\downarrow0$. At the terminal radius Lemma~\ref{lem:links}(i) gives regular links. Rotation of the slope across scales is harmless.

\emph{Limit on an open side.} Start a half-plane fit at the nearest side vertex using the nonzero tangential derivative. If the distance $d$ of $v_n$ to the side stays bounded by $T$, stop at a fixed radius containing $v_n$ and its neighbours. The RMS error there bounds each increment error by $2|V_R|^{1/2}\kappa |b|R$, so choose $\kappa$ after $T$. Lemma~\ref{lem:links} gives regularity. If $d\to\infty$, run the half-plane iteration down to the last radius $R\ge 4d$, which lies in $[4d,4d/\theta)$. A plane patch of radius $d/3$ about $v_n$ lies inside it. The RMS restriction costs at most $CR/d$ and division by the new scale costs another $3R/d$. Thus choosing the preceding half-plane tolerance smaller by a fixed factor supplies the required plane tolerance. The scalar forcing on the smaller patch is bounded using the envelope from Proposition~\ref{prop:iteration}, or by the same RMS restriction. The tangential fit has a positive projection on both oriented axes.

\emph{Limit at an acute corner.} Use~\eqref{eq:finiteexcess} with the sign oriented at that corner. At bounded lattice distance $s$ from it this gives the strict unweighted axis signs, since on a fixed patch the error modulo a constant tends to zero. For $s\to\infty$, $s=o(N)$, the RMS error from $Q$ modulo a constant is $o(s^2)$ on a corner patch of radius $Cs$. Pass to a subsequence on which the ratio of distance to the nearest ray to $s$ converges. If its limit is positive, use a plane patch of radius $\eta s$ about $v_n$ with $\eta$ smaller than half that limit. If its limit is zero, use a half-plane patch of the same radius centred on the nearest ray and then the preceding side argument. The quadratic Taylor error is $O((\eta s)^2+\eta s)$, with the exact tangent expansion from Theorem~\ref{thm:raymonotone} on the ray. The slope is at least $cs$ and has a fixed positive margin on both oriented axes. Restricting the corner RMS error costs $C/\eta$, so the relative starting error is $O(\eta)+o(1)/\eta^2$. For the normalized profile $L_wu_N=-1+\lambda_1u_N$, $\|u_N\|_{Cs}\le Cs^2$. At the new fit its intercept has size $O(s^2)$ for fixed $\eta$ and large $n$ (the fitted constant for $u_N-Q$ is $O(s^2)$). The source ratio is therefore $O(\eta/\kappa)$. Choose $\eta$ after the new fit tolerance and then take $n$ large.

\emph{Limit at an obtuse corner.} Lemma~\ref{lem:cornerexp} gives a nonzero coefficient of $r^{3/2}\cos(3\vartheta/2)$. Start a fit $a+bH$ at radius $tN$ with $b$ equal to that coefficient times $N^{-3/2}$. Its relative error is $O(t^{1/2})+o_N(1)$, for fixed $t$. At bounded distance from the corner finish at a fixed radius containing all incident edges, using the strict axis signs from Lemma~\ref{lem:obtuse}. Otherwise iterate to the last radius $R\ge 4s$, where $s\to\infty$ is the distance from the corner; $4s\le R<4s/\theta$. Use a plane or side patch of radius $\eta s$ as in the acute case. On it $H_0$ has slope at least $cs^{1/2}$ and second derivatives $O(s^{-1/2})$. At a true side its normal derivative is $O(s^{-1/2})$ by the constant shift of its Neumann line. Thus the relative affine error coming from $H=H_0+O(1)$ is $O(\eta)+o_s(1)$ for fixed $\eta$. The restricted corner-fit error contributes at most $C_\theta\kappa_{\rm corner}/\eta^2$ in slope units. The source contribution on the new patch, divided by $|b|s^{1/2}$ and multiplied by $\eta s$, is bounded by $C_\theta\eta$ times the corner envelope $(|f_0|+\lambda A)R^{1/2}/|b|$, up to a harmless constant for the intercept envelope of the new fit. Choose the desired plane tolerance first, then the side tolerance if needed, then $\eta$, and finally the corner tolerance and macroscopic $t$. This finite order of choices permits all transfers before the terminal microscopic test.

In all cases the vertex $v_n$ is regular for $\varphi$ and $-\varphi$, a contradiction. At the two acute corners~\eqref{eq:finiteexcess} gives the strict incident signs: the corner is the extremum, and for the opposite sign its lower link is the whole path link, hence regular. Finally choose $c_A>1$ so that $[1/c_A,c_A]^E$ lies in the neighbourhood obtained.
\end{proof}

\section{Thin grids and the proof of the fixed-contrast theorem}\label{sec:thin}

Theorem~\ref{thm:aspect} leaves open rectangles whose length grows much faster than their width. We treat bounded and diverging widths separately, then combine their neighbour comparisons with the bounded-aspect case to prove Theorem~\ref{thm:B}.

Throughout, the short and long sides may be exchanged by the transposition $(i,j)\mapsto(j,i)$ combined with $f\mapsto-f$.

\subsection{Bounded width}
With the width fixed, a transverse spectral gap controls deviations from the column averages. The longitudinal flux then recovers both signs of the axis increments uniformly in the length. This disposes of the first class of thin rectangles.

\begin{theorem}[Fixed width \tP]\label{thm:fixedwidth}
For each integer $m\ge2$ there is $c_m>1$ such that for all $k\ge2$ and all $w\in[1/c_m,c_m]^E$ on $K_{m,k}$, the Fiedler eigenvalue is simple and its eigenvector, suitably signed, is strictly decreasing in $i$ and strictly increasing in $j$.
\end{theorem}
\begin{proof}
Suppose there are counterexamples with $w\to\one$. If $k$ stays bounded, pass to a fixed grid and use continuity at the unweighted simple, strictly monotone Fiedler vector (Theorem~\ref{thm:monotone}). Thus $k\to\infty$. Normalize $\sum f_{ij}^2=mk$ and write $f_{ij}=t_j+u_{ij}$ with column means $t_j=m^{-1}\sum_if_{ij}$.

\emph{Longitudinal limit.} Comparison with the Cartesian grid and a longitudinal cosine test give $\lambda_1\asymp k^{-2}$ and graph energy $E(f)=O_m(k^{-1})$. By horizontal Cauchy--Schwarz $\sum_j(t_{j+1}-t_j)^2\le CE(f)/m$, so the interpolated column means on $[0,1]$ are bounded in $H^1$ and have uniformly convergent subsequences; vertical path Poincar\'e gives $\sum u_{ij}^2\le C_mE(f)=o(1)$. The limit $t$ has zero mean and unit $L^2$ norm. For smooth $v$ constant near both endpoints, test against $g_{ij}=v((j-i/2)/k)$. At uniform weights the physical longitudinal coordinate $s=j-i/2$ is harmonic away from the end columns; the sum of the squared increments of $s$ over the edges at a vertex is $3$ in interior rows and $\frac52$ on the two transverse sides. Taylor expansion gives $k^2L_\one g=-(s_i/2)v''(j/k)+O_m(k^{-1})$ with $s_i\in\{3,\frac52\}$, vanishing in the end columns. The pairing of $L_w-L_\one$ against $f,g$ is $o(k^{-1})$ by Cauchy--Schwarz. Passing to the limit,
\[
D_m\int_0^1t'v'=\Lambda\int_0^1tv,\qquad D_m=\frac{3-1/m}2,\qquad\Lambda=\lim k^2\lambda_1.
\]
The tests are dense in $H^1$, and the same computation for $g$ with its mean subtracted bounds the continuum Rayleigh quotient, so approximation of the first Neumann cosine gives $\Lambda\le D_m\pi^2$. Hence $t=\pm\sqrt2\cos(\pi\,\cdot)$ and $\Lambda=D_m\pi^2$. A multiple Fiedler eigenspace along the sequence would contain normalized vectors orthogonal to the sampled cosine, incompatible with this limit. Orient $f$ so that $t_j\to-\sqrt2\cos(\pi j/k)$ uniformly.

\emph{Exact flux.} For each cut between columns $j$ and $j+1$, let $E_j$ be its crossing edges and $F_j$ the sum of their weighted rightward increments. Summing the eigen-equation over the columns $0,\dots,j$,
\begin{equation}\label{eq:flux1}
F_j=-\lambda_1m\sum_{r=0}^jt_r,\qquad F_j\asymp\lambda_1m\min(j+1,k-j-1),\qquad|F_{j+1}-F_j|\le C_m\lambda_1m.
\end{equation}
The two-sided bound follows from the cosine limit: near the ends by its sign and the exact zero sum, and in the middle by convergence of normalized partial sums.

\emph{Transverse Schur complement.} For column-centred vectors $z$ let $\delta_jz$ be their rightward differences on $E_j$, $a_j=\sum_{e\in E_j}w_e$ and $D_jz=a_j^{-1}\sum_{e\in E_j}w_e(\delta_jz)_e$. Then $t_{j+1}-t_j=F_j/a_j-D_ju$. Let $T$ be the symmetric form on column-centred vectors given by the vertical energy plus
\[
\sum_j\sum_{e\in E_j}w_e\bigl((\delta_jx)_e-D_jx\bigr)\bigl((\delta_jy)_e-D_jy\bigr).
\]
Substituting the mean increments into the eigen-equation tested against a column-centred function gives $(T-\lambda_1)u=-D^\top F$ with $D=(D_j)_j$. For fixed $m$ the form $T$ is uniformly bounded and uniformly coercive, the latter by vertical Poincar\'e, and has column-block bandwidth one. For a large fixed $\Theta_m$,
\[
(T-\lambda_1)^{-1}=\Theta_m^{-1}\sum_{\ell\ge0}\bigl[I-\Theta_m^{-1}(T-\lambda_1)\bigr]^\ell,
\]
where the bracket has norm at most some $\rho_m<1$ uniformly for large $k$ and its $\ell$-th power has block bandwidth at most $\ell$. The block entries of the inverse therefore decay like $C_m\rho_m^{|j-l|}$ and converge under local convergence of coefficients and domains, since each finite initial sum depends on finitely many coefficients and the tail is geometrically small. The same series solves the limit equation on a full or half strip for forcing of polynomial growth, and the solution is unique in the polynomial-growth class: applying the $\ell$-th power of the bracket to a homogeneous solution bounds its norm at a fixed column by $\rho_m^\ell$ times its norm on an $\ell$-column neighbourhood, which grows only polynomially.

\emph{Local limits.} Choose a nonpositive oriented axis difference along the counterexample sequence; after a subsequence its transverse row and type are fixed. If both longitudinal ends recede from it, normalize by the cut flux $F_j$ at its column (a neighbouring cut for a vertical edge). For every fixed $r$, $F_{j+r}/F_j\to1$, with ratios bounded by $C_m(1+|r|)$ on the whole strip. The decaying inverse blocks and the reconstruction of the mean increments give convergence of the local differences to those of the uniform strip profile of unit flux, unique up to a constant: a positive multiple of $j-i/2$, which is harmonic on the strip with flux $m+(m-1)/2$ and has strictly positive oriented horizontal and vertical differences. If the edge stays at bounded distance from the left end, normalize by $\lambda_1m\sqrt2$; the rescaled flux tends to $j+1$ for each fixed $j$ and is bounded by $C_m(j+1)$. The same argument gives convergence of the local differences to those of the uniform half-strip profile, which is also the limit of the uniform finite grids; Theorem~\ref{thm:monotone} gives nonnegative limiting differences, at least one positive by the flux. The profile satisfies $L_\one f=-1/m$, as one sees by subtracting a fixed left-end value before renormalizing and using $f_{ij}\to-\sqrt2$ locally; hence its oriented differences satisfy $MDf=0$. The half-strip matrix $M$ is Metzler, both edge classes are irreducible, and there are cross arcs in both directions because there is a longitudinal end and a transverse side. A zero component of $Df$ would force all its outgoing neighbours to vanish and propagate to all components, contradicting the flux. So all differences of the profile are strictly positive. The right end follows by the half-turn and sign reversal. In each regime the normalized difference contradicts the choice of the failing edge.
\end{proof}

Generic perfection for fixed width follows from Theorems~\ref{thm:fixedwidth}, \ref{thm:reduction} and~\ref{thm:generic}.

\subsection{Width tending to infinity, aspect tending to zero}
The fixed-width constants need not survive when the width also grows. Rescaling by that width gives an affine limit deep inside the strip and a forced solution on a semi-infinite strip near an end. These two limits supply the local comparisons for the last range of shapes.

Let $M=M_n\to\infty$ rows and $N=N_n$ columns with $M/N\to0$, vertices $(i,j)$, $0\le i<M$, $0\le j<N$, and $\delta_n=\max_e|w_e-1|\to0$. Let $g$ be a first nonconstant eigenvector with mean zero and $\sum g^2=MN$, $L_wg=\lambda g$, and put $a_j=M^{-1}\sum_ig_{ij}$, $v_{ij}=g_{ij}-a_j$. The product-grid Poincar\'e bound and a longitudinal test give $cN^{-2}\le\lambda\le CN^{-2}$; in particular $\sum_e(dg_e)^2\le CM/N$ and
\begin{equation}\label{eq:thinbasic}
\sum_j(a_{j+1}-a_j)^2\le\frac CN,\qquad\sum_{i,j}v_{ij}^2\le CM^2\sum_{i,j}(g_{i+1,j}-g_{ij})^2\le\frac{CM^3}N.
\end{equation}

\begin{proposition}[Longitudinal limit and exact flux \tP]\label{prop:thinflux}
After orientation, $a_j\to-\sqrt2\cos(\pi j/N)$ uniformly and $N^2\lambda\to\frac32\pi^2$. With all edges crossing cut $j$ oriented toward column $j+1$, the flux $F_j=\sum_{e}w_e\,dg_e$ satisfies $F_j=-\lambda M\sum_{t\le j}a_t$, $c\lambda Md_j\le F_j\le C\lambda Md_j$ with $d_j=\min(j+1,N-1-j)$, and $|F_j-F_\ell|\le C\lambda M|j-\ell|$.
\end{proposition}
\begin{proof}
The affine interpolation of $a_j$ at $s=j/N$ is bounded in $H^1(0,1)$ and precompact in $C^0$; every limit $a$ has mean zero and norm one by~\eqref{eq:thinbasic}. Embed the grid with the increasing $j$ direction at angle $0$ and the increasing $i$ direction at $120^\circ$; the physical longitudinal coordinate is $t=j-i/2$. Test with $z_{ij}=\chi((j-i/2)/N)$, $\chi$ smooth near $[0,1]$. The weighted energy pairing differs from the uniform one by $O(\delta_nM/N)$, and the increments of $z$ equal $\chi'(j/N)/N$ times the $t$-increment of the edge up to $O(M/N^2)$, with aggregate error $O(M^2/N^2)$ by Cauchy--Schwarz and~\eqref{eq:thinbasic}. Across cut $j$, together with the vertical edges in column $j$, the coefficient of $\chi'(j/N)/N$ equals
\[
\sum_i(g_{i,j+1}-g_{ij})+\tfrac12\sum_{i<M-1}(g_{i+1,j+1}-g_{ij})-\tfrac12\sum_{i<M-1}(g_{i+1,j}-g_{ij})=\tfrac{3M}2(a_{j+1}-a_j)-\tfrac12(g_{0,j+1}-g_{0,j}).
\]
After multiplying the energy by $N/M$ the displayed row correction is $O(M^{-1/2})$, since $\sum_j|g_{0,j+1}-g_{0,j}|\le C\sqrt M$. The last column has vertical edges unpaired with a cut. Before multiplication their contribution is at most $C\sqrt{M}\,(M/N)^{1/2}/N$ by Cauchy--Schwarz, hence $O(N^{-1/2})$ after normalization. The mass pairing converges to $\int a\chi$ because $\chi((j-i/2)/N)=\chi(j/N)+O(M/N)$. Thus every subsequential limit $\mu$ of $N^2\lambda$ satisfies $\frac32\int a'\chi'=\mu\int a\chi$. The same expansion for the trial function $\cos(\pi(j-i/2)/N)$ minus its mean, whose leading cut-and-column coefficient is $M+(M-1)/4+(M-1)/4=(3M-1)/2$ and whose squared norm is asymptotic to $MN/2$, gives $\limsup N^2\lambda\le\frac32\pi^2$. The Neumann problem then forces the cosine limit and $\mu=\frac32\pi^2$. Summing the graph equation over the columns $0,\dots,j$ gives the flux identity; the two-sided bounds follow from the strict sign of $a$ near each end, the zero sum, and Riemann sums of the cosine integral in the middle.
\end{proof}

\begin{lemma}[Localization on the width scale \tP]\label{lem:localize}
There are $\alpha_0>0$ and $C$ such that for every $j_0$,
\begin{equation}\label{eq:localize}
\sum_{e:\,|j(e)-j_0|\le M}(dg_e)^2\le CM^{-1}\sum_je^{-2\alpha_0|j-j_0|/M}F_j^2,
\end{equation}
where $j(e)$ is the smaller column index of $e$; the estimate also controls vertical edges and holds on truncated windows.
\end{lemma}
\begin{proof}
Let $A_j=\sum_{e\text{ crossing }j}w_e\asymp M$ and $B_j(v)=\sum_{e\text{ crossing }j}w_e\,dv_e$ for column-centred fields. Substituting $a_{j+1}-a_j=(F_j-B_j(v))/A_j$ into the equation tested against a column-centred $s$ gives $T(v,s)-\lambda\langle v,s\rangle=-\sum_jF_jB_j(s)/A_j$, where $T$ is the vertical energy plus the cut variance forms $T_j(v,v)=\sum_{e\text{ crossing }j}w_e(dv_e-\overline{dv}_j)^2$, $\overline{dv}_j=B_j(v)/A_j$. The $M$ same-row edges across a cut have $\sum_idv_e=0$, so their unweighted squared deviations from $\overline{dv}_j$ sum to $\sum_i(dv_e)^2+M\overline{dv}_j^{\,2}$; adding back the diagonal means, $T$ controls the full transverse gradient energy with a uniform constant, and column Poincar\'e gives $\|s\|_2^2\le CM^2T(s,s)$. Fix $\eta_j=\exp(-\alpha_0|j-j_0|/M)$ and test with $s=\eta^2v$. The matrix of $T$ is block tridiagonal by column, with adjacent blocks bounded independently of $M$ (for the rank-one variance term this uses numerator vectors of norm $O(\sqrt M)$ and $A_j\asymp M$). The identity $T(\eta v,\eta v)-T(v,\eta^2v)=-\frac12\sum_{j,\ell}(\eta_j-\eta_\ell)^2\langle v_j,T_{j\ell}v_\ell\rangle$ bounds the commutator by $C\alpha_0^2M^{-2}\|\eta v\|_2^2$, which is absorbed by column Poincar\'e for small $\alpha_0$; $\lambda\|\eta v\|^2$ is absorbed because $\lambda M^2=o(1)$. The right side is at most $C(\sum_j\eta_j^2F_j^2/M)^{1/2}(T(\eta v,\eta v)+\alpha_0^2M^{-2}\|\eta v\|_2^2)^{1/2}$, using $d(\eta^2v)_e=\eta_jd(\eta v)_e+(\eta_{j+1}-\eta_j)\eta_{j+1}v_y$ and $|B_j(s)|^2\le A_j\sum_ew_e|ds_e|^2$. Hence $T(\eta v,\eta v)\le C\sum_j\eta_j^2F_j^2/M$. Reconstructing the means with the flux formula, whose contribution on cut $j$ is at most $C[F_j^2/M+\sum_e|dv_e|^2]$, gives~\eqref{eq:localize}.
\end{proof}

\begin{proposition}[Width-scale limits \tP]\label{prop:thinlimits}
Let $v_n$ be vertices and $j_0$ their columns.
\begin{enumerate}
\item If $d_{j_0}/M\to\infty$, put $B=F_{j_0}$ (a neighbouring cut nearest the centre) and $G=(g-a_{j_0})/B$. After translation by $j_0$ and scaling by $1/M$, the affine interpolants of $G$ converge locally strongly in $L^2$ and weakly in $H^1$ on the strip $\{0\le y\le\sqrt3/2\}$ to the affine function $\frac23t+C$.
\item If $d_{j_0}/M$ stays bounded, say near the left end, put $B=\lambda M^2$ and $G=(g-a_0)/B$. Then $G$ converges in the same sense to the unique, up to constants, polynomial-growth solution $G_\infty$ of $-\Delta G_\infty=\frac23a(0)<0$ on the slanted semi-strip $\{0\le y\le\sqrt3/2,\ t\ge-y/\sqrt3\}$ with Neumann conditions on its three sides. Its directional derivatives along increasing $j$ and decreasing $i$ are strictly positive in the interior and on the open sides, it is quadratic to leading order at the acute cap corner with harmonic excess of degree three, and its $r^{3/2}\cos(3\vartheta/2)$ coefficient at the obtuse cap corner is nonzero.
\end{enumerate}
\end{proposition}
\begin{proof}
By~\eqref{eq:localize} and the flux bounds, the local energy of $g/B$ on windows of width-scale size is bounded polynomially in the displacement, column Poincar\'e controls the local transverse $L^2$ norm, and $|a_j-a_{j_0}|^2\le(|j-j_0|/M)\sum_{e\text{ between }j,j_0}|dg_e|^2$. So affine interpolants of $G$, scaled by $1/M$, are bounded in $H^1$ on each fixed window. The width-scaled equilateral grid satisfies the affine-cell identity $\sqrt3\int\nabla I_MU\cdot\nabla I_MZ=\sum_{\text{interior}}dU_edZ_e+\frac12\sum_{\text{boundary}}dU_edZ_e$; the boundary discrepancy against smooth tests is $O(M^{-1/2})$, the weight discrepancy $O(\delta_n)$, the mass limit is $M^{-2}\sum=(2/\sqrt3)\int+o(1)$, and the boundary load is $o(1)$ by a one-dimensional trace estimate. After identifying each window with its limiting polygon by affine maps tending to the identity, Rellich gives local strong $L^2$ compactness up to the true boundaries. The additive constant is fixed by the zero mean on the reference column: the line integral of its piecewise-linear trace differs from the nodal mean by the two endpoint corrections of order $O(M^{-1/2})$. Indeed the trace inequality bounds the squared $L^2$ trace on this fixed-length segment, which by the one-dimensional element mass bound controls $M^{-1}\sum_i G_{ij}^2$ there. The integral of the trace passes to the weak $H^1$ limit. This also identifies subsequential limits whenever uniqueness modulo constants is used below.

(i) The normalized equation $L_wG=\lambda G+\lambda a_{j_0}/B$ has vanishing scaled source because $\lambda M^2\to0$ and $\lambda M^2|a_{j_0}|/B=O(M/d_{j_0})\to0$ by Proposition~\ref{prop:thinflux}, so local limits are Neumann harmonic on the full strip; transverse cosine expansion and polynomial growth force $G_\infty=At+C$. For the slope, take $z=\chi(q)$ with $q=(j-j_0)/M=t+y/\sqrt3$ and smooth $\chi$ increasing from $0$ to $1$ over a compact interval. Its gradient is compactly supported and its discrete energy pairing with $G$ is $\sum_j(F_j/B)\Delta z_j\to1$, while in the limit $\int_{\R}\partial_tz\,dt=1$ for every $y$, so the pairing is $\sqrt3A\cdot\frac{\sqrt3}2=\frac32A$ and $A=\frac23$.

(ii) Now $F_j/B\to-a(0)s$ when $j/M\to s$, and $|F_j|/B\le C(j+1)/M$, so~\eqref{eq:localize} gives compactness near the cap and polynomial growth. The equation $L_wG=\lambda G+a_0/M^2$ passes to $-\Delta G_\infty=\frac23a(0)$ with Neumann conditions. Two polynomial-growth solutions differ by a harmonic function whose transverse cosine series on $\{t>0\}$ has no growing exponential modes; its constant mode is affine and its linear coefficient vanishes by the weak Neumann equation tested with a function equal to one near the cap and decreasing to zero across a transverse cut; the remaining modes decay exponentially, and testing with cutoffs moving to infinity gives zero energy. Applying the same construction to uniform weights on the same sizes, whose Fiedler vectors are strictly doubly monotone (Theorem~\ref{thm:monotone}) with increasing column means, uniqueness shows that $G_\infty$ inherits nonnegative derivatives along increasing $j$ and decreasing $i$. These derivatives are harmonic, hence strictly positive unless identically zero. If the longitudinal derivative vanished identically, $G_\infty$ would depend only on $y$ and its derivative would vanish on both long sides, incompatible with the nonzero constant source; if the other one vanished, $G_\infty$ would depend on one coordinate, and the Neumann condition on a long side would force its remaining derivative to vanish on an interval, again incompatible. At open sides the tangential derivative is strictly signed by even reflection. At the acute cap corner a radial quadratic is a particular solution and the Neumann harmonic excess starts in degree three. At the obtuse corner, if the $r^{3/2}$ coefficient vanished, the next harmonic degree would be three and the radial quadratic would give the same outward signs on both adjacent rays, contrary to the opposite signs imposed by directed monotonicity.
\end{proof}

\begin{lemma}[Cap corners \tP]\label{lem:cap}
In the setting of Proposition~\ref{prop:thinlimits}(ii), let $q_n=-(\lambda G(o)+a_0/M^2)$ at the acute cap corner $o$ and $X=(G-G(o))/q_n$. Then $q_n\asymp M^{-2}$, $q_n>0$, $L_wX=-1+\lambda X$, $X(o)=0$, and
\[
\|X-\psi^*\|_{\av,R}\le CR^2\bigl((R/M)^{\beta-2}+\delta_n\bigr)
\]
down to a fixed microscopic cutoff, for any fixed $2<\beta<3$.
\end{lemma}
\begin{proof}
On a sector of radius $R$ the crude bound $\|G\|_{\av,R}\le CM/R$ follows from width-scale compactness. The mean excess inequality, Lemma~\ref{lem:decay}(iv) with $1<\beta_0<3$, gives $E_R(G)\le CR/M$ down geometric scales from a fixed fraction of $M$, because the normalized source contribution is at most $C[(R/M)^2+\lambda MR]\le CR/M$. Telescoping the means gives $\|G\|_{\av,R}\le C$ and $\|G-G(o)\|_{\av,R}\le CR/M$; in particular $G(o)=O(1)$ and $q_n\asymp M^{-2}$ with $q_n>0$ since $a_0\to a(0)<0$. The initial excess of $X$ is $O(M^2)$ on a sector of radius comparable with $M$ and its source is bounded on every smaller sector; Lemma~\ref{lem:decay}(i) and telescoping give $\|X\|_{\av,R}\le CR^2$. Finally $L_w(X-\psi^*)=\lambda X+B^*F$ with $|F_e|\le\delta_n|d\psi^*_e|$; iterating the forcing bound $C(\lambda R^4+\delta_nR^2)$ and using $\lambda M^2=O(1)$, the two geometric series give the claim.
\end{proof}

\subsection{Assembly}
Every sequence of rectangles has a subsequence in one of the three shape regimes. We combine their strict ascent and descent estimates using the disk lemma, then pass to coincident vertex heights by stability. This gives one contrast margin for all sizes in Theorem~\ref{thm:B}.

\begin{theorem}[Fixed contrast \tP]\label{thm:fixedcontrast}
There is $c_*>1$ such that for every $m,k\ge2$ and every $w\in[1/c_*,c_*]^E$, $\lambda_1(w)$ is simple. Its suitably signed unit eigenvector $\varphi$ has its unique minimum at $a$ and its unique maximum at $b$. The ordinary lower-star persistence of each of $\varphi$ and $-\varphi$ consists of exactly one essential degree-zero interval, even when coordinates coincide. For almost every $w$ the coordinates are distinct, and the only critical vertex of $\varphi$, respectively of $-\varphi$, is $a$, respectively $b$.
\end{theorem}
\begin{proof}
Take $c_*\le c_{\rm sp}$ (Proposition~\ref{prop:gap}). Suppose no contrast works. It suffices to prove strict ascent and descent at every nonacute vertex and the prescribed strict signs at both acute corners. Indeed a global minimum then has to be $a$ and a global maximum has to be $b$. For an injective vector Lemma~\ref{lem:disk} gives two-sided perfection. A failure produces grids and weights with $\|w-\one\|_\infty\to0$ and a vertex lacking one required strict comparison. The candidate vectors may have ties. Each bounded grid is covered by strict axis monotonicity and continuity at the simple uniform mode (Theorem~\ref{thm:monotone}). After relabelling and extracting a subsequence, either the aspect ratio stays bounded, or the width stays fixed and the length tends to infinity, or the width tends to infinity and its ratio to the length tends to zero. In the first case use the fits in the proof of Theorem~\ref{thm:aspect}. A nonzero planar slope has an opposite pair of neighbour projections at least $\sqrt3|b|/2$ in magnitude, so the error bound in Lemma~\ref{lem:links}(i) gives both a strictly higher and a strictly lower neighbour even if other values tie. The signed tangent in the half-plane gives both comparisons as well. The microscopic obtuse and acute fits preserve the required axis signs. Thus the same contradiction works without injectivity; that hypothesis was used for the full description of the lower link. Theorem~\ref{thm:fixedwidth} settles the second case by strict axis monotonicity. In the third, localize the bad vertex at the width scale. Deep in the strip, Proposition~\ref{prop:thinlimits}(i) gives a nonzero longitudinal affine limit with strict axis derivatives. Within bounded width-scale distance of an end, Proposition~\ref{prop:thinlimits}(ii) gives the unique forced cap model. At regular locations start the plane or half-plane iteration of Proposition~\ref{prop:iteration} at a small fixed fraction $t$ of the width: its relative source is $O(t)$ at radius $tM$ because the slope is of order $M^{-1}$. At an obtuse cap corner use the nonzero $\frac32$-jet and the lattice model $H$; the normalized source is $O(M^{-2})$ and its initial ratio to the corner fit is $O(t^{1/2})$. At an acute cap corner Lemma~\ref{lem:cap} gives the quadratic comparison, so the transfers in the proof of Theorem~\ref{thm:aspect} apply with $M$ in place of $N$. These comparisons reach individual neighbour increments by Lemma~\ref{lem:links}, giving strict ascent and descent away from $a,b$ and strict incident signs at $a,b$ just as in the bounded-aspect case. This contradicts the choice of the vertex. For genericity, the edges with unequal endpoint values contain a spanning tree: repeatedly follow a strictly lower neighbour to $a$. Corollary~\ref{cor:eigenrank} therefore gives the full tangent space $\one^\perp\cap\varphi^\perp$ as the image of the eigenvector differential. At a tie $\varphi_u=\varphi_v$ the nonzero vector $e_u-e_v$ belongs to this tangent space, so the tie equation has nonzero differential. The finitely many coordinate-tie sets are locally smooth hypersurfaces and have measure zero.

For a fixed weight in the box, keep one strict ascent and one strict descent witness at every nonacute vertex, and the incident witnesses at the corners. Their finitely many positive margins persist throughout a neighbourhood of $\varphi$ in the space of vertex functions. Every injective $x$ there is two-sided perfect by Lemma~\ref{lem:disk}. For any $x$ in a smaller such neighbourhood choose injective $x_n\to x$ there. The lower-star filtrations differ by at most $\|x_n-x\|_\infty$ in filtration value, and likewise for their negatives. Bottleneck stability~\cite{EH} passes their one-interval diagrams to the limit, with birth at the corresponding minimum. This includes $x=\varphi$ and allows arbitrary ties.
\end{proof}

\begin{proof}[Proof of Theorem~\ref{thm:B}]
The first part is Theorem~\ref{thm:fixedcontrast}. The upper bound is the certified witness of Table~\ref{tab:witnesses}: on $K_{256,256}$, at contrast $9793/6819$, exactly one oriented axis difference is reversed, the boundary difference $V(249,0)$, and the boundary increments change sign four times; by Corollary~\ref{cor:reversal} the Fiedler vector is not two-sided perfect. The certified inequalities are strict and $\lambda_1$ is simple. Moving the witness a sufficiently small positive distance toward $\one$ preserves all the boundary signs and puts every edge strictly inside the original box. The moved vector of weights and a whole neighbourhood therefore lie in a smaller reciprocal box, where the derivatives in~\eqref{eq:linresp} supply injective Fiedler vectors: all certified horizontal and vertical increments are nonzero, and their edges connect the grid, so the same tangent-space argument as above applies. This gives the strict bound for the infimum threshold.
\end{proof}

\begin{remark}[Random weights]\label{rem:random}
For weights drawn from any law on $[1/c_*,c_*]^E$ that is absolutely continuous with respect to Lebesgue measure, independent or not, the Fiedler vector is two-sided perfect with probability one on every grid. Theorem~\ref{thm:fixedcontrast} gives no numerical lower bound for $c_*-1$.
\end{remark}

\section{A logarithmic lower bound in terms of the shorter side}\label{sec:loglower}
The fixed-contrast argument allows the interior slope to rotate. To keep both axis signs we must bound its total rotation over all scales down to one edge. Counting scales gives a logarithm of the shorter side and matches the upper bound of Section~\ref{sec:twist} on squares.

\begin{theorem}[Lower bound \tP]\label{thm:loglower}
There is $c_0>0$ such that, for every $m,k\ge2$, if
\[
 \max_e|w_e-1|<\frac{c_0}{\log(2+\min(m,k))},
\]
then $\lambda_1(w)$ is simple and its suitably signed eigenvector is strictly doubly monotone. In particular $\cmon(N,N)-1\ge\kappa_1/\log N$ for some $\kappa_1>0$.
\end{theorem}
\begin{proof}
\emph{A plane step with its error retained.} Let the current fit on $V_R$ be $\ell=a+b\cdot(x-x_0)$, $b\ne0$. Put $E=\|u-\ell\|_R$, $F_R=\|f_0+\lambda u\|_R$ for the equation $L_wu=f_0+\lambda u$, and $\delta=\max|w_e-1|$. The exact uniform harmonicity of $\ell$ shows that the residual $u-\ell$ has a divergence source with averaged edge norm $\le C\delta|b|$. Put
\[
 S=E+\nu^{-1}(R^2F_R+C\delta |b|R).
\]
For $S>0$, Lemma~\ref{lem:decay}(ii) applies to $(u-\ell)/S$: its norm is at most one and its scaled source is at most $\nu$. For $S=0$ keep the fit. On $V_{\theta R}$ the new fit satisfies
\[
 E'\le (\theta/4)S,\qquad |a'-a|+R|b'-b|\le C_1 S.
\]
Thus this calculation uses the same fixed shrink factor and discrete cutoff as the local comparison lemmas.

\emph{Summation.} Set $R_j=\theta^jR_{\rm in}$, $e_j=E_j/(|b_j|R_j)$ and $q_j=R_j F_{R_j}/|b_j|$. As long as $e_j+q_j+\delta\le\varepsilon$, with $\varepsilon$ small in terms of the preceding constants,
\[
 e_{j+1}\le\tfrac12 e_j+C(q_j+\delta),\qquad
 \frac{|b_{j+1}-b_j|}{|b_j|}+\frac{|a_{j+1}-a_j|}{|b_j|R_j}
 \le C(e_j+q_j+\delta).
\]
In particular $|b_j|\ge(1-C\varepsilon)^j|b_0|$, and $|b_j|R_j\le[\theta(1+C\varepsilon)]^j|b_0|R_{\rm in}$. Summing the intercept changes bounds $F_{R_j}$ by $|f_0|+C\lambda(|a_0|+|b_0|R_{\rm in})$. Consequently
\[
 q_j\le Q_0\left(\frac{\theta}{1-C\varepsilon}\right)^j,\qquad
 Q_0=\frac{R_{\rm in}}{|b_0|}\bigl[|f_0|+C\lambda(|a_0|+|b_0|R_{\rm in})\bigr].
\]
These estimates close by induction if $e_0+Q_0+\delta$ is sufficiently small: the geometric bound for $q_j$ and the first recurrence keep $e_j+q_j+\delta$ below $\varepsilon$ at the next scale. Summing the two recurrences through $J$ steps gives
\[
 \sum_{j<J}\frac{|b_{j+1}-b_j|}{|b_j|}\le C(e_0+Q_0+J\delta).
\]
The sum of the changes of the unit directions is at most twice this bound. Thus an initial positive margin in both directed axis projections persists down to the microscopic scale if the right side is sufficiently small. On the last patch the pointwise increment error is at most $2|V_{R_J}|^{1/2}E_J$. Its radius is fixed in terms of the cutoff and $\theta$, so the initial tolerances and $\delta$ can be chosen to make this error smaller than half the surviving margin.

\emph{Choice of scale for rectangles.} If the stated uniform constant did not exist, there would be counterexamples with $\delta\log(2+M)\to0$, where $M=\min(m,k)$. Simplicity holds eventually by Proposition~\ref{prop:gap}. Bounded widths are excluded by Theorem~\ref{thm:fixedwidth}. On a subsequence with $M\to\infty$, either the aspect is bounded or $M/\max(m,k)\to0$. In the first case use the macroscopic parallelogram of Theorem~\ref{thm:aspect}. In the second use the strip or the cap of Proposition~\ref{prop:thinlimits}, with macroscopic length unit $M$. In all three limiting models the two oriented derivatives are strictly positive at each regular interior point. On an open side the signed tangent has projections of magnitude at least half its norm on both oriented axes, with the prescribed signs.

The handoffs at a corner use the same direction margin. On annuli the acute quadratic has oriented derivatives bounded below by a positive multiple of the radius, and the derivatives of the leading obtuse mode by a positive multiple of its square root, by Lemmas~\ref{lem:quadratic} and~\ref{lem:obtuse}. The scalar half-plane and obtuse fits preserve the sign of their coefficient. At bounded distance from their true boundaries the terminal comparisons in the proof of Theorem~\ref{thm:aspect} and Lemma~\ref{lem:cap} preserve the actual axis increments. At a transfer to a plane patch they supply an initial slope whose two projections are at least $p|b_0|$ with some $p>0$. For an interior macroscopic limit $p$ may depend on the limiting point; it is then fixed along the selected subsequence.

In these initializations $e_0$ and $Q_0$ can be made arbitrarily small before the plane iteration. At a macroscopic regular point shrink the starting radius as a fraction of the macroscopic unit: the Taylor error tends to zero and the ratio of the scaled source to the slope is of the order of that fraction. At a transfer from the side or an obtuse corner take its preceding scalar-fit tolerance sufficiently small, as in Theorem~\ref{thm:aspect}; its source envelope is preserved on restriction to the smaller patch. For the pinned acute field the extra constant source is $f_0=-1$, the slope at distance $s$ is of order $s$, and a patch of radius $ts$ contributes $O(t)$ to $Q_0$ since $\lambda s^2=O(1)$. The same argument uses the cap normalization in the thin limit. Each possible terminal plane comparison has $R_{\rm in}=O(M)$ along the chosen subsequence and hence $J=O(\log(2+M))$. Now $J\delta\to0$. Choosing the first two errors small relative to $p$ and then taking the index sufficiently large makes every failing axis increment strictly positive, a contradiction. The reciprocal contrast bound follows by taking $\max|w_e-1|\le c-1$ on $[1/c,c]^E$.
\end{proof}

\begin{corollary}[Location and size of the smallest uniform axis increment \tP]\label{cor:sharpaxis}
On the unweighted square $K_{N,N}$ let $\varphi$ have unit Euclidean norm and $D\varphi>0$, and put $\mu_N=\min_e(D\varphi)_e$ over the two axis directions. For every sufficiently large $N$ the minimum is attained precisely on the four axis edges incident with an acute corner, and
\[
 \mu_N=-\tfrac12\lambda_1\varphi(a)\asymp N^{-3}.
\]
In fact $N^3\mu_N\to(3/4)\mu_{\rm cont}|U(a)|$, where $\mu_{\rm cont}$ is the first positive Neumann eigenvalue of the unit-side rhombus and its oriented eigenfunction $U$ has spatial mean square one. The centred perturbation radius $\varepsilon_0$ of Theorem~\ref{thm:radius} is of order $N^{-4}$ on squares.
\end{corollary}
\begin{proof}
Put $g=N\varphi$ and $k_N=-\lambda_1g(a)$. By Proposition~\ref{prop:gap} and the corner-value convergence in the proof of Theorem~\ref{thm:profiles}, $k_N\asymp N^{-2}$. The symmetry $(i,j)\mapsto(N-1-j,N-1-i)$ fixes $a$ and interchanges its two neighbours. Simplicity and $g(a)\ne0$ make $g$ invariant under this symmetry. At $a$ the eigen-equation therefore makes both outward increments equal to $k_N/2$. The half-turn interchanges $a,b$ and sends $g$ to $-g$ by simplicity and opposite endpoint signs, so the two corresponding increments at $b$ are equal to the same number.

We record the coefficient bound needed to exclude edges farther away. For unit weights the summation in Theorem~\ref{thm:loglower} works for the scalar half-plane and obtuse models as well as the plane model, with degree $\alpha=1$ or $3/2$. Indeed the model is exactly harmonic. With current fit $a_j+P_j$ of coefficient $b_j$ and $F_j=\|f_0+\lambda u\|_{R_j}$, apply Lemma~\ref{lem:decay}(ii) or (iii) to its residual divided by $S_j=E_j+\nu^{-1}R_j^2F_j$. The new error is at most $\theta^\alpha S_j/4$, and the coefficient change is bounded by $C S_j/R_j^\alpha$. Set $e_j=E_j/(|b_j|R_j^\alpha)$ and $q_j=R_j^{2-\alpha}F_j/|b_j|$. In the small-tolerance regime the same recursion gives $e_{j+1}\le e_j/2+Cq_j$, and $q_j\le Q_0[\theta^{2-\alpha}/(1-C\varepsilon)]^j$, now with
\[
 Q_0=R_{\rm in}^{2-\alpha}
 \bigl[|f_0|+C\lambda(|a_0|+|b_0|R_{\rm in}^\alpha)\bigr]/|b_0|.
\]
Thus $\sum_j |b_{j+1}-b_j|/|b_j|\le C(e_0+Q_0)$. With the initial tolerances chosen small, every later coefficient has magnitude between $|b_0|/2$ and $2|b_0|$. In the plane the direction also retains its initial positive projection margin. On a fixed terminal patch the relative pointwise error can be made arbitrarily small by the RMS-to-point bound in the proof of Theorem~\ref{thm:loglower}. These bounds hold through a change of patch type by starting the preceding iteration with the smaller tolerances of the transfers in Theorem~\ref{thm:aspect}.

Suppose a sequence of nonincident edges has increment for $g$ at most $k_N/2$, and pass to a subsequence with a macroscopic limit. At an interior point or on an open side the initial continuum slope has magnitude comparable with $N^{-1}$ in lattice coordinates and positive projections in both oriented directions. The preceding coefficient bound, with the side-to-plane transfer if necessary, gives a terminal increment at least $c N^{-1}$. Here and below the positive comparison constants may depend on the fixed subsequence limit, but are independent of $N$ on that subsequence.

At an obtuse macroscopic corner the nonzero coefficient of the $H$ fit starts at size comparable with $N^{-3/2}$ by Lemma~\ref{lem:cornerexp} and retains that size. If the lattice distance $s$ from the corner stays bounded, the strict axis increments of $H$ on a fixed patch give a terminal increment at least $c N^{-3/2}$. If $s\to\infty$, the sector-to-flat transfer at radius comparable with $s$ starts with slope of size at least $c N^{-3/2}\sqrt{s}$ in both oriented projections by Lemma~\ref{lem:obtuse}. The scalar and plane coefficient bounds retain this lower bound up to a constant factor.

At an acute macroscopic corner orient the pinned field there as $X=(g-g(a))/k_N$, using the half-turn at $b$. If $s\to\infty$, then $s/N\to0$ and~\eqref{eq:finiteexcess} with $\delta=0$ gives an $o(s^2)$ error modulo constants on a sector of radius comparable with $s$. The tangent or plane fit on a patch of radius $ts$ inherits both projections of order $s$ from $\psi^*$, with arbitrarily small relative error by first fixing $t$ small and then increasing $N$. Here $f_0=-1$, $|a_0|=O(s^2)$ by the pinned bound, and $Q_0=O(t)$ since $\lambda s^2=O(1)$. The resulting terminal increment for $g$ is at least $c k_N s$. In all cases treated so far the lower bound divided by $k_N$ tends to infinity.

It remains that $s$ stays bounded at an acute corner. On a further subsequence the local edge is fixed, and Theorem~\ref{thm:profiles} gives convergence of its increment in $X$ to the corresponding positive increment in $\psi^*$. These increments are $(2p+q+3)/6$ and $(p+2q+3)/6$ on edges starting at $(p,q)$ and oriented away from the corner in the respective axis direction. Every nonincident edge has increment at least $2/3$, strictly larger than $1/2$. This final contradiction proves eventual exact location and the formula for $\mu_N$ after dividing by $N$. Since $N^2\lambda_1\to(3/2)\mu_{\rm cont}$ and $g(a)\to U(a)$, the stated limit follows. Finally $\gamma\asymp N^{-2}$ and $2\lambda_1\le B^2\le12\lambda_1$ give $B\asymp N^{-1}$. Substitution in the two terms defining $\varepsilon_0$ gives orders $N^{-2}$ and $N^{-4}$ respectively.
\end{proof}

\begin{proof}[Proof of Theorem~\ref{thm:C}]
(i) is Theorem~\ref{thm:spiral}; (ii) combines Theorems~\ref{thm:logupper} and~\ref{thm:loglower}; (iii) is Theorem~\ref{thm:K22}.
\end{proof}

\section{Small grids and exact certificates}\label{sec:certificates}
Theorems~\ref{thm:B} and~\ref{thm:C} give uniform or asymptotic bounds. We now compute the thresholds exactly on the smallest square and give finite witnesses on larger grids. Each certified failure supplies an upper bound at its stated size.

\subsection{The $2\times2$ grid}
The four-vertex grid permits a complete analysis at the first loss of strict monotonicity. Treating the endpoint weights as well as nearby failures explains why both thresholds in Theorem~\ref{thm:C} have the same infimum here.

\begin{theorem}[\tP]\label{thm:K22}
$\cmon(2,2)=\cpbs(2,2)=\sqrt3$. At the endpoint, normalize the weights to $[1,3]$. Up to symmetries, the only exceptions to simplicity and strict axis monotonicity are
\[
 (w_{AX},w_{AY},w_{BX},w_{BY},w_{XY})=(\alpha,3,1,3,1),\qquad 1\le\alpha\le3,
\]
where $A,B$ are the acute vertices and $X,Y$ are the obtuse vertices. For $\alpha=1$ the Fiedler eigenvalue is double. For $1<\alpha\le3$ it is simple and the Fiedler vector ties at $A,X$.
\end{theorem}
\begin{proof}
Scale the weights to $[1,R]$ with $R=c^2$. Call $A,B$ the two acute vertices (degree two) and $X,Y$ the obtuse ones, and let $\alpha,\beta,\gamma,\delta,e$ be the weights of $AX,AY,BX,BY,XY$.

\emph{Lower bound.} Suppose some eigenvector is weakly doubly monotone, nonconstant, with a vanishing axis difference. By symmetry and sign reversal we may shift and scale it to $f(A)=f(X)=0$, $f(B)=1$, $f(Y)=t\in[0,1]$, so that $Lf=\lambda(f-\frac{1+t}4\one)$. The equations at $A$ and $X$ give $\lambda=4\beta t/(1+t)$ and $(\beta-e)t=\gamma$, so $t>0$. The equation at $B$ reads $\delta(1-t)=t\bigl(2\beta(1-t)/(1+t)+e\bigr)$; it excludes $t=1$ and gives
\[
\delta=\frac{2\beta t}{1+t}+\frac{et}{1-t}\ge2+\frac t{1-t},\qquad\beta=e+\frac\gamma t\ge1+\frac1t.
\]
Hence $\delta\ge3$ if $t\ge\frac12$ and $\beta>3$ if $t<\frac12$: some weight is at least three. So for $R<3$ no eigenvector lies on the boundary of the doubly monotone cone. Start at the uniform weights, where $\varphi$ is strictly monotone (Example~\ref{ex:small}), and move along a segment in the box. At a first failure of simple strict monotonicity of the Fiedler vector, either the limit vector is weakly monotone with a tie, which is impossible, or the eigenvalue becomes multiple, and then a path in the unit sphere of the eigenspace from the limiting strict vector to its negative meets the boundary of the cone, again impossible. Thus for $c<\sqrt3$ every Fiedler vector is simple and strictly monotone, and two-sided perfect when injective (Theorem~\ref{thm:reduction}).

\emph{Endpoint.} Approach any weights in $[1,3]$ by weights in $[1,R]$ with $R<3$. Compactness gives a weakly monotone unit Fiedler vector. If strict monotonicity or simplicity fails, the cone argument above produces a nonconstant vector on the cone boundary. The two displayed inequalities now force $t=1/2$, $\beta=\delta=3$ and $e=\gamma=1$. Conversely, at $\alpha=1$ the spectrum is $0,4,4,10$ by the diagonalization below at $R=3$. Increasing $\alpha$ adds $(\alpha-1)(e_A-e_X)(e_A-e_X)^\top$. The vector $(-3,-3,5,1)$ in the order $(A,X,B,Y)$ has eigenvalue four throughout, and the independent eigenvector $e_A-e_B$ at $\alpha=1$ has nonzero $AX$ difference. On $\one^\perp$, the quadratic form of $L-4I$ at $\alpha=1$ is positive semidefinite. For $\alpha>1$ its kernel after the update is precisely the intersection of its old kernel with $(e_A-e_X)^\perp$, which is one-dimensional.

\emph{Upper bound.} Let $R>3$. Put weight one on the three edges at the obtuse vertex $D$ and weight $R$ on the two edges joining the other obtuse vertex $E$ to the acute vertices $P,Q$. In the order $(D,P,Q,E)$ the eigenvalues are $4$, $R+1$, $1+3R$ with eigenvectors $(3,-1,-1,-1)$, $(0,1,-1,0)$, $(0,-1,-1,2)$, so $\lambda_1=4$ is simple. Increase the bridge $DE$ slightly: by~\eqref{eq:linresp} the first variation of the Fiedler vector along $(0,-1,-1,2)$ is positive, since the bridge differences of the two vectors have opposite signs and $4-(1+3R)<0$. The perturbed vector has $f_D>f_E>f_P=f_Q$. A further small change of the weight of $DP$ splits $f_P$ and $f_Q$ through its nonzero projection on $(0,1,-1,0)$. Now $P$ and $Q$ are both strict graph-local minima, so the vector is neither doubly monotone nor two-sided perfect (Lemma~\ref{lem:disk}). All inequalities persist when the weights are moved slightly into the open box, which gives an open set of failures for every $R>3$.
\end{proof}

\noindent For $c=2$ the explicit weights $h_{0,0}=v_{0,0}=d_{0,0}=1/c$, $h_{1,0}=v_{0,1}=c$ give $\varphi=(-3,1,1,1)$ in the order $(0,0),(0,1),(1,0),(1,1)$: the minimum moves to the weakly attached obtuse corner.

\subsection{The $3\times3$ grid}
Failure of perfection in the first mode leaves open whether a higher mode is perfect, a distinction that matters for identification in the companion paper. On nine vertices we can test the full spectrum and exhaust two families of binary weights.

\begin{proposition}[\tE]\label{prop:K33}
\leavevmode
\begin{enumerate}
\item $\cpbs(3,3)<1.73753$: with the two levels $q^2,p^2$, $p/q=173753/100000$, there are weights on $K_{3,3}$ for which $\lambda_1$ is simple, $\varphi$ is injective, and $\varphi$ or $-\varphi$ has more than one critical vertex.
\item There are weights on $K_{3,3}$ with values in $\{\frac12,2\}$ for which the spectrum is simple, all eight nonconstant eigenvectors are injective, and none of them is two-sided perfect; these properties persist on an open set of weights meeting $(\frac12,2)^E$.
\item Among all $2^{16}$ masks at levels $\{1,3\}$, the Fiedler eigenvalue is always simple. Exactly $1\,060$ masks have a coordinate tie in the Fiedler vector; on each of the other $64\,476$ masks it is two-sided perfect.
\item At levels $\{1,4\}$, exactly $316$ masks have the properties in item~(ii), after common weight scaling. There are $9$ masks with repeated spectrum and $1\,799$ with simple spectrum but a tie in a nonconstant eigenvector. Of the remaining $63\,412$ masks, $63\,084$ have a perfect Fiedler mode and $328$ have an imperfect Fiedler mode but a perfect higher mode.
\end{enumerate}
\end{proposition}
\noindent Item~(ii) has a consequence for persistence: by the Morse criterion of~\cite{PaperIII}, for generic weights in that open set the lower-star diagrams of $e^{-tL}f$ determine $f$. So the statement ``persistence of a diffused image never determines the image'' fails already at $c=2$ (ratio of largest to smallest weight four) on $K_{3,3}$.

\begin{proof}[Certificate for items (iii) and (iv)]
Transposition and the half-turn preserve the triangulation, weights up to permutation and vertex criticality. For each pair of levels the verifier checks one representative from each of the $16\,704$ orbits and counts it with its orbit size. It computes $P(t)=\det(tI-L)/t$ and $A(t)=\operatorname{adj}(tI-L)$ over the integers. Disjoint rational brackets straddling sign changes of the squarefree part of $P$ exhaust its degree. The gcd with $P'$ detects multiplicities. For each simple mode a rational residual bound certifies the proposed coordinate order. If a comparison is unresolved, set $d=e_u-e_v$. At a simple root $\lambda$, $d^\top A(\lambda)d$ is $\chi'(\lambda)(\varphi_u-\varphi_v)^2$ for $\chi(t)=\det(tI-L)$ and a unit eigenvector. A gcd with the squarefree part, followed by a sign test in the isolating bracket, certifies an exact tie. Any unresolved comparison aborts the count. The code tests the lower links for both orders and uses all eight nonconstant modes for item~(iv).
\end{proof}

\subsection{Certified failures on large grids}
To bound the monotonicity threshold it suffices to reverse one axis increment. For perfection we also certify a boundary pattern that forces an extra extremum by Section~\ref{sec:setting}. This gives a finite upper bound on the universal margin of Theorem~\ref{thm:B}.

For each row of Table~\ref{tab:witnesses} the certificate reads two-level weights found by an optimizer and proves in rational arithmetic: (1) an exact $LDL^\top$ inertia count, or Lemma~\ref{lem:approxinertia} for $N\ge64$, showing that exactly two eigenvalues lie below a rational $\beta$, so $\lambda_1$ is simple and $\lambda_2\ge\beta$; (2) for a rational vector $x$ with Rayleigh quotient $\mu\in(0,\beta)$ and residual $r=Lx-\mu x$, the bound $\sin\angle(x,\varphi)\le\|r\|/(\delta\|x\|)$ with $\delta=\min(\mu,\beta-\mu)$, hence $|(\varphi_p-\varphi_q)-(x_p-x_q)/\|x\||\le2\|r\|/(\delta\|x\|)$ for the unit $\varphi$ of the right sign; (3) the signs of all $2N(N-1)$ oriented axis differences. The four strictly alternating boundary signs persist under small weight changes because the eigenvalue is simple. Moving each weight slightly towards one reduces the contrast and preserves these signs. Arbitrarily close weights with injective Fiedler vector exist by genericity~\cite{PinedaFiedler}; Corollary~\ref{cor:reversal} then gives failure of two-sided perfection. This proves the strict threshold bound without requiring a test of all pairs of coordinates of the original witness.

\begin{table}[ht]
\centering
\small
\begin{tabular}{rllrll}
\toprule
$N$ & contrast $c$ & levels & signs $(+,-)$ & reversed & fails \\
\midrule
8 & $3/2$ & $\{4,9\}$ & $(111,1)$ & $V(1,4)$ & monotonicity\\
16 & $11/8$ & $\{64,121\}$ & $(479,1)$ & $H(7,1)$ & monotonicity\\
24 & $33/25$ & $\{625,1089\}$ & $(1103,1)$ & $H(12,2)$ & monotonicity\\
32 & $13/10$ & $\{100,169\}$ & $(1983,1)$ & $H(15,3)$ & monotonicity\\
64 & $5/4$ & $\{16,25\}$ & $(8063,1)$ & $H(29,3)$ & monotonicity\\
128 & $11/9$ & $\{81,121\}$ & $(32511,1)$ & $H(61,3)$ & monotonicity\\
\midrule
16 & $8/5$ & $\{25,64\}$ & $(479,1)$ & $V(13,0)$ & perfection\\
64 & $40/27$ & $\{729,1600\}$ & $(8063,1)$ & $V(59,0)$ & perfection\\
128 & $35/24$ & $\{576,1225\}$ & $(32511,1)$ & $V(122,0)$ & perfection\\
256 & $36/25$ & $\{625,1296\}$ & $(130559,1)$ & $V(249,0)$ & perfection\\
256 & $9793/6819$ & $\{6819^2,9793^2\}$ & $(130559,1)$ & $V(249,0)$ & perfection\\
\bottomrule
\end{tabular}
\caption{\tE\ Two-level weights in $\{1/c,c\}$ (scaled to integers), with the eigenvector oriented so that $\varphi(b)>\varphi(a)$, on $K_{N,N}$. In every row exactly two eigenvalues lie below the certified cutoff, all $2N(N-1)$ oriented axis differences are sign-certified, and exactly one has the minority sign. In the monotonicity rows the boundary increments change sign twice; in the perfection rows they change sign four times. The last row, with $1.43613\ldots$, is the reweighting of the $36/25$ witness used in Theorem~\ref{thm:B}; its unit-eigenvector error bound is $1.3\cdot10^{-15}$.}
\label{tab:witnesses}
\end{table}

\begin{proposition}[Two-sided perfect second eigenvectors \tP]\label{prop:secondmode}
On $K_{N,N}$ let both axis weights be one and the diagonal weight a small constant $d_0>0$. Then $\lambda_2$ is simple and its eigenvector is strictly increasing in both $i$ and $j$; in particular it is two-sided perfect, with critical vertices $(0,0)$ and $(N-1,N-1)$, on an open set of weights.
\end{proposition}
\begin{proof}
At $d_0=0$ the first positive eigenvalue of the Cartesian product is double, spanned by $g(i)$ and $g(j)$ for the first path mode $g$. The diagonal-edge Laplacian compresses on this space to a matrix with equal diagonal entries and positive off-diagonal entry $N^{-1}(\sum_i[g(i+1)-g(i)])^2$. First-order splitting makes the difference $g(j)-g(i)$ the Fiedler mode and the sum $g(i)+g(j)$ the next one. The sum has strictly increasing differences in both variables, which persist for small $d_0>0$ together with the simplicity of $\lambda_2$; Theorem~\ref{thm:reduction} (second pattern applied to the negative eigenvector) and genericity give perfection on an open set.
\end{proof}

\section{Numerical observations}\label{sec:numerics}
The exact witnesses above give upper bounds at particular sizes. The double-precision searches \tN\ below ask where failures occur and how their contrast changes with size. They also measure the relative influence of nearby and distant conductances on a corner increment.

\subsection{Thresholds}
The logarithmic order in Theorem~\ref{thm:C} still leaves its leading constant open. We compare it with the contrasts reached by two numerical searches and track the perfection threshold separately. Each successful trial supplies a candidate upper bound.

Upper bounds for $\cmon$ and $\cpbs$ were produced by a bang-bang descent: by~\eqref{eq:linresp} the derivative of a chosen difference with respect to each weight is explicit, each weight is moved to the end of $[1/c,c]$ that decreases it, and this is iterated with bisection on $c$; two independent optimizers (iterated bang-bang and Frank--Wolfe on log-weights) agree to $0.002$. For $N=2,3,4,5,8,12,16,24,32$, respectively, the monotonicity trial contrasts rounded to nearest are $1.732,1.738,1.703,1.624,1.491,1.406,1.364,1.312,1.285$. The corresponding perfection trial contrasts for $N=3,4,5,8,12$ are $1.738,1.731,1.716,1.646,1.598$. For the tested squares from $N=8$ to $32$, the trial contrasts $c_{\rm trial}$ give $(c_{\rm trial}-1)\log N\in[0.98,1.03]$; the first difference to change sign is horizontal, one to three rows inside the side $j=0$, near its midpoint, and the optimizing weights form a pattern at the scale of the whole grid. Here $D_t=(D\varphi)_t$ is the oriented increment on axis edge $t$. The first-order ratio $\max_tR_t$, $R_t=\sum_ew_e|\partial D_t/\partial w_e|/D_t$, grows like $1.45\log N$ (from $3.56$ at $N=8$ to $7.39$ at $N=128$), and the nonlinear threshold is about $1.4$ times the first-order one. This is the logarithmic law of Theorem~\ref{thm:C}(ii), whose constant remains open.

\subsection{Where the numerical attacks lose perfection}
A reversal at an interior point of a boundary side can produce an extra local extremum. We compare targets near the acute corner with targets near the midpoint to see which locations yield the smallest observed failure contrasts.

By Corollary~\ref{cor:reversal}, one reversed boundary difference away from $a,b$ destroys perfection. Table~\ref{tab:boundary} gives the smallest contrast found that reverses the boundary difference at distance $d$ from the acute corner. The weakest positions are two to six steps from $a$; in the middle of a side the thresholds level off near $1.55$ ($1.612,1.595,1.576,1.567,1.560,1.555,1.551$ for $N=12,16,24,32,48,64,96$). The best thresholds for $N=16,32,64,128,256$ are $1.5711,1.5145,1.4793,1.4539,1.4375$; their decrements per doubling shrink by factors $0.62,0.72,0.65$, and $(c-1)\log N$ grows steadily. These data are consistent with Theorem~\ref{thm:B} and suggest a sharp constant near $1.4$; they cannot certify it.

\begin{table}[ht]
\centering
\small
\begin{tabular}{rcccccccc}
\toprule
$N$ & $d=1$ & $2$ & $3$ & $4$ & $6$ & $10$ & $17$ & $(c_{\rm best}-1)\log N$\\
\midrule
16 & 1.630 & 1.571 & 1.577 & 1.597 & 1.635 & 1.700 & -- & 1.58\\
32 & 1.598 & 1.526 & 1.514 & 1.520 & 1.542 & 1.595 & 1.669 & 1.78\\
64 & 1.581 & 1.501 & 1.481 & 1.479 & 1.485 & 1.512 & 1.563 & 1.99\\
128 & 1.571 & 1.485 & 1.464 & 1.456 & 1.454 & 1.464 & 1.491 & 2.20\\
\bottomrule
\end{tabular}
\caption{\tN\ Smallest contrast found that reverses the boundary difference at distance $d$ from the acute corner on $K_{N,N}$. Each reversal with $d\ge2$ destroys perfection (Corollary~\ref{cor:reversal}(i); $d=1$ is case~(iii)). At the best $d$ the failure was confirmed: a second local minimum appears at distance $d$ or $d+1$ from $a$, with a boundary saddle between the two.}
\label{tab:boundary}
\end{table}

\subsection{Sensitivity by scales}
The boundary searches concentrate near an acute corner. To see which weights influence the vulnerable edge there, we group the derivatives by distance and remove the common corner amplitude. A midpoint edge gives a comparison with the flat-side geometry.

Split the first-order sensitivities~\eqref{eq:linresp} at uniform weights into dyadic annuli. For the corner target $V(N-5,0)$, normalized by $\kappa=\lambda_1|\varphi(a)|$ (a distant perturbation that merely rescales $\kappa$ cannot reverse a difference next to $a$), the annular sums beyond distance $8$ halve from one annulus to the next, and the totals $3.401,3.482,3.522$ for $N=64,128,256$ converge to about $3.56$. For a mid-side target every annulus between distance $8$ and $N$ contributes between $0.5$ and $0.85$, and the total grows by about one per doubling of $N$. Table~\ref{tab:annuli} shows the data. This is the scale-by-scale form of the dichotomy proved in Theorems~\ref{thm:B} and~\ref{thm:C}: a perturbation of relative size $\delta$ at distance $D$ from $a$ changes the coefficient of $r^3\cos3\vartheta$ by $O(\delta\kappa/D)$ and a difference at distance $d\ll D$ by the fraction $O(\delta d/D)$ of its size, so the annuli sum to $O(\delta)$; where the gradient is carried by a degree-one harmonic, every annulus contributes $O(\delta)$ and the total is $O(\delta\log N)$. For weights constant on each edge type $(h,v,d)$, $L$ is up to boundary terms the stiffness matrix of a lattice of congruent triangles with $\cot\alpha_h:\cot\alpha_v:\cot\alpha_d=h:v:d$, and the angle at $a$ is $\alpha_d<90^\circ$; for $(h,v,d)=(c,c,1/c)$, $\tan^2(\alpha_d/2)=c^2/(c^2+2)$, so $\alpha_d=71.0^\circ$ at $c=1.44$ and the decay exponent $\pi/\alpha_d-2$ is $0.53$ instead of $1$. Restricting the free weights to distance $D$ from $a$, the thresholds for $N=64$ and $N=128$ coincide to the resolution $0.006$ (for $d=4$: $1.988,1.643,1.534$ for $D=8,16,32$), while weights free only outside radius $D$ need contrasts $1.676,2.146,3.262$ for $D=4,8,16$.

\begin{table}[ht]
\centering
\small
\begin{tabular}{lcccccc}
\toprule
& \multicolumn{3}{c}{corner: $V(N-5,0)/\kappa$} & \multicolumn{3}{c}{mid-side: $H(N/2,3)$}\\
annulus & $N=64$ & $128$ & $256$ & $64$ & $128$ & $256$\\
\midrule
$[0,2)$ & 0.046 & 0.045 & 0.045 & 2.701 & 3.000 & 3.079\\
$[2,4)$ & 1.287 & 1.287 & 1.287 & 1.024 & 1.036 & 1.160\\
$[4,8)$ & 1.181 & 1.184 & 1.185 & 0.711 & 0.793 & 0.820\\
$[8,16)$ & 0.508 & 0.514 & 0.515 & 0.503 & 0.553 & 0.592\\
$[16,32)$ & 0.249 & 0.261 & 0.264 & 0.592 & 0.510 & 0.536\\
$[32,64)$ & 0.105 & 0.125 & 0.130 & 0.777 & 0.628 & 0.545\\
$[64,128)$ & 0.024 & 0.053 & 0.063 & 0.033 & 0.813 & 0.660\\
$[128,256)$ & & 0.012 & 0.027 & & 0.047 & 0.832\\
$[256,512)$ & & & 0.006 & & & 0.055\\
\midrule
total & 3.401 & 3.482 & 3.522 & 6.340 & 7.380 & 8.280\\
\bottomrule
\end{tabular}
\caption{\tN\ First-order sensitivity at uniform weights by dyadic annuli (lattice units), centred at $a$ for the corner target and at the target for the mid-side target.}
\label{tab:annuli}
\end{table}

\subsection{Spirals}
Section~\ref{sec:spiral} predicts rotation near the centre of the conductivity. We compare the predicted angle with the one measured on finite grids and identify when that rotation is large enough to reverse a lattice increment.

Table~\ref{tab:spiral} compares the measured rotation of the gradient of $\varphi$ for spiral weights centred at the centre of $K_{N,N}$ ($\rho=0.3N$ lattice units, $\chi$ decreasing linearly to zero at $1.25\rho$) with the continuum value $b\log(0.875\rho/1.75)$ of Proposition~\ref{prop:spiraleig}; they agree within $1.5^\circ$, and monotonicity fails next to $x_0$ once the rotation exceeds about $50^\circ$. The convergence of Proposition~\ref{prop:spiralconv} is visible: $\mu_h=6.119,6.626,6.888,7.021,7.088,7.122$ for $b=0$ and $N=16,\dots,512$, with increments halving at each doubling. Spiral weights with $b=0.4$ (contrast $3$) reverse $16$ differences on $K_{128,128}$ and $62$ on $K_{256,256}$, yet in every run the boundary increments change sign exactly twice and $\varphi$ remains two-sided perfect; centred at a side midpoint or at an acute corner they reverse no difference. In a sector $\{0<\vartheta<\omega\}$ with the conormal condition the separable solutions of $\operatorname{div}((I+bS)\nabla u)=0$ are $r^\lambda e^{-b\lambda\vartheta}\cos(\lambda\sqrt{1-b^2}\vartheta)$ with $\lambda=n\pi/(\omega\sqrt{1-b^2})$, all real, so the rotation mechanism is unavailable at boundary points and corners, where Lemma~\ref{lem:unimodal} locates the cheapest failures of perfection.

\begin{table}[ht]
\centering
\small
\begin{tabular}{rcccccc}
\toprule
$N$ & $b$ & contrast & measured rotation & $b\log(0.875\rho/1.75)$ & reversed\\
\midrule
64 & 0.30 & 1.999 & $40.2^\circ$ & $38.9^\circ$ & 0\\
64 & 0.35 & 2.379 & $46.8^\circ$ & $45.4^\circ$ & 2\\
128 & 0.25 & 1.732 & $43.4^\circ$ & $42.3^\circ$ & 0\\
128 & 0.30 & 2.000 & $51.9^\circ$ & $50.8^\circ$ & 2\\
256 & 0.20 & 1.528 & $42.7^\circ$ & $41.8^\circ$ & 0\\
256 & 0.25 & 1.732 & $53.2^\circ$ & $52.3^\circ$ & 2\\
\bottomrule
\end{tabular}
\caption{\tN\ Spiral weights centred at the centre of $K_{N,N}$; the contrast is the analytic upper bound $\sqrt{(1+2b)/(1-2b)}$. The reversed differences are the edges nearest to $x_0$.}
\label{tab:spiral}
\end{table}

\subsection{Interior critical vertices}
On the boundary a single reversal can create an extremum. The cyclic interior link requires at least two reversed differences, so paired-edge searches test a different possible source of failure of two-sided perfection.

By Corollary~\ref{cor:reversal} an interior critical vertex needs at least two reversed differences. Attacking such pairs at eight interior positions on $K_{16,16}$ and $K_{24,24}$, in $12$ of $32$ cases no double reversal was found for $c\le3$ (none at the centre); in the other $20$ the smallest contrast is $2.07$ for $N=16$ and $1.88$ for $N=24$, against $1.57$ and $1.54$ at the corner, and in $8$ of them the Fiedler vector is still two-sided perfect.

\section{The continuous picture, related work and open problems}\label{sec:discussion}
The two contrast thresholds answer different questions about the same heat mode. We relate their separation to the geometry of the continuum model, explain its consequence for recovering a diffusing image, and identify the constants and grid families still outside the results.

\subsection{Parallelograms and lip domains}
The choice of three directional conductances determines a natural Euclidean embedding. Identifying the corresponding parallelogram explains exactly how the uniform and direction-dependent cases compare with the continuum lip-domain results in the introduction.

Map $(i,j)\mapsto i\alpha+j\beta$ for general $\alpha,\beta\in\R^2$. At interior vertices, type-dependent weights $(v,h,d)$ give a multiple of the stencil of the linear finite-element (cotangent) Laplacian of this triangulation exactly when $v,h,d$ are proportional to the cotangents of the angles opposite to the edges $\alpha,\beta,\alpha+\beta$; all three are positive iff the triangle is acute, and every positive triple arises up to a common factor. For $h=v=d$ the triangle is equilateral and the index rectangle becomes the $60^\circ/120^\circ$ parallelogram, with the discrete extrema at the acute corners. A parallelogram with acute angle $\theta$ is a lip domain: with the bisector of the acute angle horizontal, its sides have slopes $\pm\tan(\theta/2)\in[-1,1]$. Atar and Burdzy prove that in every lip domain other than a square the second Neumann eigenvalue is simple and the eigenfunction attains its extrema at the leftmost and rightmost points~\cite{AtarBurdzy}; Rohleder's analytic proof gives strict monotonicity along $e_1\pm e_2$~\cite{Rohleder}, a cone containing the side directions $\beta$ and $-\alpha$. Corollary~\ref{cor:families}(ii) is the lattice counterpart for every acute lattice triangle. The proofs are parallel: synchronous couplings of reflected Brownian motions~\cite{BanuelosBurdzy,Atar,AtarBurdzy} show that the Neumann semigroup preserves a cone of monotone functions, and here the invariant cone is $\cC$, the coupling is replaced by the Metzler matrix $M$ acting on $Df$, and Perron--Frobenius gives strictness and simplicity at once.

\subsection{Why monotonicity and perfection separate}
A rotation can reverse one coordinate increment while leaving both higher and lower neighbours at each interior vertex. The disk test additionally requires the correct behaviour on the boundary. These two facts reconcile the different thresholds in Theorems~\ref{thm:B} and~\ref{thm:C}.

A rotating coefficient field turns the gradient by an angle proportional to $\log(R_2/R_1)$ across scales, which costs a contrast $1+O(1/\log N)$ to reach any fixed angle (Theorems~\ref{thm:spiral} and~\ref{thm:logupper}). Turning does not create critical vertices (Lemma~\ref{lem:links}(i)). At flat boundary points the degree-one Neumann mode is tangential and can be rescaled but not rotated, and at the acute corners the eigenvector is the quadratic Poisson response $\kappa\psi^*$ with harmonic excess of degree three (Lemma~\ref{lem:quadratic}, Corollary~\ref{cor:corneridentity}), so perturbations decay from scale to scale. This is why Theorem~\ref{thm:B} holds with one contrast for all sizes.

\subsection{Consequences for persistence}
For each sign of the perfect mode, ordinary persistence records a single corner birth. If the heat trajectory also preserves such an order, the observer sees just the evolution of that corner value. This is the link between the fixed-contrast theorem and twin images.

By Theorem~\ref{thm:B} and~\cite{PaperIII}, for every image size and for almost every conductance field in $[1/c_*,c_*]^E$, the lower-star persistence diagrams of the heat trajectory on the Freudenthal image grid do not determine the initial image: there is an open cone of images with exact, inequivalent persistence twins, and every image off the Fiedler hyperplane shares its late-time diagrams with exactly one other image. Here the Fiedler hyperplane consists of the initial signals orthogonal to the first nonconstant mode. Proposition~\ref{prop:K33}(ii) shows that larger contrasts can restore identification.

The diagonals matter for this application. With uniform four-neighbour diffusion on an $m\times k$ rectangle, $m>k$, the first mode is proportional to $\cos(\pi(i+1/2)/m)$ at $(i,j)$ and is constant across each short side. Perturbing the conductances resolves those ties. On a $5\times4$ array, every neighbourhood of uniform weights contains both an open set with twins and an open set identifying every image, for each of the two cubical observations~\cite[Theorem~B]{PaperIII}. The fixed contrast in Theorem~\ref{thm:B} concerns the triangulation and its own diffusion graph.

\subsection{Open problems}
Theorem~\ref{thm:B} gives a positive margin and Theorem~\ref{thm:C} gives the logarithmic order for monotonicity. The questions below concern the optimal constants, the typical behaviour of random conductances, and what persists for other lattices or in higher dimension.

\begin{problem}\label{prob:cstar}
Give an explicit lower bound for $c_*-1$ in Theorem~\ref{thm:B}, and determine $\inf_{m,k}\cpbs(m,k)$. The evidence of Section~\ref{sec:numerics} suggests a value near $1.4$; Table~\ref{tab:witnesses} gives the upper bound $9793/6819$.
\end{problem}
\begin{problem}\label{prob:kappa}
Does $\lim_{N\to\infty}(\cmon(N,N)-1)\log N$ exist? Experiments suggest a value near one.
\end{problem}
\begin{problem}
Determine $\cmon(3,3)$ and $\cpbs(3,3)$; numerically both are about $1.738$.
\end{problem}
\begin{problem}
On squares, Corollary~\ref{cor:sharpaxis} gives $\mu\asymp N^{-3}$ and the spectral radius bound of Theorem~\ref{thm:radius} has order $N^{-4}$. The true monotonicity radius has order $1/\log N$ by Theorem~\ref{thm:C}. Give an explicit positive constant in the logarithmic lower bound valid for every $N$.
\end{problem}
\begin{problem}
For i.i.d.\ weights uniform on $[1/c,c]$ at contrasts beyond the regime of Theorem~\ref{thm:B}, and for square grids with $N\to\infty$, does the probability that $\varphi$ is doubly monotone, or two-sided perfect, tend to $1$, to $0$, or to neither?
\end{problem}
\begin{problem}
Prove a continuous analogue of Theorem~\ref{thm:B}: for symmetric coefficient fields $A$ with $\|A-I\|_\infty$ small, are the extrema of the first nonconstant Neumann eigenfunction of $-\operatorname{div}(A\nabla\cdot)$ on a lip domain located at its extreme points, with no other critical points? Proposition~\ref{prop:spiraleig} gives examples violating monotonicity at arbitrarily small positive contrast.
\end{problem}
\begin{problem}
Extend Theorems~\ref{thm:A}--\ref{thm:C} to other acute triangulations of polygons and to Freudenthal (Kuhn) triangulations of boxes in dimension three, where the corner exponents and the lower-link criteria change.
\end{problem}

\appendix
\section{Certificates and programs}\label{app:programs}
The exact bounds in Section~\ref{sec:certificates} and the numerical searches in Section~\ref{sec:numerics} use different evidence. The program descriptions identify the witness and arithmetic behind each computation. The certified statements \tE\ use integer or rational decisions, including Python's \texttt{fractions} arithmetic. Floating point proposes candidates and supplies the observations marked \tN.

\noindent\textbf{Code and data availability.}
The companion code, witness data, and computational outputs are archived on Zenodo~\cite{FreudenthalHotSpotsCode},
\url{https://doi.org/10.5281/zenodo.24697431}.

The following programs accompany this paper.
\begin{itemize}[leftmargin=*,itemsep=2pt]
\item \texttt{freud.py}: complex, Laplacian, $D$, $M$, lower-link criticality; Faddeev--LeVerrier characteristic polynomial and adjugate, Sturm sequences and rational interval arithmetic. An eigenvector for a simple eigenvalue is a column of $\operatorname{adj}(\lambda I-L)$, and signs of linear functionals of it are decided on a rational isolating interval.
\item \texttt{certlib.py}: exact $LDL^\top$ inertia in nested-dissection order, Lemma~\ref{lem:approxinertia} (function \texttt{approx\_\allowbreak inertia\_\allowbreak bound}), Rayleigh-residual enclosures and rational square-root bounds.
\item \texttt{10\_certify\_radius.py} and \texttt{verify\_radius\_rounding\_error.py}: Theorem~\ref{thm:radius} and Table~\ref{tab:radius}, with outward rounding of the displayed quantities.
\item \texttt{21\_explicit\_box.py}: exact check of Theorem~\ref{thm:box}.
\item \texttt{certify\_big.py} and \texttt{reweight\_pbs\_witness.py}: Table~\ref{tab:witnesses}. The supplied masks in \texttt{witnesses/} reproduce every row; the two $N=256$ rows use the same mask with different contrasts. The verifier reports undecided signs explicitly.
\item \texttt{certify\_pbs\_K33.py}: Proposition~\ref{prop:K33}(i).
\item \texttt{linresp.py}: sparse first-order response~\eqref{eq:linresp}, used for the \tN\ statements.
\end{itemize}
The package also includes the programs and outputs for the exhaustive single reversals (\texttt{15\_single\_reversal.py}), the exact basis-edge check of Proposition~\ref{prop:intertwining} for $2\le m,k\le7$ (\texttt{03\_intertwining.py}), Example~\ref{ex:small} (\texttt{01\_small\_cases.py}), and Proposition~\ref{prop:K33}(ii) (\texttt{07\_no\_perfect\_eigenvector.py}). The exploratory optimizers and their historical outputs are included separately from the audit reruns. The exhaustive integer verifier for the two binary $3\times3$ families is \texttt{certify\_K33\_binary.py}; a separate floating-point scan is provided for comparison.

\end{document}